\documentclass[11pt,a4paper]{article}
\usepackage[T1]{fontenc}
\usepackage{lmodern,microtype}
\usepackage[margin=26mm,top=24mm,bottom=26mm]{geometry}
\usepackage{amsmath,amssymb,amsthm,mathtools}
\usepackage{booktabs,enumitem,needspace,graphicx,tikz}
\usepackage[font=small,labelfont=bf,labelsep=period]{caption}
\usetikzlibrary{arrows.meta,calc}
\definecolor{ink}{HTML}{234851}
\definecolor{teal}{HTML}{246B73}
\definecolor{mid}{HTML}{465E70}
\usepackage[unicode,colorlinks=true,linkcolor=ink,citecolor=ink,urlcolor=ink]{hyperref}
\hypersetup{pdfauthor={Brecht Verbeken and Vincent Ginis},
 pdftitle={The nonnegative inverse eigenvalue problem in orders four and five},
 pdfkeywords={nonnegative inverse eigenvalue problem, stochastic matrix, characteristic polynomial}}
\newtheorem{theorem}{Theorem}[section]

\newtheorem{lemma}[theorem]{Lemma}
\newtheorem{proposition}[theorem]{Proposition}
\newtheorem{corollary}[theorem]{Corollary}
\theoremstyle{definition}
\newtheorem{test}[theorem]{Test}
\newtheorem{example}[theorem]{Example}
\newcommand{\R}{\mathbb R}
\newcommand{\one}{\mathbf 1}
\newcommand{\T}{^{\mathsf T}}

\newcommand{\ck}{\mathcal K}
\DeclareMathOperator{\disc}{disc}
\DeclareMathOperator{\tr}{tr}
\numberwithin{equation}{section}
\setlist{itemsep=2pt,parsep=0pt,leftmargin=1.8em,topsep=4pt}
\allowdisplaybreaks[1]
\definecolor{rust}{HTML}{984927}
\definecolor{arcblue}{HTML}{314F79}
\definecolor{pale}{HTML}{E9F3F1}
\newcommand{\FigCredit}{\space{\footnotesize\emph{OpenAI Codex (GPT-6) assisted with the TikZ code for this revision.}}}

\tikzset{point/.style={circle,draw=ink,line width=.65pt,fill=white,inner sep=0pt,minimum size=5.1mm,font=\small},road/.style={-{Stealth[length=1.65mm]},line width=.73pt,draw=ink},return/.style={-{Stealth[length=1.7mm]},draw=arcblue,line width=1pt},arcname/.style={fill=white,inner sep=1.2pt,font=\small},pin/.style={circle,fill=ink,minimum size=3.1pt,inner sep=0pt}}
\newcommand{\ChainPicture}[1]{%
\begin{figure}[!htb]\centering
\begin{minipage}{.34\linewidth}
\centering
\(\displaystyle\renewcommand{\arraystretch}{1.12}
\begin{pmatrix}
 5&1&0&0&0\\
 0&2&1&0&0\\
 0&\textcolor{arcblue}{15}&0&1&0\\
 0&0&0&0&1\\
 \textcolor{rust}{1}&0&\textcolor{teal}{15}&\textcolor{arcblue}{17}&1
\end{pmatrix}\)
\end{minipage}\hfill
\begin{minipage}{.64\linewidth}\centering
\begin{tikzpicture}[x=1.86cm,y=1cm]
\foreach \i in {1,...,5}{\node[point] (v\i) at (\i,0) {$\i$};}
\foreach \i/\j in {1/2,2/3,3/4,4/5}
\draw[road] (v\i)--node[above,font=\scriptsize] {$1$}(v\j);
\draw[return] (v3.north) to[out=110,in=70,looseness=1.18] node[arcname,text=arcblue] {$15$} (v2.north);
\draw[return] (v5.north) to[out=110,in=70,looseness=1.18] node[arcname,text=arcblue] {$17$} (v4.north);
\draw[return,draw=teal] (v5.south west) to[out=216,in=324] node[arcname,text=teal] {$15$} (v3.south);
\draw[return,draw=rust] (v5.south) .. controls +(-.55,-1.7) and +(.55,-1.7) .. node[arcname,text=rust] {$1$} (v1.south);
\end{tikzpicture}
\end{minipage}
\caption{#1 The numbers at the vertices are indices. Each diagonal entry would give a loop, omitted here.\FigCredit}\label{chain}

\end{figure}}
\newcommand{\FormsPicture}[1]{%
\begin{figure}[!htb]\centering
\begin{tikzpicture}[x=1.68cm,y=1cm,font=\small]
\foreach \y/\how/\choice in {0/Scalar/scalar,-1.55/Product/product,-3.15/Join/choose}{
 \node[anchor=west,text=ink] at (-1.38,\y) {\textbf{\how}};
 \node[anchor=west,text=ink] at (5.72,\y) {Section~\ref{\choice}};
}
\foreach \i/\j/\y/\lab in {1/1/0/$h$,2/5/0/$q$,1/2/-1.55/$F$,3/5/-1.55/$J$,1/2/-3.15/$12$,3/5/-3.15/$345$}{
 \filldraw[rounded corners=3pt,draw=teal!55,fill=pale] (\i-.31,\y-.30) rectangle (\j+.31,\y+.30);
 \ifdim\y pt=0pt \node[text=ink] at ({(\i+\j)/2},\y+.53) {\lab};\fi
}
\foreach \i in {1,...,5}{
 \foreach \y in {0,-1.55,-3.15}{\node[point] at (\i,\y) {$\i$};}}
\draw[arcblue,thick] (1,-1.12) -- ++(0,.1) -- node[arcname,text=arcblue] {$Z_5$} (4,-1.02) -- ++(0,-.1);
\draw[arcblue,thick] (2,-1.98) -- ++(0,-.1) -- node[arcname,text=arcblue] {$Z_1$} (5,-2.08) -- ++(0,.1);
\node[text=teal] at (1.5,-1.55) {$F$};
\node[text=teal] at (3.5,-1.55) {$J$};
\draw[rust,very thick] (2.16,-3.15)--node[arcname,text=rust] {$U$}(2.84,-3.15);
\draw[ink,semithick] (1.16,-3.15)--node[arcname] {$x$}(1.84,-3.15);
\draw[ink,semithick] (4.16,-3.15)--node[arcname] {$-h$}(4.84,-3.15);
\draw[arcblue,thick] (3,-2.72)-- ++(0,.10)--node[arcname,text=arcblue] {$Y$}(5,-2.62)-- ++(0,-.10);
\end{tikzpicture}
\caption{#1 Read an edge as a cycle of length two and each bracket as a cycle on all the indices it covers.\FigCredit}\label{shapes}

\end{figure}}

\newcommand{\QuadranglePicture}[1]{%
\begin{figure}[!htb]\centering
\begin{minipage}{.405\linewidth}\centering
\begin{tikzpicture}[x=3.02cm,y=3.02cm,font=\small]
\coordinate (a) at (1,0);
\coordinate (b) at (-.59295997,.18457816);
\coordinate (c) at (-.36188911,-.85287752);
\coordinate (d) at (.12884733,.60887914);
\coordinate (m) at (-.03529097,.11996039);
\draw[ink,semithick,fill=pale] (a)--(d)--(b)--(c)--cycle;
\draw[arcblue,very thick] (a)--(b);
\draw[rust,thick,dash pattern=on 4pt off 1.5pt] (c)--(d);
\foreach \p/\id/\where/\tone in {a/1/right/arcblue,b/2/left/arcblue,c/3/below/rust,d/4/above/rust}{
\filldraw[draw=white,fill=\tone,line width=.58pt] (\p) circle[radius=2.65pt] node[\where,text=\tone] {$u_{\id}$};}
\filldraw[draw=white,fill=ink,line width=.5pt] (m) circle[radius=2pt] node[above left=1.5pt,text=ink] {$q$};
\end{tikzpicture}
\end{minipage}\hfill
\begin{minipage}{.56\linewidth}
\(\begin{aligned}
 q&=\textcolor{arcblue}{\mu u_1+(1-\mu)u_2}\\
  &=\textcolor{rust}{\nu u_3+(1-\nu)u_4},\qquad 0<\mu,\nu<1 .
\end{aligned}\)
\smallskip

\(\ell=(\textcolor{arcblue}{\mu,\ 1-\mu},\ \textcolor{rust}{-\nu,\ -(1-\nu)})\)

\medskip
\(\ell\one=0,\quad\ell u=0,\quad\ell A=\tau\ell.\)
\end{minipage}
\caption{#1 The drawing uses the quartic of Example~\ref{running} in the order $4,5,3,2$ of Figure~\ref{chain}, after stochastic normalization and with $u_1=1$. Here $\mu\simeq0.3501$ and $\nu\simeq0.3345$.\FigCredit}\label{crossing}

\end{figure}}

\newcommand{\SwitchPicture}[1]{%
\begin{figure}[!htb]\centering
\begin{tikzpicture}[x=1.8cm,y=1cm,font=\small]
\foreach \y/\name in {0/Before,-1.7/After}{
\node[anchor=west,ink] at (-.19,\y){\textbf{\name}};
\filldraw[fill=pale,draw=teal!55,rounded corners=3pt] (1.76,\y-.30) rectangle (4.24,\y+.30);
\draw[ink,semithick] (1,\y) .. controls +(.14,.82) and +(-.14,.82) ..node[arcname] {$P$}(2,\y);
\draw[teal] (2,\y+.36)--++(0,.08)--node[arcname,text=teal] {$Y$}(4,\y+.44)--++(0,-.08);
}
\draw[rust,semithick] (1.5,-.05) .. controls +(.25,-.89) and +(-.25,-.89) .. node[arcname,text=rust] {$Q$}(3,-.05);
\draw[ink,semithick] (3,0)--node[arcname] {$v_i$}(4,0);
\draw[ink,semithick] (3,-1.7)--node[arcname,font=\footnotesize] {$v_i{+}Q$}(4,-1.7);
\draw[rust,thick] (1.5,-1.7) --(1.5,-2.36)--node[arcname,text=rust] {$(a-e)Q$}(4,-2.36)--(4,-1.7) (3,-1.7)--(3,-2.36);
\foreach \x/\old/\new in {1/2/1,1.5/1/2,2/i/3,3/j/4,4/k/5}{
 \node[point] at (\x,0) {$\old$};\node[point] at (\x,-1.7) {$\new$};}
\node[anchor=west] at (4.55,0) {Marks $b,a,c,d,e$};
\node[anchor=west] at (4.55,-1.7) {Omitted pairs $12,13$};
\end{tikzpicture}
\caption{The same polynomial with a different set of triangles. #1\FigCredit}\label{switch}

\end{figure}}

\title{The nonnegative inverse eigenvalue problem\\ in orders four and five\\[3pt]
\large A constructive criterion and regions for eigenvalues ordered by modulus}

\author{Brecht Verbeken\textsuperscript{1,2} and Vincent Ginis\textsuperscript{1,2,3}}
\date{}
\begin{document}
\maketitle
\begin{center}\vspace{-1.6em}
\small\linespread{1.08}\selectfont
\textsuperscript{1}\,Data Analytics Laboratory, Department of Business Technology and Operations,\\
Vrije Universiteit Brussel, Brussels, Belgium\\
\textsuperscript{2}\,imec-SMIT, Vrije Universiteit Brussel, Brussels, Belgium\\
\textsuperscript{3}\,School of Engineering and Applied Sciences, Harvard University, Cambridge, MA, USA\\[3pt]
\href{mailto:brecht.verbeken@vub.be}{brecht.verbeken@vub.be}\quad
\href{mailto:vincent.ginis@vub.be}{vincent.ginis@vub.be}
\end{center}

\begin{abstract}
We give a finite criterion for $n$ complex numbers, counted with multiplicity, to be the eigenvalues of a nonnegative matrix of order $n$, for $n=4,5$. This solves the nonnegative inverse eigenvalue problem in order five, including positive trace. We construct a matrix with zeros above the first superdiagonal and at most $n-1$ nonzero entries below the diagonal. We prove that no smaller bound suffices for matrices of this form in either order.

In the determinant expansion we add the products of entries along directed cycles visiting the same set of indices. We allow each sum to vary independently over the nonnegative reals. We prove that this leaves the set of characteristic polynomials unchanged. In particular we find the least $s$ for which $(3+s,3,-2,-2,-2)$ is realizable. It is an algebraic number of degree $16$, equal to $0.5193109820486\ldots$, and attains Meehan's bound.

For stochastic matrices, that is, nonnegative matrices with row sums one, we put one copy of $1$ first and order the remaining eigenvalues by decreasing modulus, counting each nonreal conjugate pair once. In every order $n\ge4$ each possible third value can tie with the second in modulus. A number can occur third in this ordering if and only if it can occur fourth when we count every eigenvalue separately. We also consider later positions.
\end{abstract}

{\small\noindent \textit{Keywords.} Nonnegative inverse eigenvalue problem, characteristic polynomial,
stochastic matrix, Karpelevi\v{c} region.\\
\textit{2020 Mathematics Subject Classification.} 15A29, 15A18, 15B48, 15B51.\par}

\section{Four and five eigenvalues}\label{intro}
The five numbers $3,3,-2,-2,-2$ cannot be the eigenvalues of a nonnegative matrix of order five. What is the least $s$ for which $(3+s,3,-2,-2,-2)$ is the spectrum of such a matrix?

We call a list of $n$ complex numbers \emph{realizable} if it is the spectrum of a real $n\times n$ matrix all of whose entries are nonnegative. We count the eigenvalues with their algebraic multiplicities. Deciding which lists are realizable is the \emph{nonnegative inverse eigenvalue problem}. We also call the monic polynomial $\prod_{j=1}^n(t-\lambda_j)$ realizable when its roots $\lambda_1,\ldots,\lambda_n$ form such a list. A monic polynomial has leading coefficient one.

The list $(3,3,-2,-2,-2)$, up to scale, goes back to Salzmann \cite{Salzmann} and Friedland \cite{Friedland}. Meehan \cite{Meehan} constructed a matrix for an increase of $0.519310982048\ldots$. Cronin and Laffey \cite[\S2.1]{CL} give $0.39671\ldots$ as a lower bound for the least increase. In Corollary~\ref{meehan} we prove that Meehan's upper bound is sharp. The least increase has degree $16$ over the rationals. We impose no symmetry or diagonalizability condition.

Even a zero can make a difference. Consider the following example of Johnson \cite{Johnson,Survey}, after a change of scale.
A matrix $A$ with spectrum $(4,i\sqrt6,-i\sqrt6)$ would have $\tr A=4$ and $\tr(A^2)=4^2-6-6=4$. Yet for a nonnegative matrix $A=(a_{ij})$ of order three,
\[
 (\tr A)^2\le3\sum_i a_{ii}^2\le3\tr(A^2).
\]
The first inequality is Cauchy's inequality and the second follows by keeping only the diagonal products in $\tr(A^2)=\sum_{i,j}a_{ij}a_{ji}$. We would have $16\le12$. In order four we have, for example,
\[
 B=\begin{pmatrix}1&1&0&0\\0&1&1&0\\0&0&1&1\\21&20&0&1\end{pmatrix},
 \qquad \det(tI-B)=(t-1)^4-20(t-1)-21=t(t-4)(t^2+6).
\]
Thus one extra zero makes the list realizable. This distinction between a list and its nonzero part occurs already in one of the Johnson--Loewy--London inequalities \cite{Johnson,LL}. Write $s_k=\sum_i\lambda_i^k=\tr(A^k)$ for a realizing matrix $A$ of order $n$. Applying the power mean inequality to the diagonal of $A^k$ gives
\[
  s_k^m\le n^{m-1}\sum_i ((A^k)_{ii})^m\le n^{m-1}s_{km}
       \qquad(k,m\ge1\text{ integers}).
\]
The second inequality keeps just the products that use the same diagonal entry $m$ times. Appending a zero changes $n$ and leaves every $s_k$ unchanged.

Boyle and Handelman \cite{BH} determined which lists of nonzero numbers become realizable after appending sufficiently many zeros. In our problem the list fixes the order of the matrix.

For a fixed order, Loewy and London \cite{LL} treated three eigenvalues and four real eigenvalues. The work of Laffey and Meehan \cite{Meehan} and of Torre-Mayo et al.\ \cite{Torre} gives criteria for four complex numbers. In orders four and five, respectively, Reams \cite{Reams} and Laffey and Meehan \cite{LM} characterized the lists of sum zero. The sum of the eigenvalues is the trace. If it is negative we can stop, and if it is zero every diagonal entry has to vanish. At positive trace we have to decide how to distribute it among the diagonal entries. To our knowledge the general problem in order five with positive trace remained open \cite{Survey,JP}. We solve it here and obtain another proof in order four.

In the expansion of $\det(tI-A)$, a directed cycle using every index contributes only to the constant term. Increasing its weight decreases this term. We therefore fix all higher coefficients and ask how large the constant can be. At first we let the weights vary independently. The main step is to show that a matrix attains the largest constant and that we can decrease it by any amount in the same matrix form.

Fixing fewer roots leads to a second question. Given $1$ and a nonreal pair $z,\bar z$, we can vary the remaining real root $\tau$ in order four. If we also want the pair to follow $\tau$ in decreasing order of modulus, we have to impose $|\tau|\ge |z|$. Section~\ref{ordered} studies this ordering in arbitrary dimension. Appendix~\ref{geometry} returns to the interval of possible $\tau$ in \cite{Quad}.

\subsection{The cycles in the determinant}
How did the entries $20$ and $21$ in $B$ give the terms $-20(t-1)$ and $-21$? We can read both terms from the positions of the entries.
Let $A=(a_{ij})$ be a nonnegative matrix of order $n$. We draw a vertex for each index $1,\ldots,n$. For $a_{ij}>0$ draw an arrow $i\to j$ from the row index $i$ to the column index $j$ and give it weight $a_{ij}$.
A directed cycle returns to its starting index, visiting each index on the way only once. Its weight is the product of the entries along its arrows. For example, $1\to2\to3\to1$ has weight $a_{12}a_{23}a_{31}$.

In particular the entry $20$ of $B$ gives the arrow $4\to2$. Together with $2\to3$ and $3\to4$ it forms a cycle of weight $20$.
The arrow $i\to i$ is called a loop. It has weight $d_i=a_{ii}$, and the cycle $i\to j\to i$ has weight $b_{ij}=a_{ij}a_{ji}$. Keeping rows and columns $1,2,3$ of $A$ gives a principal submatrix with characteristic polynomial
\[ \prod_{i=1}^3(t-d_i)-b_{12}(t-d_3)-b_{13}(t-d_2)-b_{23}(t-d_1)-w_{123}, \]
where $w_{123}=a_{12}a_{23}a_{31}+a_{13}a_{32}a_{21}$.
The two terms in $w_{123}$ use all three indices in opposite orders. The cycle on $1,2$ leaves index $3$ free, giving the factor $t-d_3$.

For a nonempty index set $C$, let $w_C$ be the sum of the weights of the directed cycles visiting precisely $C$. We count each cycle once, irrespective of the starting index. We write $w_{123}$ for $w_{\{1,2,3\}}$ and similarly for other sets. We call $d_i=w_i$ the \emph{diagonal weight} or \emph{mark} at $i$. We call the pair $ij$ with weight $b_{ij}=w_{ij}$ an \emph{edge} and the triple $ijk$ with weight $w_{ijk}$ a \emph{triangle}. An edge thus refers to the pair of arrows. The size of a weight $w_C$ means the number of indices in $C$. We say that a cycle is positive if its weight is positive. In $\det(tI-A)$ a cycle of length $j\ge2$ has permutation sign $(-1)^{j-1}$ and $j$ minus signs from the entries of $-A$. Indeed, a cycle on $j$ indices is a product of $j-1$ transpositions. The combined sign is $(-1)^{j-1}(-1)^j=-1$.

Which cycles can occur together in one term? A row can only be used once. Hence two cycles in a term have disjoint index sets. Conversely a choice of disjoint cycles fixes the permutation when the other indices stay in place.
This lets us write down the polynomial without first choosing a matrix. Assign to each nonempty set $C$ of indices an independent number $w_C\ge0$, with $d_i=w_i$.
For a set $I$ of indices put
\[
 p_I(t)=\sum_{\mathcal F}(-1)^{|\mathcal F|}
   \prod_{C\in\mathcal F} w_C\prod_{i\in I\setminus\bigcup\mathcal F}(t-d_i).
\]
Here $\mathcal F$ runs over the families of pairwise disjoint subsets of $I$ of size at least two. The number of sets in the family is $|\mathcal F|$, and $\bigcup\mathcal F$ consists of the indices they use. Each set gives one minus sign. Taking $\mathcal F$ empty gives the product of all diagonal factors. For $I=\{1,2,3,4\}$ the family $\{\{1,2\},\{3,4\}\}$ contributes $+b_{12}b_{34}$.
For the same $I$ the family consisting of the set $\{1,2,3\}$ contributes $-w_{123}(t-d_4)$. Taking $I$ itself as the only set gives $-w_{1234}$, which accounts for all directed cycles through the four indices.
We take empty products equal to one, so $p_\varnothing=1$. For the weights of a matrix, the permutation expansion gives $p_I(t)=\det(tI_{|I|}-A[I])$, where $A[I]$ keeps the rows and columns in $I$ and $I_{|I|}$ is the identity matrix of order $|I|$, the number of indices in $I$.

Suppose we want $p_I(t)=t^4-3t^2$. We can put $b_{12}=3$ and set all other weights to zero. A matrix with $a_{12}=3$, $a_{21}=1$ and zeros elsewhere does this. The choice $b_{12}=b_{13}=b_{23}=1$ with all other weights zero gives the same polynomial, since no two of the edges are disjoint. These weights are impossible for a matrix. Indeed all six off-diagonal entries on the first three indices would be positive and so would $w_{123}$.

Can we always replace the weights by those of a nonnegative matrix without changing the polynomial? We prove that we can in orders four and five.

Let $q$ be a monic polynomial of degree four and $p$ one of degree five. We call them a quartic and a quintic, respectively. In each formula $S$ denotes the sum of the roots and $c_j$ the coefficient of degree $n-j$ for $j=2,3$.
\[
 q(t)=t^4-St^3+c_2t^2+c_3t+E,\qquad
 p(t)=t^5-St^4+c_2t^3+c_3t^2+Lt+K=P_0(t)+K .
\]
Here $P_0(t)=p(t)-p(0)$, so $P_0(0)=0$.
\paragraph{Preliminary conditions.}\label{prelim} We reject the list as soon as one of the following fails.
\begin{enumerate}[label=\textup{(P\arabic*)}]
\item\label{realcoeff} All coefficients are real.
\item\label{positiveS} The sum $S$ of the roots is nonnegative.
\item\label{perron} The number $\rho=\max_j|\lambda_j|$ is itself a root.
\end{enumerate}
Indeed a real matrix has a real characteristic polynomial and the sum of its eigenvalues is its trace. By the Perron--Frobenius theorem the spectral radius of a nonnegative matrix, the largest modulus of its eigenvalues, is itself an eigenvalue. We call it the Perron root.

In the matrix $B$ above, all entries above the first superdiagonal are zero. Such a matrix is called \emph{lower Hessenberg}. In symbols, $a_{ij}=0$ for $j>i+1$. We can keep this pattern of zeros for every list we can realize in either order.
The weights $Y_{345}=w_{345}$, $Z_i=w_{\{1,2,3,4,5\}\setminus\{i\}}$ and $V=w_{12345}$ refer to three, four and five indices, respectively.

\needspace{23\baselineskip}
\begin{theorem}\label{main}
For a monic polynomial of degree four or five the following statements
are equivalent.
\begin{enumerate}[label=\textup{(\roman*)}]
\item The polynomial is realizable.
\item It equals $p_I$ for some choice of independent nonnegative weights
on a set $I$ of the same size as the degree.
\item Conditions \ref{realcoeff}--\ref{perron} hold and at least one test in the applicable row succeeds. Stop at the first success. The last column bounds the degrees of the equations in one variable after the preliminary conditions have been checked.
\begin{center}\small\upshape
\begin{tabular}{@{}llc@{}}
\toprule
Trace and degree & Tests in order of application & Degree bounds\\\midrule
$S=0$, either degree & \ref{test:zero} (trace zero) & $2$\\
$S>0$, degree four & \ref{test:quartic} (quartic) & $3$\\
$S>0$, degree five & \ref{test:scalar} (scalar), \ref{test:product} (product), \ref{test:join} (join) & $6,16,20$\\
\bottomrule
\end{tabular}\end{center}
\end{enumerate}
In degree five we can take the matrix
\[
 \mathcal H=
 \begin{pmatrix}
 d_1&1&0&0&0\\ b_{12}&d_2&1&0&0\\0&b_{23}&d_3&1&0\\
 Z_5&0&0&d_4&1\\ V&Z_1&Y_{345}&b_{45}&d_5
 \end{pmatrix}.
\]
In degree four we can take its principal submatrix on $2,3,4,5$.
In either order $n$ at most $n-1$ entries below the diagonal need be nonzero. This bound is sharp among lower Hessenberg realizations (Corollary~\ref{sparse}).
\end{theorem}

For instance, $Z_5$ uses indices $1,2,3,4$ and $Z_1$ uses $2,3,4,5$. In order four $Z_1$ therefore uses all the indices.
The order-four form also occurs in \cite[Remark~36]{Torre}.

\subsection{Cycles on consecutive indices}
We first give a construction that preserves all the weights. Suppose the indices can be ordered so that each set of positive weight is an interval $[i,j]=\{i,i+1,\ldots,j\}$.
Put ones on the superdiagonal, $w_{[i,j]}$ in position $(j,i)$ for $i\le j$ and zeros elsewhere. We call this an \emph{interval realization}. For $i<j$ the return $j\to i$ closes a cycle of weight $w_{[i,j]}$, as the forward arrows all have weight one. A cycle starting at its smallest index cannot step backwards before closing, since it would repeat a vertex.
Let $R_j$ be the characteristic polynomial on the first $j$ indices. The last index either contributes $t-d_j$ or lies on a cycle using $[i,j]$. Thus $R_0=1$ and
\[
 R_j=(t-d_j)R_{j-1}-\sum_{i<j} w_{[i,j]}R_{i-1}
\]
since a cycle on $[i,j]$ leaves only the first $i-1$ indices. In particular a full cycle, one using all the indices, subtracts its weight from the constant coefficient alone.

In the opening example the arrow $4\to2$ leaves index $1$ free, giving $-20(t-1)$. The arrow $4\to1$ closes the full cycle, giving $-21$. This recovers $\det(tI-B)$ without expanding a determinant.

For the matrix $\mathcal H$, set $F=p_{12}$ and $J=p_{345}$. The term $FJ$ accounts for the families in which each cycle stays inside one of the two sets $12$ and $345$. It remains to consider a cycle meeting both sets.
The only cycles meeting both parts have weights $b_{23},Z_1,Z_5,V$. Each contains $2$ and $3$, so at most one occurs in a term. Hence
\[ \det(tI-\mathcal H)=FJ-b_{23}(t-d_1)p_{45}-Z_1(t-d_1)-Z_5(t-d_5)-V. \]
For any cycle, we call the polynomial on the unused indices its \emph{complementary polynomial}. For $b_{23}$ it is $(t-d_1)p_{45}$, since no remaining cycle connects $1$ to $45$.

Let the first index have diagonal weight $h$ and lie on no cycle of length at least two. We call this weight \emph{isolated}. The polynomial then has a factor $t-h$. We can recover the weight of an added full cycle by evaluating the new polynomial at $h$.
Let $g$ be monic of degree $m\ge2$ with sum of roots $S$. We want to obtain $g$ in this way.
With $q$ the polynomial on the other indices and $v$ the weight of the full cycle we obtain $g(t)=(t-h)q(t)-v$. At $t=h$ the product vanishes. We can therefore recover $v$ and then $q$ from $g$ and $h$. Since the diagonal weights sum to $S$, the construction works precisely under the following conditions.
\begin{equation*} 0\le h\le S,\quad g(h)\le0,\quad D_hg(t)=\frac{g(t)-g(h)}{t-h}\ \text{has an interval realization}. \tag{D}\label{div}\end{equation*}
Here $D_hg$ is the quotient polynomial, also defined at $t=h$. Conversely, given \eqref{div}, use the interval realization of $D_hg$ on the remaining indices and take $v=-g(h)$. Then $(t-h)D_hg-v=g$.
For the polynomial of $B$, taking $h=1$ gives $v=21$ and $D_1g=(t-1)^3-20$.

\begin{example}\label{running}
We shall use the matrix of Figure~\ref{chain} in both directions. Here we compute its characteristic polynomial. In Section~\ref{scalar} we start from its coefficients and recover the matrix.
On $23$ and $45$ we obtain $t(t-2)-15$ and $t(t-1)-17$, respectively. The triangle on $345$ leaves only index $2$ in the quartic and contributes $-15(t-2)$. The full cycle has weight one. Thus
\[
 q(t)=(t^2-2t-15)(t^2-t-17)-15(t-2),\qquad
 p(t)=(t-5)q(t)-1 .
\]
In particular $p(5)=-1$ and $D_5p=q$.
\end{example}
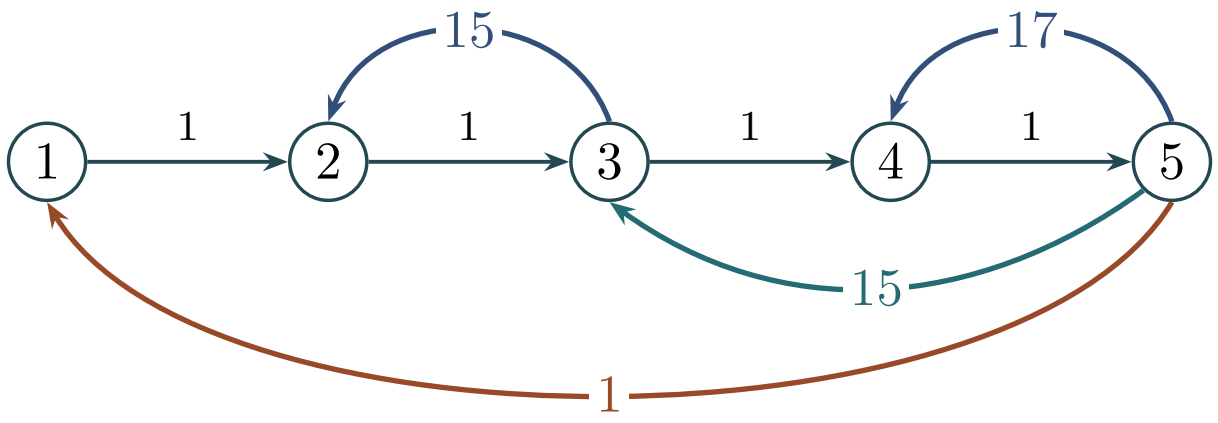
\ChainPicture{Each colored entry gives the arrow in the same color. For example $a_{53}=15$ closes the triangle $3\to4\to5\to3$.}

\subsection{How to use the criterion}
Theorem~\ref{main} has two uses. To decide a given list we need the tests in (iii). To prove that they cover every realizable list, we pass from (i) to (ii) by expanding a determinant, and then prove (ii) $\Rightarrow$ (iii). The matrix returned by a successful test gives (iii) $\Rightarrow$ (i).
Keep all coefficients except the constant fixed. If we can realize the largest possible constant by an interval realization, the full cycle gives every smaller value. This is the reason for the maximizations in Sections~\ref{setup}--\ref{limit}. The resulting matrix also shows that the preliminary conditions hold for a polynomial obtained from independent weights.

For a first example of the calculation in the opposite direction, start with the polynomial in Example~\ref{running} and turn to the reconstruction in Section~\ref{scalar}. The question there is how to recover the number $5$ in the first diagonal position from the coefficients alone.

One rounding error can decide the wrong case. In Corollary~\ref{meehan}, for instance, replacing the least increase by $0.5193109820486$ gives an unrealizable list.

\paragraph{Candidates.} All the tests below use the following convention. Unlisted weights are zero. With each candidate we check nonnegativity and all coefficients of the characteristic polynomial. A failed trial discards only that candidate. An empty list of candidates, or failure of all of them, ends the test unsuccessfully. In order five we then pass to the next test, if any. A quintic with two nonreal conjugate pairs and positive trace needs only the scalar test by Corollary~\ref{shortcut}.

\paragraph{Endpoints and equalities.} Check a denominator before dividing and the sign of a radicand before extracting a real square root. In a system of polynomial inequalities, sort the real zeros and the interval endpoints. Test the points themselves and one point between consecutive ones. This includes isolated feasible points. A polynomial which vanishes identically contributes no cuts. A constant objective on a closed interval can be tested at either endpoint.

When coefficients are rational or real algebraic, we can isolate the distinct real roots in disjoint rational intervals, for instance by Sturm's rule after removing repeated factors. We keep multiplicities from the original polynomial. To decide whether $b(\alpha)=0$ at a root $\alpha$ of $a$, test whether $\gcd(a,b)$ has a root in the isolating interval. If it does not, refine the interval until it contains no zero of $b$ and evaluate the sign there. Work over the field of the coefficients already obtained and compare square roots as nonnegative real algebraic numbers. For arbitrary real coefficients the statements use exact comparisons. A decimal approximation to a coefficient alone cannot decide equality.

Section~\ref{ordered} asks what remains possible if we fix only part of a list. The argument for the tie in Theorem~\ref{tie} works in every order $n\ge4$ and is independent of the coefficient tests.

\needspace{14\baselineskip}
\paragraph{Notation for the proof.} To decide a list, one can go directly to the tests in Theorem~\ref{main}. For the proof it helps to keep the following distinctions in mind.
\begin{center}\small
\renewcommand{\arraystretch}{1.13}
\begin{tabular}{@{}ll@{}}
\toprule
Where & Quantities used there\\ \midrule
Throughout & $p_I$ uses only indices in $I$. Each $b_{ij}$ is an edge weight.\\
Section~\ref{setup} & $X,Y,Z$ sum the edge, triangle and four-cycle weights.\\
Section~\ref{quartic} & $A,B,C,E$ are local to the quartic $t^4-At^3+Bt^2+Ct+E$.\\
Sections~\ref{variation}--\ref{limit} & $p$ is given. The weights under consideration give $\widehat p$.\\
Sections~\ref{one} and~\ref{two} & $a,b,c,d,e$ denote the five diagonal weights after relabeling.\\
Sections~\ref{scalar} and~\ref{product} & $h$ is the trace of the first block, of size one and two, respectively.\\
Section~\ref{choose} & $d$ is the weight on $45$, denoted by $-h$ in Proposition~\ref{forms}.\\
\bottomrule
\end{tabular}
\end{center}

\section{Maximizing the constant coefficient}\label{setup}
We are free to subtract any nonnegative number from the constant. It suffices to increase the weight of the full cycle by this number. We set that weight equal to zero for the moment. We first show that, whenever the other coefficients can be obtained, the maximum exists.

Write $e_j$ for the sum of the products of marks on all sets of $j$ indices. Let $X$ and $Y$ be the sums of the edge and triangle weights, respectively.
For example, the edge on $12$ contributes $-b_{12}$ to $c_2$ and $b_{12}(S-d_1-d_2)$ to $c_3$. A triangle first contributes to $c_3$, with a minus sign. Adding the contributions gives
\[
 X=e_2-c_2,\qquad Y=-e_3+\sum_{i<j}b_{ij}(S-d_i-d_j)-c_3 .
\]
In order five write $L_0$ for the coefficient of $t$ using only marks, edges and triangles. Each four-cycle subtracts its weight from $L_0$, so their total is $Z=L_0-L$.
We can bound the weights in order of increasing cycle length. Start with $0\le d_i\le S$. As each weight is nonnegative, the bound on $X$ bounds each edge. This in turn bounds $Y$ and all triangles. In order five we can now bound $L_0$ and each four-cycle.
The weights satisfying the coefficient equations and the weak inequalities form a closed set. Since it is bounded, the continuous constant coefficient attains a maximum whenever this set is nonempty.

\paragraph{Transferring weight between two edges.} The coefficient formulas also tell us how to remove an edge or a triangle. Keep the marks fixed and put all the triangle weight on a chosen triple. For two edges $ij,ik$ make the change
\[
 (b_{ij},b_{ik},Y)\ \longmapsto\
 (b_{ij}-s,b_{ik}+s,Y+s(d_j-d_k)).
\]
The edge sum stays fixed, and the change in $\sum b_{ij}(S-d_i-d_j)$ is $s(d_j-d_k)$. This explains the correction of $Y$. The two edges meet and cannot multiply one another. A product of an edge and the triangle already uses five indices and hence contributes neither to $E$ in order four nor to $L$ in order five.

Hence $E$ in order four or $L$ in order five is affine in $s$, that is, of the form $\alpha+\beta s$. The three new weights have to be nonnegative. At one endpoint of this interval the coefficient is at least its value at $s=0$ for the chosen triple, and a weight vanishes.

\subsection{Trace zero}\label{zero}
\begin{test}[Trace zero]\label{test:zero}
Let $S=0$. Put $X=-c_2$ and $Y=-c_3$. Require $X,Y\ge0$. If any condition fails, reject the list.
\begin{enumerate}[label=\textup{(\arabic*)}]
\item In order four require $E\le X^2/4$. Return $b_{23}=b_{45}=X/2$, $Y_{345}=Y$ and $Z_1=X^2/4-E$.
\item In order five first require $L\le X^2/4$, then put $v=\min\{X,(X+\sqrt{X^2-4L})/2\}$. Require $K\le vY$ and return
\[
 b_{12}=v,\quad b_{45}=X-v,\quad Y_{345}=Y,\quad
 Z_1=v(X-v)-L,\quad V=vY-K .
\]
\end{enumerate}
\end{test}
\begin{proof}
Suppose the trace is zero. All marks vanish, so an uncovered index contributes just $t$. To reach the fourth coefficient after the leading one we can use two disjoint edges or one four-cycle. As before $X=-c_2$ and $Y=-c_3$.

We need $X,Y\ge0$ and, in orders four and five respectively,
\[
             E\le X^2/4\quad\text{or}\quad L\le X^2/4.
\]
The two-edge products enter with a plus sign and the four-cycles with a minus sign. To bound the sum of products we can move all weight on two meeting edges to either one. Choose the endpoint that does not decrease the sum. All marks are zero, so the triangle correction vanishes even at $Y=0$.

After repeating this operation the positive edges are disjoint. There is room for at most two, and $u(X-u)\le X^2/4$ for every split of their total $X$.

In order four these conditions suffice. Take $b_{23}=b_{45}=X/2$, $Y_{345}=Y$ and $Z_1=X^2/4-E$.
In order five we can write the constant as $\sum_{|C|=3}w_C b_{\bar C}-V$, where $b_{\bar C}$ denotes the edge on the pair outside $C$. An upper bound on each edge therefore gives a bound on $K$.
We show that $v$ in Test~\ref{test:zero} bounds each edge. Take an edge of weight $u>X/2$, say on $12$, and let $w=b_{34}+b_{35}+b_{45}$. It contributes $uw$ to the sum of products. Every disjoint pair avoiding $12$ has an edge meeting $12$, since two edges on $345$ always meet. Summing first over the edges meeting $12$ and then over all possible partners gives at most $(X-u-w)(X-u)$ for the rest. Hence the sum is at most
\[
               uw+(X-u-w)(X-u)\le u(X-u).
\]
For the inequality we used $X-u\le u$. We thus have $(u-X/2)^2\le X^2/4-L$, so $u\le v$ since also $u\le X$. The same bound holds for every edge of weight at most $X/2$.
Pairing each triangle with its complementary edge gives $K\le vY$. Conversely the weights in the test give the required coefficients. If $L<0$ the entire edge weight goes on $12$ and $Z_1=-L$. Otherwise the two edges give $L$ without a four-cycle. In both cases the product $b_{12}Y_{345}=vY$ leaves exactly $V$ to subtract.
\end{proof}

We can now read the classical trace zero criteria directly from the weights. Let $c_4=E$ in order four and $c_4=L$ in order five. Newton's identities at $S=0$ give
\[
 s_2=2X,\qquad s_3=3Y,\qquad s_4=2X^2-4c_4,
 \qquad s_5=5(XY-K)\quad(n=5\text{ for }s_5).
\]
The first three inequalities of Test~\ref{test:zero} amount to $s_2,s_3\ge0$ and $s_2^2\le4s_4$. This is Reams's criterion \cite{Reams} in order four. Thus $4s_4-s_2^2=4(X^2-4c_4)$. In order five the two bounds $K\le XY$ and $K\le Y(X+\sqrt{X^2-4L})/2$ say precisely
\[
 s_5\ge0,\qquad 12s_5-5s_2s_3+5s_3\sqrt{4s_4-s_2^2}\ge0 .
\]
These are the two additional inequalities of Laffey and Meehan \cite{LM}.

\begin{example}\label{classic}
Return to $(3,3,-2,-2,-2)$ \cite{Salzmann,Friedland}. The two positive entries sum to $6$, canceling the other three, and $3$ has largest modulus. Thus the preliminary conditions allow the list. Its polynomial is
\[
             (t-3)^2(t+2)^3=t^5-15t^3-10t^2+60t+72 .
\]
The edges have total weight $15$. Even the equal split $15/2,15/2$ gives only $225/4<60$, and every four-cycle lowers $L$. The list fails Test~\ref{test:zero}. In Corollary~\ref{meehan} we determine how far we have to move the first root.
\end{example}

\subsection{Cycles that omit one index}
Consider the triangles in order four and the four-cycles in order five. Each leaves a single mark, say $d_i$. Its contribution per unit of weight is $-t+d_i$. We first compare the possible choices of $i$, and then allow the marks themselves to change.
\needspace{7\baselineskip}
\begin{lemma}\label{omitted}
Suppose $m\in\{4,5\}$ and the constant is maximal among independent nonnegative weights at fixed earlier coefficients.
Assume that there is a positive mark, a positive edge and a positive triangle, and in order five also a positive four-cycle. Then all positive cycles of size $m-1$ omit the same index, that of the unique largest diagonal weight.
\end{lemma}

\begin{proof}
A cycle of size $m-1$ omitting $i$ contributes $-w(t-d_i)$. Moving its weight to a cycle omitting a larger mark would increase the constant and preserve every other coefficient.
Suppose two indices share the largest mark $d$. With the marks fixed we cannot distinguish them. Replace the two marks by $d+\epsilon$ and $d-\epsilon$. Their sum is unchanged, and each stays positive for small signed $\epsilon$.

First change one positive edge to restore $c_2$. In order five change one positive triangle next to restore $c_3$. In general a weight of size $j$ enters the coefficient of $t^{m-j}$ with multiplier $-1$ and leaves higher powers alone.

The coefficient of $t$ now determines the total $T(\epsilon)$ of size $m-1$, independently of the omitted index. These successive corrections are polynomial in $\epsilon$. All the weights we adjust are positive at zero, so both signs are possible near zero.

Write $C(\epsilon)$ for the constant obtained before adding these last cycles. We can obtain either of the values
\[ C(\epsilon)+T(\epsilon)(d+\epsilon),\qquad C(\epsilon)+T(\epsilon)(d-\epsilon). \]
Each is maximal at zero, so subtracting their derivatives at zero gives $0=2T(0)$, contrary to the positive total.
\end{proof}

\subsection{The matching polynomial}\label{small}
Set the weights of all cycles of length at least three equal to zero. A term in the expansion now selects edges with no common endpoints, that is, a matching. Each index not covered by the matching contributes its diagonal factor.

Write $\mu_I$ for $p_I$ with only marks and edges and $\mu$ for the polynomial on all the indices. We recall two properties of this matching polynomial \cite{Amini,HL}.

\needspace{11\baselineskip}
\begin{lemma}\label{matching}
Take $m$ indices with real marks and nonnegative edge weights. The matching polynomial has real roots. For a fixed index $j$ denote the roots in decreasing order by
\[
\begin{array}{cl}
 \eta_i & \text{for the original weights},\\
 \beta_i & \text{after deleting }j,\\
 \eta'_i & \text{after increasing }d_j\text{ in the original weights}.
\end{array}
\] 
We have
\[
 \eta'_i\ge\eta_i\ge\beta_i\ge\eta'_{i+1}\quad(1\le i<m),\qquad \eta'_m\ge\eta_m .
\]
For nonnegative marks, $\eta_i+\eta_{m+1-i}\ge0$ for every $i$.
\end{lemma}

\begin{proof}
Increasing $d_j$ by $s$ changes only matchings that leave $j$ uncovered. Their other factors give $\mu_{I-j}$, where $I-j=I\setminus\{j\}$. Thus the new polynomial is $\mu_I-s\mu_{I-j}$. Apart from common factors, the old and new roots solve $R=0$ and $R=s$ for the same quotient $R=\mu_I/\mu_{I-j}$.

Grouping the matchings according as $j$ is uncovered or paired with $k$ gives
\[
 \frac{\mu_I}{\mu_{I-j}}=t-d_j-
  \sum_{k\ne j,\ k\in I} b_{jk}\frac{\mu_{I-j-k}}{\mu_{I-j}} .
\]
We show inductively that $1/R$ is a sum of fractions $c/(t-\alpha)$ with $c>0$ and real $\alpha$. We call the points $\alpha$ the poles. This holds for $1/(t-d_j)$. Each quotient in the sum is such a reciprocal on a smaller set. Combining fractions with the same denominator and dropping zero coefficients gives
\[
 R=t-d_j-\sum_\alpha\frac{c_\alpha}{t-\alpha},\qquad
 R'=1+\sum_\alpha\frac{c_\alpha}{(t-\alpha)^2},\qquad c_\alpha>0 .
\]
The graph has one increasing branch in each interval cut out by the poles, including the two unbounded intervals. Each branch runs from $-\infty$ to $+\infty$. Thus it crosses zero once. If there are $k$ poles we have found all $k+1$ zeros of the reduced numerator, all simple.

At a zero $u$, the coefficient of $1/(t-u)$ in $1/R$ is $\lim_{t\to u}(t-u)/R(t)=1/R'(u)>0$. Since $1/R$ tends to zero at infinity these fractions give the whole reciprocal. Common factors with $\mu_{I-j}$ have real roots by induction.

On raising $d_j$ by $s>0$ the graph is translated down by $s$. In each interval the new zero therefore lies to the right of the old one and cannot pass the next pole.

Restoring the same canceled roots in all three lists preserves weak interlacing and the ordering of old and new roots. Finally $\mu(-t)=(-1)^m\mu(t)$ at zero marks. Increasing the marks one at a time to nonnegative values can only increase each ordered root, so opposite positions have nonnegative sum.
\end{proof}

The first two coefficients after the leading one are unchanged when we put back the longer cycles. We can use the sum and the sum of squares of the matching roots to derive a restriction on the real roots.
\needspace{7\baselineskip}
\begin{lemma}\label{second}
Let $g$ have degree $m=4$ or $5$ and independent nonnegative weights. Suppose it has at least two real roots, counting multiplicities. Write $\tau$ for its second largest real root and $\eta_1\ge\cdots\ge\eta_m$ for the roots obtained by keeping only its marks and edges.
The largest matching root satisfies $\eta_1\ge\tau$. When $\tau\ge S/m$ we can eliminate $\eta_1$ from the lower bound on the sum of squares, as follows.
\[
 S^2-2c_2=\sum_i\eta_i^2\ge\eta_1^2+\frac{(S-\eta_1)^2}{m-1}
 \ge \tau^2+\frac{(S-\tau)^2}{m-1}.
\]
\end{lemma}

\begin{proof}
Look first at $t>\eta_1$. Here $\mu(t)>0$, so $g$ and $g/\mu$ have the same zeros, including multiplicities. In orders four and five a disjoint family contains at most one cycle of length at least three. Once we choose that cycle, we are left with a matching on its complement. Hence
\[
             \frac{g}{\mu}=1-\sum_{|C|\ge3}w_C\frac{\mu_{\bar C}}{\mu},
\]
where $\bar C$ denotes the complement.
For example, deleting $3,4,5$ in that order gives
\[
 \frac{\mu_{12}}{\mu_{12345}}
 =\frac{\mu_{1245}}{\mu_{12345}}\,
  \frac{\mu_{125}}{\mu_{1245}}\,
  \frac{\mu_{12}}{\mu_{125}}.
\]
We can write every quotient in the sum as such a product.

By Lemma~\ref{matching}, deletion never increases the largest root. The preceding proof writes each factor as a sum of $c/(t-u)$ with $c>0$ and $u\le\eta_1$. For $t>\eta_1$ each factor is positive with negative derivative. The same holds for the product. Thus $g/\mu$ is identically one or has positive derivative there. It has at most one zero there, and any such zero is simple. Hence $\tau\le\eta_1$.

The marks and edges determine $S,c_2$ for both $g$ and $\mu$, so $\sum_i\eta_i=S$ and $\sum_i\eta_i^2=S^2-2c_2$.
The last $m-1$ roots have sum $S-\eta_1$. Their sum of squares is least when all are equal, by Cauchy's inequality. To replace $\eta_1$ by $\tau$, observe that the derivative of $x^2+(S-x)^2/(m-1)$ is $2(mx-S)/(m-1)\ge0$ for $x\ge S/m$.
\end{proof}

\subsection{Two and three indices}\label{blocks}
For $F=t^2-ht+j$, take marks $h/2,h/2$ and an edge of weight $h^2/4-j$. This works precisely for $h\ge0$, $j\le h^2/4$. No other choice enlarges this range, since at fixed sum $h$ the product of the marks is at most $h^2/4$. We may take any two nonnegative marks of sum $h$ and product at least $j$, using the excess for the edge.

For $J=t^3-ft^2+ut+v$ the conditions are
$f\ge0$, $u\le f^2/3$ and $J(d)\le0$, where
\[
 d=\min\{f,(f+\sqrt{f^2-3u})/3\},\qquad \ell=(f-d)/2 .
\]
The choice of $d$ comes from minimizing $J$ on the range of its largest diagonal weight. The largest mark $a$ lies in $[f/3,f]$. Evaluating at $a$ removes the diagonal product and leaves only terms of the form $-b_{ij}(a-d_k)$ and minus the triangle weight. Thus $J(a)\le0$, strictly with a positive triangle. Also $u\le e_2\le f^2/3$, since $2e_2=f^2-\sum_i d_i^2$. We can therefore solve $J'(t)=3t^2-2ft+u=0$. On $[f/3,f]$ the derivative increases, starting at a nonpositive value. This gives the minimum at $d$.

Conversely, we obtain
\[
            J=(t-d)\bigl((t-\ell)^2-(2d\ell+\ell^2-u)\bigr)+J(d).
\]
Use marks $d,\ell,\ell$ and a triangle of weight $-J(d)$. If $d<f$, then $J'(d)=0$ gives $u=2fd-3d^2$, making the edge on the last pair weigh $(d-\ell)^2$. If $d=f$, then $\ell=0$ and $J'(f)=f^2+u\le0$, so the edge weighs $-u\ge0$.

\section{Four eigenvalues}\label{fourth}
\subsection{The quartic test}\label{quartic}
The full cycle of a quartic subtracts just its weight $Z_1$ from the constant. We can therefore approach the quartic test by asking for the largest constant attainable with the other three coefficients fixed.
Write $q=t^4-At^3+Bt^2+Ct+E$, where $A\ge0$. We apply the calculation to a given quartic or $D_hp$ in \eqref{div}. Denote by $W$ the excess over $E$ before adding the full cycle. We seek the largest $W$. Any trial with nonnegative weights and $W\ge0$ gives $q$ by taking $Z_1=W$.
For the given quartic $(A,B,C)=(S,c_2,c_3)$. For the quotient $q=D_hp$ of a quintic, polynomial division gives
\[
           A=S-h,\quad B=c_2-hA,\quad C=c_3+hB,\quad E=L+hC .
\]

\begin{test}[Quartic, including $A=0$]\label{test:quartic}
Use the four indices $2,3,4,5$ in that order. In each trial require all weights, including $Z_1=W$, to be nonnegative. Return the first realization of $q$ or reject if all trials fail. To find the largest excess keep the greatest feasible $W$ before subtracting $Z_1$.
\begin{enumerate}[label=\textup{(\arabic*)}]
\item \emph{Two pairs.} For $r=0$ and each real zero $r$ of $q'$, set $W=-q(r)$. Pair $r$ with each real root of $D_rq$ in turn. Require all four roots to be real and both pair sums to be nonnegative. Use the quadratic construction of Section~\ref{blocks} on each pair.
For $A>0$ also try the pair of quadratics
\[
                  t^2-C/A,\qquad t^2-At+B+C/A
\]
when $0\le C/A$ and $B+C/A\le A^2/4$. For $A=0$, $C=0$, $B\le0$, try $t^2+B/2$ twice. Take $W$ equal to the constant of the product minus $E$.
\item \emph{An isolated mark.} For $a\in[0,A]$ try the endpoints, the zeros of $q'$ and the roots of $3[B-a(A-a)]=(A-a)^2$. Take $W=-q(a)$. Use $a$ as the first mark and realize $D_aq$ by the cubic construction of Section~\ref{blocks} if it passes the conditions there.
\item \emph{An edge.} Put $M(a)=2Aa-3a^2-B$ and $\Delta(a)=M(a)^2/4-q(a)$. Try $a=0,A$ and each zero of $\Delta'$ in $[0,A]$. Put
\[
 f=A-a,\quad x=M(a)/2,\quad j=B-af+x,\quad y=fx-aj-C .
\]
Use marks $a,0,f/2,f/2$, edges $x,f^2/4-j$ on the first and last pairs, a triangle of weight $y$ on the last three indices and $W=\Delta(a)$.
\end{enumerate}
\end{test}

\begin{proof} It suffices to obtain the maximum with one of the constructions in the test. A unit of triangle weight contributes $-t+a$ if it omits the mark $a$. We therefore put all such weight opposite a largest mark. As long as two positive edges meet, the transfer of Section~\ref{setup} removes a weight without lowering the maximum.
Stop as soon as the triangle disappears or no two positive edges meet. In the first case Lemma~\ref{matching} gives two pairs of real roots, each pair of nonnegative sum.

Suppose the triangle remains. The edges are now disjoint. Pair $a$ with its neighbor or, if there is none, with another unused index.

Suppose the partner has a positive mark $b$ and their edge has positive weight $x$. Replace the three weights by $a+s,b-s,x+(b-a)s-s^2$. For small $s>0$ they stay nonnegative and their quadratic is unchanged. The other pair is untouched. A triangle of weight $y>0$ now adds $sy$ to the constant.
This contradicts maximality. Thus either $a$ is isolated or its edge goes to a zero mark. Together with the two pairs of roots this gives three cases.

\paragraph{Two pairs of roots.}
Mark a small interval around each simple real root, choosing the intervals disjoint. The polynomial has opposite signs at the two ends of each interval. For a small increase of the constant these signs persist. If no root is zero and no two are opposite we can choose the intervals so that the pair sums stay positive as well.
The same argument allows a fifth, nonnegative singleton. Thus at a maximum a root is zero, a root is repeated, or two are opposite.
In the first case set $s=0$. In the second, find the real zeros $s$ of $q'$ first. A vertical translation leaves this derivative unchanged, and the only translation giving a root at $s$ is $W=-q(s)$.
When $q(s)\le0$, divide $q(t)-q(s)$ by $t-s$ and test the possible pairs.

If two roots are opposite, we may pair them together since the others sum to $A\ge0$. Their common square $u$ contributes $Au$ to the linear coefficient. For $A>0$ this gives
\[
             (t^2-C/A)(t^2-At+B+C/A).
\]
We need $C/A\ge0$ and $B+C/A\le A^2/4$. For $A=0$ both pair sums are zero. Then $C=0$, $B\le0$, and the two squared roots sum to $-B$. Their product is largest when they are equal, giving $(t^2+B/2)^2$.

\paragraph{An isolated mark.}
For an isolated mark we can factor $q(t)+W=(t-a)J(t)$. Evaluation at $a$ gives $W=-q(a)$, and division gives $J=D_aq$ as in \eqref{div}. We need $W\ge0$. Comparing coefficients gives $f=A-a$ and $u=B-a(A-a)$ for this cubic.

By Section~\ref{blocks}, a positive triangle gives $J(d)<0$. This strict inequality persists for nearby choices satisfying the trace and linear coefficient bounds. If $0<a<A$ and $3u<f^2$, we can change $a$ either way and recompute the cubic. At the largest excess this gives $q'(a)=0$.
We try $0,A$, the real zeros of $q'$ and the real solutions of $3[B-a(A-a)]=(A-a)^2$.

\paragraph{An edge at the omitted mark.}
We now have a positive edge of weight $x$ from $a$ to a zero mark. The remaining pair has trace $f=A-a$. If its quadratic is $t^2-ft+j$, we may give its two marks the common value $f/2$ and its edge the weight $f^2/4-j$. The triangle omits $a$, so with weight $y$ it contributes $-y(t-a)$. Comparing $B,C$ gives
\[
 q(t)+W=(t^2-at-x)(t^2-ft+j)-y(t-a),\qquad
 j=B-af+x,\quad y=fx-aj-C .
\]
The coefficient equations leave $x$ free once $a$ is fixed. Evaluating at $a$ removes $y$ and leaves $-x(a^2-af+j)$. On substituting for $j$ we obtain
\begin{equation*}
 M(a)=2Aa-3a^2-B,\qquad W=x\bigl(M(a)-x\bigr)-q(a).       \tag{Q}\label{opt}
\end{equation*}
Its largest value for unrestricted $x$ occurs at $x=M(a)/2$. To vary $x$ in both directions we need $j<f^2/4$. At equality the derivative $W_x=M(a)-2x=-(a-f/2)^2-x$ is negative. Decreasing $x$ a little would decrease $j$, keep $y>0$ and increase $W$.

Thus $j<f^2/4$ at the maximum. We can vary $x$ in both directions and set $W_x=0$. This gives
\[
                    x=M(a)/2,\qquad j=a(f-a)-x .
\]
After this choice $W=\Delta(a)=M(a)^2/4-q(a)$. All three cycle weights remain positive for small changes of $a$ within $[0,A]$. Hence we try $a=0,A$ and the real stationary points of $\Delta$, where $\Delta'(a)=0$.

The derivative is a cubic. Check the signs of $x,y,W$ and the bound on $j$.

For later use compare $a$ with $f$. The relation for $j$ gives $a^2-fa+j=-x$. Thus at $t=a$ both quadratics have value $-x$. Their derivatives there are $a$ and $2a-f$, so $q'(a)=(A-4a)x-y$. Since $\Delta'(a)=xM'(a)-q'(a)$, we get
\begin{equation*}
 \Delta'(a)=y-(a-f)x .                                      \tag{T}\label{traces}
\end{equation*}
Assume $A>0$ for this comparison. The largest mark $a$ is positive. If $a<A$, then $\Delta'(a)=0$, so $(a-f)x=y>0$. At $a=A$ we already have $a>f=0$, and the derivative is nonnegative since a decrease of $a$ cannot improve the maximum.
These variations require only nonnegative weights. We may allow another mark to exceed $a$. In either case
\[
                a>f,\qquad \sigma=y-(a-f)x\ge0,\qquad f\sigma=0 .
\]
In each case we have obtained the last four rows and columns of
$\mathcal H$, after relabeling within the pairs. This proves
Theorem~\ref{main} in order four.
\end{proof}

\subsection{A criterion in terms of the roots}\label{four}
We now apply Test~\ref{test:quartic} to a list given by its roots. We recover the criterion of \cite[Theorem~1.2 and Proposition~4.2]{Quad}. The zero list is realized by the zero matrix. Otherwise the preliminary checks in Section~\ref{intro} give a positive Perron root. Dividing the list by this root corresponds to dividing a realizing matrix by it, so we may assume that the Perron root is $1$.

\paragraph{Four real eigenvalues.}
Under our normalization the trace condition suffices.
A diagonal matrix settles the case without negative roots. A single negative root $-u$ gives a pair $1,-u$ of trace $1-u\ge0$. This leaves two nonnegative diagonal entries.

For three negative roots $-u_1,-u_2,-u_3$ write $e_j(u)$ for the sum of the products of $j$ of the $u_i$ at distinct indices. We have $e_1(u)\le1$. Since $e_1(u)e_j(u)$ contains every product in $e_{j+1}(u)$, we have $e_{j+1}(u)\le e_j(u)$. Thus all coefficients after the leading one of $(t-1)\prod_i(t+u_i)$ are nonpositive. We can therefore use a nonnegative companion matrix. For a monic polynomial $t^m+\alpha_1t^{m-1}+\cdots+\alpha_m$ we use the companion matrix with ones on the superdiagonal, last row $(-\alpha_m,\ldots,-\alpha_1)$ and zeros elsewhere. The recurrence for $R_j$ gives its characteristic polynomial.

It remains to consider $1,\tau,-u,-v$ with $0<u\le v$ and $\tau\ge0$. If $\tau\ge u$, use the pairs $1,-v$ and $\tau,-u$. Suppose $\tau<u$.
We want to retain $-u,-v$ while changing the other two roots. Start with the pairs $u,-u$ and $1+\tau-u,-v$. They have the same total trace as our list, and each has nonnegative trace because $1+\tau\ge u+v$.

For each pair $r,-s$ take the symmetric block
\[
 \frac12\begin{pmatrix}r-s&r+s\\r+s&r-s\end{pmatrix}.
\]
It is nonnegative. Let $v_1,v_2$ be the nonnegative unit Perron vectors of the two blocks. Use $cv_1v_2^{\mathsf T}$ and its transpose as the off-diagonal blocks.
The vectors $(v_1,0)$ and $(0,v_2)$ span an invariant subspace with matrix $\left(\begin{smallmatrix}u&c\\c&1+\tau-u\end{smallmatrix}\right)$. Taking $c=\sqrt{(1-u)(u-\tau)}$ makes $1$ a root, since the determinant after subtracting the identity is $(u-1)(\tau-u)-c^2=0$. Its trace $1+\tau$ gives the other root $\tau$.

The off-diagonal blocks vanish on the orthogonal directions, which therefore retain $-u,-v$.

\paragraph{A conjugate pair.}
For the rest of this section reserve $a$ for the real part of $z=a+ib$, $b>0$. The remaining roots are $\bar z,1,\tau$. Put
\[
 q(t)=(t-1)(t-\tau)((t-a)^2+b^2),\qquad S=1+\tau+2a,\qquad
 B=c_2,\qquad M(h)=2Sh-3h^2-B .
\]
In \eqref{opt} we now use $h$ for the mark omitted by the triangle.
Every mark lies in $[0,S]$. If $a<-1/2$, then $\tau-S=-1-2a>0$, so even the smaller real root exceeds every mark. For $a\ge-1/2$ the position of $\tau$ relative to $S/4$ will determine which bound to use.

\paragraph{Case 1.} If $a<-1/2$, the condition is
$M(h)\ge2\sqrt{q(h)}$ for some $h\in[S/2,S]$.
Here $0\le S<\tau\le1$, so $q$ is positive throughout $[0,S]$.
The square root comes from a product bound. At a suitable $h$ the number $q(h)+W$ will be a product of two positive numbers of sum $M(h)$. The product is largest when these numbers agree.
For the equality case in Appendix~\ref{geometry}, keep the largest excess $W$. If the list is realizable then $W\ge0$, and we claim that some $h\in[S/2,S]$ satisfies
\begin{equation*}
 M(h)\ \ge\ 2\sqrt{q(h)+W}.                                \tag{E}\label{excess}
\end{equation*}
An isolated mark is excluded since $q+W$ has no zero in $[0,S]$. With an edge at the omitted mark, \eqref{opt} gives $q(h)+W=x^2$ and $2x=M(h)$. Here $h\ge S/2$ by \eqref{traces} if $S>0$, and $h=0$ if $S=0$.

For the two-pair case choose $F$ to have the larger trace $h$ and put $d=S-h$ for the trace of $G$. Then $q+W=FG$. A pair of sum in $[0,S]$ with neither root in this interval straddles the interval. Thus $-F(h)$ and $-G(h)$ are positive.
Since the two constant terms sum to $B-hd$, we have
\[
 -F(h)-G(h)=2hd-h^2-B=M(h),\qquad F(h)G(h)=q(h)+W .
\]
The arithmetic-geometric mean inequality gives \eqref{excess}, hence the stated condition.

Conversely, put $d=S-h$, $x=M(h)/2>0$, $U=x+h(h-d)$ and $W=x^2-q(h)$. We have $U\ge x$ and $W\ge0$.
The identity $2x=2hd-h^2-B$ gives $hd-x-U=B$, and $h+d=S$. The product below therefore agrees with $q+W$ through the term in $t^2$. At $h$ both polynomials equal $x^2$, so the correction is a multiple of $t-h$. We obtain
\[
 q(t)+W=(t^2-ht-x)(t^2-dt-U)-y(t-h).
\]
The first factor has a negative root $\beta$ since its constant is $-x<0$. At $\beta$ the product vanishes, giving $y=(q(\beta)+W)/(h-\beta)>0$ since $\beta<0<\tau$. Use marks $h,0,0,d$, edges $x,U$, triangle $y$ and full cycle $W$.
For the finite test, first restrict $h$ to $[S/2,S]$ with $M(h)\ge0$. The inequality is now equivalent to $M(h)^2/4-q(h)\ge0$. We need only the interval endpoints and the stationary points.

\paragraph{Case 2.} If $a\ge-1/2$ and $\tau>S/4$, the condition is
$3b^2\le(1-a)^2$.
Since $\tau$ is the second largest real root and exceeds the mean, we can apply Lemma~\ref{second}. In the sum of squares, $z^2+\bar z^2=2(a^2-b^2)$. Thus
\[
 1+\tau^2+2(a^2-b^2)\ge \tau^2+(1+2a)^2/3 .
\]
Canceling $\tau^2$ gives the stated condition. Conversely, take the circulant matrix with first row
\[
 \tfrac13\bigl(1+2a,\ 1-a+\sqrt3\,b,\ 1-a-\sqrt3\,b\bigr).
\]
Each row after the first is obtained from the preceding row by shifting its entries one place to the right, with the last entry moving to the front. All entries are nonnegative since $1+2a\ge0$ and $1-a\ge\sqrt3\,b$ by the condition and $|z|\le1$. The row sum is $1$. For $\omega=(-1+i\sqrt3)/2$ the vector $(1,\omega,\omega^2)^{\mathsf T}$ gives the eigenvalue $a+ib$, and its conjugate gives $a-ib$.

Adjoin the nonnegative scalar $\tau$.

\paragraph{Case 3.} If $a\ge-1/2$ and $\tau\le S/4$, the conditions are
\[
 B\le 3S^2/8,\qquad q'(h_0)\le0,\qquad
 h_0=\min\left\{S/2,\frac{S+\sqrt{S^2-8B/3}}4\right\}.
\]
Differentiation removes the unknown constant contributed by the full cycle. We look for a point where all other contributions to the derivative are nonpositive. Order the marks $d_1\ge d_2\ge d_3\ge d_4$. The largest sum of two marks is $d_1+d_2$. Thus at $u=(d_1+d_2)/2$ every pair product $(t-d_i)(t-d_j)$ has derivative $2u-d_i-d_j\ge0$.

We have $B\le e_2\le3S^2/8$ since $\sum_i d_i^2\ge S^2/4$. Also $S/4\le u\le S/2$. At $u$ the product of the four diagonal factors has derivative
\[
 -\frac{(d_1-d_2)^2}{4}(2u-d_3-d_4)\le0 .
\]
Each edge subtracts a nonnegative derivative and each triangle subtracts its weight. Hence $q'(u)\le0$. The quadratic $q''(t)=12t^2-6St+2B$ has its minimum at $S/4$. On our interval it increases from a nonpositive value. Thus $q'$ is smallest at the larger zero of $q''$ or at $S/2$ if that zero lies farther right. This gives $q'(h_0)\le0$.

Conversely, $q''(h_0)\le0$. Since $S/4<1$ and $q''(1)=2|1-z|^2+4(1-\tau)(1-a)>0$, the increase of $q''$ to the right of $S/4$ gives $h_0<1$. Thus $\tau\le S/4\le h_0<1$ and $q(h_0)\le0$.
The two signs we now know suggest taking $-q(h_0)$ as the full cycle and $-q'(h_0)$ as a triangle omitting a mark $h_0$. The remaining polynomial has a double zero at $h_0$.

Put $\ell=S/2-h_0$ and $X=(h_0-\ell)^2-q''(h_0)/2\ge0$. Taylor's formula gives
\[
 q(t)=(t-h_0)^2\bigl((t-\ell)^2-X\bigr)+q'(h_0)(t-h_0)+q(h_0).
\]
Use marks $h_0,h_0,\ell,\ell$, an edge of weight $X$ on the last pair,
a triangle of weight $-q'(h_0)$ omitting the first mark and a full
cycle of weight $-q(h_0)$.

\section{Five eigenvalues}\label{degreefive}
In order four a four-cycle changes only the constant. In order five it leaves one index, say $i$, and adds $-z(t-d_i)$ if its weight is $z$. We can again subtract $z$ from the coefficient $L$ of $t$, but we now add $zd_i$ to the constant. We want to take this gain into account when we maximize the constant at fixed $L$.

If the first mark is isolated, it leaves four indices. Another possibility is to separate two indices from three. We specify which cycles may cross this separation.

\needspace{22\baselineskip}
\begin{proposition}\label{forms}
Fix $S>0,c_2,c_3,L$ for which independent nonnegative weights exist. Among these weights the largest constant coefficient is attained, before inserting the full cycle, by at least one of the following three forms.
\begin{enumerate}[label=\textup{\arabic*.}]
\item A scalar $h\ge0$ on the first index and a quartic $q$ on the other four give $(t-h)q$.

\item A quadratic $F$ on $12$ and a cubic $J$ on $345$ give $FJ-Z(t-r)$. The four-cycle of weight $Z$ leaves either index $1$ or index $5$, whose mark is $r$.

\item An edge of weight $U$ on $23$ joins the pair $12$ to the triple $345$, giving
\[
 (t^2-ft+h)\{t[t(t-a)-x]-U(t-a)\}-Y[t(t-a)-x].
\]
Here the marks are $a,0,0,0,f$, where $a+f=S$ and $a>f\ge0$.
The consecutive edges weigh $x,U,0,-h$, and the triangle on $345$ weighs $Y$. The term $-U(t-a)(t^2-ft+h)$ accounts for the edge and what it leaves on $145$.

\end{enumerate}
The blocks in the first two forms are realizable and $Z\ge0$. In the third form $x,U,-h,Y\ge0$. If $a<S$, we can require
\[ -g-2h\ge (a-f)f,\qquad g=af-c_2 . \]
Zero weights are allowed in all three forms.
\end{proposition}

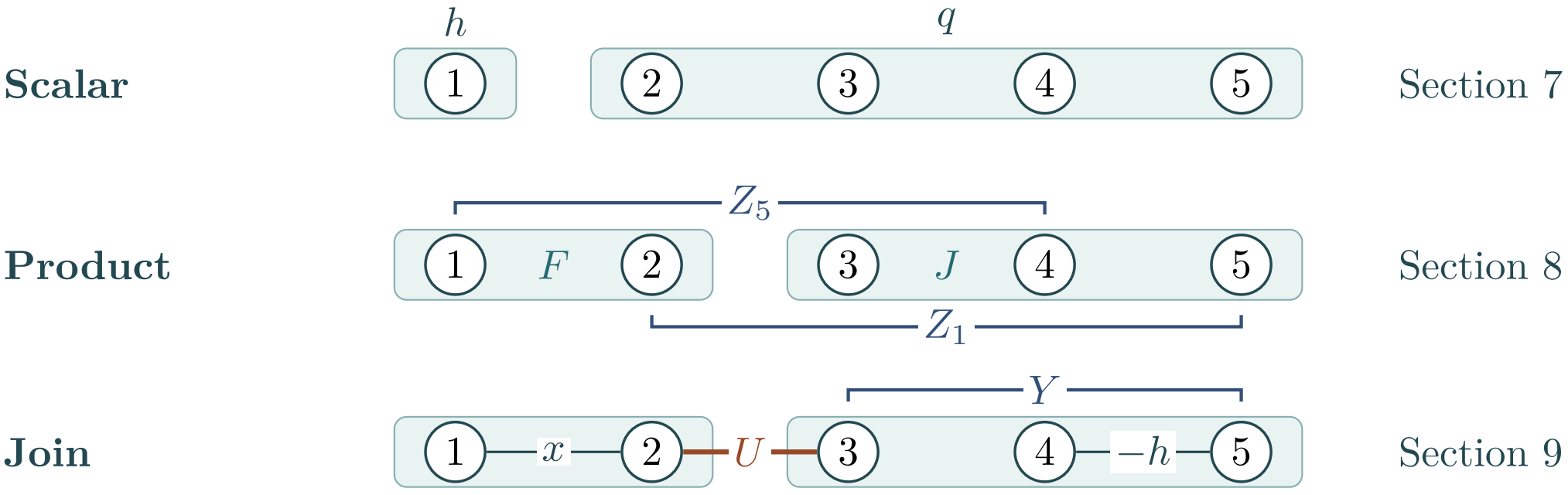
\FormsPicture{A scalar, a product and a join. The shaded sets give the blocks before the indicated cycles are inserted. In the middle row we use at most one of the two brackets.}
We call the three forms in Figure~\ref{shapes} a scalar, a product and a join. To find one of them we count the positive triangles. The reason for doing so is that on five indices no term can contain two triangles. With the marks and edges fixed, the last two coefficients therefore depend affinely on the triangle weights.
In Table~\ref{case-tree} a vertex of a triangle is reached if an edge connects it to one of the two omitted indices.

\begin{table}[!htb]\centering
\caption{Proof of Proposition~\ref{forms}. Read the indented cases after the reduction above them. The two arrows lead to the same argument.}\label{case-tree}
\small\renewcommand{\arraystretch}{1.13}
\begin{tabular*}{\linewidth}{@{}l@{\extracolsep{\fill}}ll@{}}
\toprule
Positive triangles & Reduction & Conclusion \\ \midrule
Any, without edges & Section~\ref{variation} & Scalar \\
None & Lemma~\ref{no:triangle} & Scalar or product \\
One & Lemmas~\ref{incident}--\ref{reached} & At most two vertices reached \\
\quad No vertex & Lemma~\ref{reached} & Product \\
\quad One vertex & Lemmas~\ref{reached}, \ref{single:end} & Scalar or join \\
\quad Two vertices & Lemma~\ref{tworeach:result} & Scalar or $\to$ Lemma~\ref{sharedend} \\
Two & Lemma~\ref{omitmatch} & Inspect the omitted pairs \\
\quad Disjoint pairs & Lemma~\ref{disjointpair} & Product \\
\quad Common index & Lemma~\ref{commonpair} & $\to$ Lemma~\ref{sharedend} \\
\midrule
Both arrows & Lemma~\ref{sharedend} & Product or one value of $L$ \\
Return to the given $L$ & Section~\ref{limit} & Exceptional value avoided \\
\bottomrule
\end{tabular*}
\end{table}

Section~\ref{variation} explains why two triangles suffice when there is no four-cycle. With a positive four-cycle, Lemma~\ref{fourone} gives a scalar or reduces the problem to one triangle. Sections~\ref{scalar}--\ref{choose} recover the entries from the coefficients.

\subsection{No triangles}\label{matchfive}
\begin{lemma}\label{no:triangle}
For $S>0$, weights with no positive triangle give a scalar or a product as in Proposition~\ref{forms}, with the same $S,c_2,c_3,L$ and at least the same constant.
\end{lemma}
\begin{proof}
We set the four-cycles aside for a moment. Our change may increase the linear coefficient, in which case we shall put back more four-cycle weight than we removed. When we put them back we would like to omit a mark at least as large as $d=\max_i d_i$. Thus we can spend at most $S-d$ of the trace on the quadratic factors we split off first.

Let $\eta_1\ge\cdots\ge\eta_5$ be the matching roots. Retain the mark $d$ and set the other four marks to zero, leaving the edges unchanged. The new roots $\xi_i$ in decreasing order satisfy $\xi_i\le\eta_i$ by Lemma~\ref{matching}.
Replacing the sole remaining mark $d$ by $-d$ reflects the roots. Indeed each term in the matching polynomial contains an odd number of diagonal factors. Thus increasing this mark from $-d$ to $d$ takes the ordered list $-\xi_5,\ldots,-\xi_1$ to $\xi_1,\ldots,\xi_5$. By interlacing
\[
 \xi_2+\xi_5\le0,\qquad \xi_3+\xi_4\le0 .
\]
From $(\eta_2,\eta_5),(\eta_3,\eta_4)$ remove each pair of nonnegative sum and realize it as a quadratic. For either such pair,
\[
 0\le\eta_i+\eta_j\le(\eta_i-\xi_i)+(\eta_j-\xi_j).
\]
The pairs are disjoint, so the trace removed is at most $\sum_i(\eta_i-\xi_i)=S-d$. The roots left have sum $D\ge d>0$.

Read the remaining roots in the order
\[
 \eta_1,\quad \underbrace{\eta_5,\eta_2}_{\text{if kept}},\quad
 \underbrace{\eta_4,\eta_3}_{\text{if kept}}.
\]
Their signs alternate weakly and their absolute values decrease weakly. Indeed the negative sum of a retained pair puts its negative root first in absolute value. Between pairs we use $\eta_1+\eta_5,\eta_2+\eta_4,\eta_3\ge0$ from Lemma~\ref{matching}.

A single remaining root gives the scalar $D$.

For three or five roots write $R$ for their monic polynomial. We now show that the odd and even parts of $R$ have interlacing real roots. The roots of $R^*(t)=-R(-t)$ are their negatives. For strictly decreasing positive absolute values, merging the two lists from right to left gives alternately a root of $R$ and one of $R^*$. At each root $u$ of $R^*$ the residue $R(u)/(R^*)'(u)$ is negative, since $R$ has one more root above $u$.

It follows that
\[
 \frac{R(t)}{R^*(t)}=1-\sum_u\frac{c_u}{t-u},\qquad c_u>0 .
\]
Between successive poles this ratio increases from $-\infty$ to $+\infty$, crossing $-1$ and then $1$. To the right of the last pole it increases to $1$ from below, crossing $-1$ once more. The level $-1$ gives $R+R^*=0$, the zeros of the odd part. The level $1$ gives $R-R^*=0$, the zeros of the even part.
Thus the two parts have interlacing real roots. Approximation by strictly decreasing positive absolute values gives weak interlacing for ties or a zero.

We would like to factor off a quadratic. For five roots the odd and even parts need not yet share a pair of roots, but their interlacing tells us how to create one. By symmetry of the two sets of roots we have
\[
 t(t^2-\alpha)(t^2-\beta)-D(t^2-\gamma)(t^2-\delta),\qquad
 \alpha\ge\gamma\ge\beta\ge\delta\ge0.
\]
The odd part contributes $-(\alpha+\beta)$ to the coefficient of $t^3$ and $\alpha\beta$ to that of $t$. Thus we can change the product while fixing the sum. We choose $\gamma$ as one of the new squares, so that the even part supplies the same factor.

The new odd part is $t(t^2-\gamma)(t^2-\alpha-\beta+\gamma)$. The constant is unchanged and $L$ increases by
\[
 \gamma(\alpha+\beta-\gamma)-\alpha\beta=(\alpha-\gamma)(\gamma-\beta)\ge0 .
\]
After removing $t^2-\gamma$ the cubic is $(t-D)(t^2-\delta)-ut$, where $u=(\alpha-\gamma)+(\beta-\delta)\ge0$.
For three roots we already have $t(t^2-\alpha)-D(t^2-\gamma)$ with $\alpha\ge\gamma\ge0$. This gives the same cubic for $\delta=\gamma$, $u=\alpha-\gamma$. In both cases use
\[
 (t-D)(t^2-\delta)-ut=(t-D)(t^2-\delta-u)-Du .
\]
Use the two zero marks for the edge of weight $\delta+u$ and take $Du$ for the triangle. We can put $D$ at an outer endpoint, whether it belongs to this cubic or is the isolated scalar. The four-cycle missing $D$ takes the old total weight plus the increase in $L$.

Each unit of this weight subtracts one from $L$ and adds $D\ge d$ to the constant. Thus the constant has not decreased, and we have a scalar or a product.
\end{proof}

\subsection{Comparing two cycles}\label{variation}
We can correct $L$ by changing a four-cycle if one is positive. We want to compare two changes even when all four-cycles vanish. For this reason we first allow $L$ to vary, charging the square of its deviation from a nearby value.

Write $L_*$ for the required coefficient and $M_*$ for the largest constant there. Fix $S,c_2,c_3$ and maximize
\begin{equation}\label{penalty}
 K-N(L-L_*+N^{-1/4})^2,\qquad N=1,2,\ldots .
\end{equation}
Here $K,L$ refer to the current weights. We write $\widehat p$ for their polynomial, reserving $p$ for the given quintic.
\begin{lemma}\label{penalty:lemma}
A maximum in \eqref{penalty} exists. There $V=0$, $K\ge M_*$, all weights are bounded independently of $N$ and
\[
 L=L_*-N^{-1/4}+O(N^{-1/2}).
\]
In particular $L$ tends to $L_*$ strictly from below.
\end{lemma}
\begin{proof}
Section~\ref{setup} bounds all weights through size three and hence $L_0$. We have $K\le C+SZ-V$ for a fixed $C$ since no mark exceeds $S$. Substituting $L=L_0-Z$ in the square shows that the objective tends to $-\infty$ if $Z$ or $V$ tends to infinity. We can restrict the search to a closed bounded set.

Start from weights attaining $M_*$ at $L_*$. Add $N^{-1/4}$ to a four-cycle omitting a mark $d$ and $dN^{-1/4}$ to $V$. Together they subtract $N^{-1/4}t$ from the polynomial, leaving $K=M_*$ and making the penalty zero.
At a maximum,
\[
             N(L-L_*+N^{-1/4})^2\le K-M_*\le C+SZ-M_* .
\]
With $L=L_0-Z$ the expression inside the square is a bounded quantity minus $Z$. For sufficiently large $Z$ the left side is at least $Z^2/4$, whereas the upper bound is linear. Thus $Z$ is bounded independently of $N$.

Taking square roots gives the estimate. The error is bounded by a fixed multiple of $N^{-1/2}$, so its ratio to $N^{-1/4}$ tends to zero. At the attained $L$ the penalty is fixed. Thus $K$ is maximal there and $V=0$.
\end{proof}
The shift by $N^{-1/4}$ will exclude the exceptional value in Section~\ref{limit}.
\paragraph{No positive edges.}
If $X=0$, put all four-cycles opposite a largest mark $d$. Let $K_0$ denote the constant before adding these cycles.
Changing the position of a triangle can change the weight $L_0-L$ left for the four-cycle. A unit gained in $L_0$ lets us add $d$ to the constant. We therefore compare $K_0+dL_0$, keeping $L_0\ge L$, since the actual constant is $K_0+dL_0-dL$.
A triangle omitting $ij$ contributes $-(t-d_i)(t-d_j)$ per unit of weight. Its contributions to $L_0$ and $K_0+dL_0$ are therefore
\[
 d_i+d_j,\qquad d(d_i+d_j)-d_id_j=d^2-(d-d_i)(d-d_j).
\]
Since both differences in the last product are nonnegative, the second expression is at most $d^2$. The pair of largest marks attains this bound and has largest sum.
Put all the triangles there and restore $L$ with the four-cycle. This isolates $d$. Section~\ref{matchfive} treats $Y=0$.

We can restore $S,c_2,c_3$ after a small change of any one weight by adjusting a positive mark, edge and triangle, in that order. We want a way of comparing the changes without calculating these three corrections each time.

Write $\bar C$ for the complement of $C$ in the five indices.
\needspace{15\baselineskip}
\begin{lemma}\label{variationlemma}
At a maximum of the penalized expression with $S,X,Y>0$ there is
a linear functional $\Phi$ on the polynomials of degree at most four
such that
\begin{equation}
 \Phi(1)=1,\qquad \Phi(t)=r=-2N(L-L_*+N^{-1/4}),\qquad
 \Phi(p_{\bar C})\ge0,\quad\text{with equality if }w_C>0.       \label{test}
\end{equation}
Put $\Phi(t^5)=0$.
Suppose we replace each positive $w_C$ by $w_C+\epsilon u_C$ and leave the zero weights unchanged. If $S,c_2,c_3,L$ stay fixed to first order, then
\[
 \left.\frac{d^2}{d\epsilon^2}\Phi(\widehat p)\right|_{\epsilon=0}\le0 .
\]
\end{lemma}

\begin{proof}
For example, increasing $b_{12}$ by $\epsilon$ changes $\widehat p$ by $-\epsilon p_{345}$, since once $12$ is used we may take any disjoint family on $345$. The same reasoning gives $-p_{\bar C}$ as the derivative with respect to $w_C$. For a mark this follows by differentiating $t-d_i$.

Choose a positive mark, edge and triangle. We restore the trace by changing the mark, then $c_2$ by changing the edge and finally $c_3$ by changing the triangle. Each weight enters the coefficient it corrects with multiplier $-1$ and leaves higher powers alone. The three complementary polynomials are monic of degrees $4,3,2$. Together with $t,1$ they form a basis. Consequently the values in \eqref{test} on $1,t$ determine a unique linear functional if we ask it to vanish on the three complementary polynomials. To first order it ignores the corrections.

After correction the polynomial derivative is $K'+tL'$. The derivative of the expression being maximized is
\[
 K'-2N(L-L_*+N^{-1/4})L'=K'+rL'=\Phi(K'+tL').
\]
For a unit increase of $w_C$ we can therefore apply $\Phi$ directly to $-p_{\bar C}$. A zero weight can only increase, so this derivative is at most zero. A positive weight can also decrease, which forces equality.

It remains to relate a straight line to a variation on which the three coefficients stay fixed exactly. The correction equations are triangular, with diagonal entries $-1$, so they give smooth changes in the chosen positive weights. These weights remain positive for small parameters of either sign.

Write the uncorrected change as $\epsilon \pi_1+\epsilon^2\pi_2+O(\epsilon^3)$. Since $S',c_2',c_3'$ vanish, all three corrections start at order two. Their contributions at that order lie in the span of the three complementary polynomials, so $\Phi$ kills them. The quadratic coefficient in the corrected objective is therefore
\[
 \Phi(\pi_2)-N(L')^2=\Phi(\pi_2)
\]
since $L'=0$ as well. This coefficient is nonpositive at the maximum. The second derivative of $\Phi(\widehat p)$ along the original line is twice this coefficient.
\end{proof}

\paragraph{The quantities used in the comparisons.}
We will apply \eqref{test} to several different sizes of cycles. The four-cycle missing $i$ gives $\Phi(t-d_i)=r-d_i\ge0$. To write down all the triangle tests, observe that $\Phi$ agrees with evaluation at $r$ on linear polynomials. On any monic quadratic the difference from evaluation is the same. Put
\[
 m=r^2-\Phi(t^2),\qquad D_{ij}=\Phi(p_{ij})=(r-d_i)(r-d_j)-b_{ij}-m,
 \qquad M_i=\Phi(p_{\bar i}).
\]
Thus $D_{ij}\ge0$ and $M_i\ge0$. For example, $D_{12}=0$ if the triangle on $345$ is positive, whether or not $b_{12}$ vanishes.
To compare two complements, start with $p_{kj}-p_{ki}=(d_i-d_j)(t-d_k)+b_{ik}-b_{jk}$. For a larger common set $I$ we group terms according to the cycle containing the extra index. Its other indices form a set $B\subseteq I$, empty for a mark. The remaining polynomial is $p_{I\setminus B}$. Thus for $i,j$ outside $I$
\begin{equation}
 p_{I\cup\{j\}}-p_{I\cup\{i\}}=
 \sum_{B\subseteq I}(w_{B\cup\{i\}}-w_{B\cup\{j\}})\,p_{I\setminus B}.
 \label{difference}
\end{equation}
If a four-cycle is positive, its equality gives $r=d_i$ at the omitted index. This is the unique largest mark by Lemma~\ref{omitted}.
\begin{corollary}\label{fixed:test}
At a maximum of $K$ with $S,c_2,c_3,L$ fixed and $S,X,Y,Z>0$, the inequalities and equalities for cycle weights in \eqref{test} hold with $r$ the unique largest mark.
\end{corollary}
\begin{proof}
Use a positive four-cycle to restore $L$ after the three corrections in Lemma~\ref{variationlemma}. If the cycle omits $i$, we ask $\Phi$ to vanish on $t-d_i$, which determines $r=d_i$ by $\Phi(1)=1$. Lemma~\ref{omitted} identifies this mark. Only the first derivative is needed.
\end{proof}

Fix a polynomial $\widehat p$ attaining the maximum in \eqref{penalty}. All its representations have the same $K,L$ and attain the same maximum. Thus we can apply Lemma~\ref{variationlemma} again after a change preserving the polynomial. Only $\Phi(1)$ and $\Phi(t)=r$ are fixed in advance. We may assume $X,Y>0$ for every representation, since either zero case has already been settled.
\begin{lemma}\label{few:triangles}
Choose a representation with largest $Z$. If $Z=0$, one can retain at most two positive triangles. If two are needed, the sums of marks on their omitted pairs differ.
\end{lemma}
\begin{proof}
The bounds in Section~\ref{setup} give the existence of the stated maximum. Suppose $Z=0$ and keep the marks and edges fixed.
Write $y_{ij}$ for the weight of the triangle omitting $ij$. The two equations for the triangles keep
\[
 \sum_{i<j}y_{ij}\quad\text{and}\quad
 \sum_{i<j}(d_i+d_j)y_{ij}
\]
fixed, by the coefficients $c_3,L$. Their columns $(1,d_i+d_j)^{\mathsf T}$ lie in a space of dimension two.
A dependence among the columns of the positive triangles gives a change preserving both equations. Its coefficients sum to zero, so we can vary in either direction until a triangle vanishes. Since no two triangles multiply, $K$ is affine along this change and its maximum at the starting point forces zero slope. Repeat until the columns are independent. There are then at most two triangles, with different omitted mark sums if there are two.
\end{proof}

\paragraph{Indices and scale.}
We choose as few positive triangles as possible among the representations with largest $Z$. The labels $1,2$ will indicate an omitted pair. If we need a second pair, we call it $34$ or $13$ according as the pairs are disjoint or meet. The polynomial is unchanged by these permutations.
The following conventions apply in Sections~\ref{one} and~\ref{two}.
\[
\begin{array}{c|ccccc}
\text{mark} & a&b&c&d&e\\
\text{difference from }r & A=r-a&B=r-b&C=r-c&D=r-d&E=r-e
\end{array}
\]
We write $H$ for the quadratic on the pair $45$. When we change a representation of $\widehat p$, the values $\Phi(t^j)$ for $j\ge2$ need not stay fixed.
When we divide the marks by $s>0$, divide the edges by $s^2$, the triangles by $s^3$ and in general a weight of size $j$ by $s^j$. In the cycle formula every term on $I$ then gives $s^{-|I|}$ times its old value at $st$. Taking $q(t)\mapsto\Phi(q(t/s))$ preserves the signs of the tests and sends $r$ to $r/s$.
We use the same letters for the scaled quantities. Any change preserving the scaled polynomial preserves the original one after multiplying the weights back.

\section{One triangle}\label{one}
\begin{lemma}\label{fourone}
With the choice of Section~\ref{variation}, if $Z>0$ we can isolate a scalar or use a single triangle with $m<0$.
\end{lemma}
\begin{proof}
Suppose $Z>0$. A triangle omitting $ij$ contributes $-p_{ij}$ per unit of weight. Of the two coefficients we are still comparing, $L_0$ increases by $d_i+d_j$ and $K_0$ changes by $b_{ij}-d_id_j$. Any gain in $L_0$ can be used to increase $Z$ by the same amount, adding $r$ times that gain to the constant.
In $K_0+rL_0$ the coefficient of a triangle omitting $ij$ is
\[
 b_{ij}-d_id_j+r(d_i+d_j)=r^2-m-D_{ij}.
\]
It equals $r^2-m$ for every positive triangle by \eqref{test}. We can therefore place their total on the triangle among them with largest $d_i+d_j$ and restore $L$ with the four-cycle.

For a largest mark $d_i=r$ we have $0\le D_{ij}=-b_{ij}-m$, so $m\le0$. If $m=0$, all edges at $i$ vanish and every such $D_{ij}$ is zero. We can now omit the two largest marks, even if the corresponding triangle initially had weight zero. This isolates $i$.
\end{proof}

We are left with one triangle $ijk$ of weight $Y$, omitting $12$. We have either $Z=0$ or $Z>0$ and $m<0$. The pair $12$ has a special role, since it is the only edge that can occur with the triangle in a term of the polynomial.
We call an edge between $12$ and $ijk$ a \emph{join}. Keeping $Z$ maximal, choose as few joins as possible and, subject to this, as few edges as possible. Put
\[
\begin{gathered}
 a=d_1,\quad b=d_2,\quad c_i=d_i,\qquad
 A=r-a,\quad B=r-b,\quad C_i=r-c_i,\\
 x=b_{12},\quad v_i=b_{jk},\qquad
 F=(t-a)(t-b)-x,\quad T=\Phi(tF).
\end{gathered}
\]
The two joins to $i$ have weights $b_{2i},b_{1i}$, and $v_i$ is the weight opposite $i$ within the triangle. We say that $i$ is reached if $b_{2i}+b_{1i}>0$. The positive triangle gives $\Phi(F)=0$, or $m=AB-x$.

The reason for introducing $T$ is that $\Phi((t-c_i)F)=T$ for each of the three marks $c_i$.
We have
\[p_{12i}=(t-c_i)F-b_{2i}(t-a)-b_{1i}(t-b),\]
so $\Phi(F)=0$ and the inequality for $jk$ give
\begin{equation}\label{tri:1}
 T\ge A b_{2i}+B b_{1i},\qquad\text{with equality if }v_i>0.
\end{equation}
We can permute $i,j,k$ and interchange $1,2$.
When comparing specific joins we abbreviate $(c_i,c_j,c_k)$ to $(c,d,e)$, with differences $(C,D,E)$ from $r$. The letters $P,Q$ here and in Section~\ref{two} denote particular edge weights, identified when we fix the labels.

\subsection{Transfers between incident edges}\label{transfers}
Throughout this subsection consider the graph of positive edges other than $12$. A transfer moves weight from one edge to an incident edge and changes $Y$ to keep $c_3$ fixed. Its slope is the rate of change of $L$ per unit transferred.
\begin{lemma}\label{incident}
If two edges in this graph meet, then $Z=0$, $r>\max_i d_i$ and their transfer has nonzero slope. No three edges meet pairwise.
\end{lemma}
\begin{proof}
For any two incident edges in this graph we can keep their sum fixed and vary their difference. This preserves $c_2$, and the equation for $c_3$ determines $Y$ affinely.
The polynomial changes affinely, since neither edge can occur with the other or with the triangle in a determinant term. If the slope of $L$ were zero, \eqref{test} would also give zero slope for $K$. We could continue to an endpoint and remove an edge, since $Y=0$ has been excluded.
For a nonzero slope take the direction in which $L$ increases. If
some mark equals $r$, we can restore $L$ by adding a four-cycle
opposite it, leaving $K$ unchanged by \eqref{test}. This contradicts the
choice of $Z$. Thus whenever two edges other than $12$ meet we have $Z=0$, $r$
exceeds every mark and the slope is nonzero. Three pairwise
intersecting edges would allow a plane of changes at fixed sum,
including one with slope zero. Hence the degree of each vertex is
at most two and the edges cannot form a triangle.
\end{proof}
\begin{lemma}\label{alternation}
Along a path with vertices $i_1,\ldots,i_5$ in this graph, the three successive forward transfers have alternating slopes. With $R_s=r-d_{i_s}$ we have
\[
 R_3\le R_1+R_5 .
\]
In particular the graph contains no cycle of length five.
\end{lemma}
\begin{proof}
We next compare the signs of two slopes $l,l'$. For transfer parameters $u,v$ the quadratic part of $\Phi(\widehat p)$ has the form $B_0uv$, since setting either parameter to zero gives an affine change. The equation for keeping $L$ fixed to first order is $lu+l'v=0$. On substituting $(u,v)=(l'\epsilon,-l\epsilon)$, Lemma~\ref{variationlemma} gives $-ll'B_0\le0$.
Thus a nonzero $B_0$ has the sign of $ll'$.

Number the forward transfers $1,2,3$ in path order. Only products of disjoint edges contribute to $B_0$, each with the factor $R_s$ at the unused vertex. For example, in the first two transfers the first edge decreases and the third increases. The mixed coefficient is therefore $-R_5$. All three comparisons give
\[
\begin{array}{c|ccc}
  \text{transfers} &(1,2)&(2,3)&(1,3)\\ \hline
  B_0 &-R_5&-R_1&R_5-R_3+R_1 .
\end{array}
\]
All $R_s$ are positive by Lemma~\ref{incident}. Consecutive slopes have opposite signs, which excludes a cycle of odd length five. The first and last slopes have the same sign, so their mixed coefficient is nonnegative. This gives the stated bound on $R_3$.
\end{proof}

\begin{lemma}\label{crossjoins}
Suppose $P=b_{2i}>0$, $Q=b_{1j}>0$ and $b_{2k}=v_j=0$. If $C>0$ and either $x>0$ or $T>AP$, then $A>C+E$ and $P<-m$.
\end{lemma}
\begin{proof}
Deleting $1j$ leaves the edge $2i$ and the isolated vertex $k$. We can therefore compare the equality for $1j$ with the inequality for $jk$ by writing $p_{2i}$ in terms of $F$.
Put $U_2=D_{2i}$.
Using $p_{2i}=F+(a-c)(t-b)+x-P$ we obtain
\[0=\Phi((t-e)p_{2i})=T+(a-c)(rB-m)+r(x-P)-eU_2.\]
Here $(a-c)B+x-P=U_2$. Using $x=AB-m$ and \eqref{tri:1}, we find
\begin{equation}\label{tri:2}
 T-AP=(A-E)U_2-xC\ge0.
\end{equation}
Suppose $C>0$ and either $x>0$ or $T>AP$. Then $(A-E)U_2=xC+T-AP>0$, so $A>E$. Since $D_{2k}\ge0$ gives $x\ge B(A-E)$, we obtain $U_2\ge BC$. Write $M=-m$. Thus $U_2=BC+M-P$ gives $M\ge P>0$. Substitution in \eqref{tri:2} yields
\begin{equation}\label{tri:3}
 (A-C-E)(M-P)\ge C(P+BE)>0,
 \qquad\text{so } A>C+E,\ P<M.
\end{equation}
Both factors on the left are now strictly positive since we already know $M-P\ge0$.
\end{proof}

\begin{lemma}\label{same:end}
If two vertices $i,j$ are reached from the same end, at least one of them is also reached from the other end.
\end{lemma}
\begin{proof}
Suppose $b_{2i},b_{2j}>0$ and $b_{1i}=b_{1j}=0$.

The identity
\[
 2(b_{2i}c_j+b_{2j}c_i)=(b_{2i}+b_{2j})(c_i+c_j)-(b_{2i}-b_{2j})(c_i-c_j)
\]
suggests how to vary the two joins. For $b_{2i}v_i+b_{2j}v_j$ we have the same formula with a plus sign between the products.
Keep the sums of the three pairs fixed. If $b_{2i}\ne b_{2j}$, multiply $b_{2i}-b_{2j}$ by $\alpha\ge1$ and divide $c_i-c_j,v_i-v_j$ by $\alpha$ until one join vanishes. At a tie, first equalize the marks and the two internal weights with the joins fixed, then move all the join weight to one edge. Both operations preserve the two expressions above.

We still have to preserve the terms in which $i,j$ occur as a pair. Since $4c_ic_j=(c_i+c_j)^2-(c_i-c_j)^2$, we can add the gain in $c_ic_j$ to $v_k$.
All terms involving joins are now unchanged. Keep $Y-v_ic_i-v_jc_j$ fixed to preserve the multiple of $F$. A first zero of $Y$ would give an excluded representation. We have removed a join, contrary to our choice.
\end{proof}

\begin{lemma}\label{reached}
At most two vertices are reached. If none is reached we have a product. If just one is reached we can isolate a scalar or reduce to the configuration of Section~\ref{join}.
\end{lemma}
\begin{proof}
\textit{Three vertices.}
Suppose all three vertices are reached. At least two are reached from the same end, say $2$. By Lemma~\ref{same:end} one of these two is reached from $1$ as well. Since $2$ already has degree two by Lemma~\ref{incident}, the last vertex is reached from $1$.
The path is $j,2,i,1,k$. Only its endpoints can still be joined, and a five-cycle is excluded. Comparing $2i$ with $2j$ and $1i$ with $1k$ gives
\[
 E b_{1i}=(C-D)D_{1k},\qquad D b_{2i}=(C-E)D_{2j}.
\]
Since $E,D>0$, the left sides are positive. Thus $D_{1k},D_{2j}>0$ and $C>D,E$. Apply \eqref{tri:2} to $b_{1k},b_{2i}$ after interchanging $1,2$, and then to $b_{2j},b_{1i}$. We get $B\ge D$, $A\ge E$.
If $x=0$, then $D_{1k}=A(E-B)-b_{1k}>0$ and $D_{2j}=B(D-A)-b_{2j}>0$, giving $B<E\le A<D\le B$.
Hence $x>0$, and \eqref{tri:3} in the two orders gives $B>E$, $A>D$.
Compare the first and last forward transfers along $j,2,i,1,k$. They have the same sign by Lemma~\ref{alternation}. But the first has slope $-(C-D)(B-E)-b_{1i}<0$ and the last has slope $(C-E)(A-D)+b_{2i}>0$.

\smallskip\noindent\textit{At most one vertex.}
If there is no join we have a product. Suppose only $i$ is reached. An internal edge through $i$ would give $T=0$ by \eqref{tri:1} at an unreached vertex. Its meeting a join would also give $A,B>0$, contrary to \eqref{tri:1} at $i$.
If $b_{2i},b_{1i}>0$, their contributions have common factor $-p_{jk}$. The other factor is $b_{2i}(t-a)+b_{1i}(t-b)$. This equals $(b_{2i}+b_{1i})(t-a')$ for $a'=(b_{2i}a+b_{1i}b)/(b_{2i}+b_{1i})$.
Replace $a$ by $a'$ at fixed $a+b,F$ and move $b_{1i}$ to $b_{2i}$. This preserves the polynomial. Since $a'$ lies between $a,b$, the product of the two marks increases weakly and so does $x$. With only one join left we can call it $b_{2i}$. Then $x=0$ gives $m=AB\ge0$, excluding the remaining case $Z>0$. Thus $a$ is isolated if $x=0$. We treat $x>0$ in Section~\ref{join}.
\end{proof}

\subsection{Joins reaching two vertices}\label{tworeached}
\begin{lemma}\label{tworeach:result}
If two vertices are reached, we can isolate a scalar or pass to the hypotheses of Lemma~\ref{sharedend} in Section~\ref{shared}.
\end{lemma}
\begin{proof}
Call the reached vertices $i,j$ and the remaining one $k$. By Lemma~\ref{same:end} both ends are used. By interchanging them if needed we can take $P=b_{2i}>0$, $Q=b_{1j}>0$. There may also be joins $b_{1i},b_{2j}$.
An edge $ij$ would give $T=0$ by \eqref{tri:1} at $k$, yet meeting a join would give $A,B>0$ by Lemma~\ref{incident}, contradicting $T\ge AP$. Hence $v_k=0$. Only $jk,ik$ of weights $v_i,v_j$ can occur inside the triangle. Put
\[
 I=D_{jk},\qquad U_1=D_{1j},\qquad U_2=D_{2i},\qquad M=-m.
\]

The complement of $1j$ now has polynomial $(t-e)p_{2i}-v_j(t-b)$. Interchanging the ends gives the polynomial on the complement of $2i$.
The join equalities and, for $x>0$, the difference of the equalities for $12,2i$ give
\begin{equation}\label{tri:4}
 \begin{aligned}
 T&=(C-A)m+Bv_j-EU_2=(D-B)m+Av_i-EU_1,\\
 Y&=(C-A)I+EQ-Dv_j \qquad(x>0).
 \end{aligned}
\end{equation}
We first exclude a positive $x$ or a third join when $v_iv_j=0$. We then exclude $v_iv_j>0$. This leaves a change of triangle in which we can list every edge explicitly.

\paragraph{One or both internal edges vanish.}
Up to symmetry assume $v_j=0$. The desired change of triangle will be possible once we know that the only positive edges are $2i,1j$ and possibly $jk$. Thus we have to exclude $x>0$ and a third join.
If a third join occurs take $b_{1i}>0$. When $v_i=0$ we can interchange the ends and $i,j$ together. When $v_i>0$, the edges $1j,jk$ already use the two available places at $j$ by Lemma~\ref{incident}. Assume $x>0$ or $b_{1i}>0$.

Before applying \eqref{tri:3} we have to check the strict inequalities on the marks.
If $D=0$, no edges meet after removing $12$. Hence $v_i=b_{1i}=b_{2j}=0$
and $x>0$. Interchanging the ends in \eqref{tri:4} gives
$0<Y=-BD_{ik}+EP$. Comparing $1k$ with $1j$ gives $0\le-EU_2$.
Here $E>0$ by the strict inequality for $Y$, so $U_2=0$, and \eqref{tri:2} gives $C=0$ since $x>0$. Similarly $C=0$ gives $U_1=D=0$. Thus $P=Q=-m$, $AP=BQ$ and $a=b$. Also $Y=(E-A)P>0$ implies $a>e\ge0$. Since the largest marks tie, $Z=0$.
The terms involving only one of the two joins now contain $(t-a)+(t-b)$ with a common factor, and their product term is $PQ(t-e)$. Thus varying $a,b$ oppositely at fixed $F$ preserves $\widehat p$ but violates $AP=BQ$ at the same $r$.

Now take $C,D>0$. If $b_{1i}>0$, then $B>0$ and \eqref{tri:1} gives $T>AP$.
In either case \eqref{tri:3} applies. Thus $x,U_2>0$, $A>C+E$ and $P<M$.
With $v_j=0$, \eqref{tri:4} reads $EQ=Y+(A-C)I$. Since $A-C>E$, we get $E>0$ and $I<Q$. If $v_i=0$, then $I=DE+M\ge M$, whereas \eqref{tri:3} with the ends interchanged gives $Q<M$. For $v_i>0$ a third join $b_{1i}>0$ would give $Y=(C-B)I$ by comparison of $12$ with $1i$. Thus $C>B$ and $A>C+E>B+E$, contrary to Lemma~\ref{alternation} on $2,i,1,j,k$.

We are left with $v_i>0$ and no further join. We use three mark comparisons to eliminate $d$ and bound $Q$.
Put
$S_0=T-BQ=AP-BQ\ge0$. Since $c>a+E$, we have $M_i=0$.
For the comparison of $j$ and $k$, deleting $j$ leaves $k$ isolated, whereas deleting $k$ leaves the edge $1j$ of weight $Q$. Thus
\[
 p_{\bar j}=(t-e)p_{12i},\qquad p_{\bar k}=(t-d)p_{12i}-Qp_{2i}.
\]
Applying $\Phi$ to the difference gives $(d-e)(T-AP)+QU_2=QU_2$ by \eqref{tri:1} since $v_i>0$. With the other two comparisons from \eqref{difference} we obtain
\[
 M_j-M_k=QU_2>0,\quad M_i-M_k=(E-C)S_0+PU_1,\quad M_2-M_i=x I-A Y.
\]
Since $M_j>M_k\ge0$, we have $d=0$. The middle comparison gives $PU_1\le(C-E)S_0<rAP$ since $C<r$ and $S_0\le AP$. Thus $0\le U_1=Ar+M-Q<Ar$, or $0<Q-M\le Ar$.

Put $R=A-C+x/A>E$. In $xI\ge AY$ substitute $Y=EQ-(A-C)I$, giving $RI\ge EQ$. In $S_0=T-BQ$ use \eqref{tri:4} and $v_i=rE+M-I$ to get $AI+aM=(E-B)(Q-M)-S_0$.
We now have a lower and an upper bound for $AI$. The former gives $R(AI+aM)\ge E(AQ+aM)$ since $R>E$, and the latter uses $S_0\ge0$.
Since $Q,v_i$ meet, $B>0$. We obtain
\[
 A+M/A\le \frac{AQ+aM}{Q-M}
 \le\frac{R(AI+aM)}{E(Q-M)}
 \le (1-B/E)R<R-B=A-C+M/A.
\]
This contradiction leaves $x=0$ with precisely the two chosen joins.

\paragraph{Both internal edges are positive.}
We use the middle transfer on the path $2,i,k,j,1$ to offset changes in $L$. There are no further joins by Lemma~\ref{incident}, so \eqref{tri:1} gives $T=AP=BQ$. Moving weight from $v_j$ to $v_i$ and correcting $Y$ changes $L$ through the two products $v_iP,v_jQ$.
Write $P=Bu,Q=Au$. The transfer from $v_j$ to $v_i$ has slope $P-Q$,
which we take positive by interchanging the ends.
Indeed the slope is nonzero by Lemma~\ref{incident}.

Suppose $U_1=0$. We could then move a small weight $\eta>0$ from the original triangle to the one omitting $1j$ with zero change in $K+rL$ by \eqref{test}. As $P-Q\ne0$, choose $\epsilon$ so that replacing $v_i,v_j$ by $v_i+\epsilon,v_j-\epsilon$ and correcting $Y$ restores $L$.

Both changes together are affine. Indeed the only edge weights multiplying the two triangle weights are $x,Q$, and we have kept them fixed.
Thus $K$ stays fixed as well. At this same polynomial $r$ is fixed, the original triangle still gives $m=AB-x$, and $jk$ still gives $T=AP$. These fix $\Phi$ through degree three.
The joins $2i,1j$ remain positive as well. In their complementary polynomials the changes are $-\epsilon(t-a)$ and $\epsilon(t-b)-\eta$, respectively. Applying $\Phi$ gives
\[
             -A\epsilon=0,\qquad B\epsilon-\eta=0.
\]
Since $A>0$, this gives $\epsilon=\eta=0$, a contradiction. Hence $U_1>0$. Interchanging the ends gives $U_2>0$.

Since $M_i-M_k=PU_1>0$ and $M_j-M_k=QU_2>0$, both $M_i,M_j$ are positive. Thus $c=d=0$. The transfer from $P$ to $v_j$ immediately precedes the one from $v_j$ to $v_i$ on the path $2,i,k,j,1$. By Lemma~\ref{alternation},
\[
 0>x-v_i+b(b-e)=I-B(a+b-e).
\]
For $x=0$, \eqref{tri:4} gives $v_i=(b-e)(b-u)$ with $U_1=A(b-u)>0$,
so $b>u$ and $v_i>0$ gives $b>e$. The slope would be $(b-e)u>0$.

Suppose $x,b>0$. The strict slope inequality gives $a+b-e>0$. We use this sign to construct a variation whose constant has positive second derivative.
Change $a$ by a small signed $\epsilon$ at fixed $a+b,F$.
This adds $(b-a)\epsilon-\epsilon^2$ to $x$. Add $(P-Q)\epsilon$
to $Y$. The polynomial changes affinely with derivative
$P(p_{jk}-F)-Q(p_{ik}-F)$ and $L$ has slope $(P-Q)(a+b-e)$.
For an additional transfer $\tau$ from $v_j$ to $v_i$ the extra change in $\widehat p$ is
\[
  \tau\{P(t-a-\epsilon)-Q(t-b+\epsilon)\}.
\]
Thus $\tau=-(a+b-e)\epsilon$ fixes $L$ exactly. The mixed term $-(P+Q)\epsilon\tau$ gives the positive quadratic term $(P+Q)(a+b-e)\epsilon^2$ in $K$, since $I\ge0$ implies $a+b-e>0$. One sign of $\epsilon$ therefore improves $K$.
Thus $b=0$, and \eqref{tri:4} gives $Y/r=Eu-v_i=-EU_1/A-eu<0$.
Since $Y>0$, this excludes the case.

\paragraph{Changing the triangle.}
Up to interchange of the ends we have only $x=v_j=0$ with no further
join. Now $m=AB$, and the pair inequalities at the joins give
$A,B>0$. Hence $r$ exceeds all marks and $a\ge e$ by $D_{2k}\ge0$.

We now want the edge $1j$ to disappear. Its complementary polynomial is $(t-e)p_{2i}$. Replacing $e$ by $a$ would give the complement of $jk$. The difference has the right sign for another triangle, since $a\ge e$. We have
\[
 -Q(t-e)p_{2i}=-Q(t-a)p_{2i}-(a-e)Qp_{2i}.
\]
The two terms on the right correspond to $jk$ and $1jk$.
Move $Q$ to $v_i$ and put $(a-e)Q$ on $1jk$. If $a=e$ this isolates $1$. Otherwise the two positive triangles omit $12,2i$. Applying Lemma~\ref{variationlemma} again at the same $r$ gives $D_{2i}=D_{12}=0$ and hence $P=B(a-c)>0$. Read $2,1,i,j,k$ as $1,2,3,4,5$, respectively. The new marks are $b,a,c,d,e$ with $a>c$. The omitted pairs are now $12,13$ and the only positive edges are $13$ and $45$. Since $r$ exceeds all marks, $Z=0$. This gives the hypotheses of Lemma~\ref{sharedend}.
\end{proof}
\SwitchPicture{The second triangle appears when $a>e$. The two omitted pairs then share the original index $2$, labeled $1$ in the lower row.}

\needspace{9\baselineskip}
\subsection{A single joining edge}\label{join}
Number $1,2,i,j,k$ as $1,2,3,4,5$, with $2i$ the only join. We have marks $a,b,c,d,e$, edges $12,23,45$ of weights $x,P,w$ with $x,P>0$ and a triangle on $345$ of weight $Y>0$. Either $Z=0$ or $Z>0$ and $m<0$.
\begin{lemma}\label{single:end}
In this configuration we can split off a scalar or obtain the third form of Proposition~\ref{forms}. In the latter construction, if $a$ tends to $S/2$ with $S>0$ and $c_2$ fixed, then the joining weight tends to zero.
\end{lemma}
\begin{proof}
The third form of Proposition~\ref{forms} asks for three zero diagonal entries. The first pair will give one of them. The last pair will tell us whether we can obtain the other two or should seek a root leaving a realizable quartic.
\paragraph{The first pair.}
We first compare the possible diagonal entries at $1,2$ with the one at $3$. The complements of $12$ and $23$ have polynomials $(t-c)p_{45}-Y$ and $(t-a)p_{45}$. Their difference contains only the quadratic on the last pair and $Y$.
Comparing $12$ with $23$ and then $13$ with $23$ gives
$Y=(a-c)D_{45}$ and $(a-b)D_{45}\ge0$. Since $Y>0$ and $D_{45}\ge0$, we have $D_{45}>0$, $a>c$ and $a\ge b$.
If $b>0$, then both first marks are positive, so
$0=M_1-M_2=Z_2-Z_1-PD_{45}$ by the equality for $12$. Hence $Z_2>0$, making $b$ the unique largest mark in contradiction with $a\ge b$. Thus $b=0$. Interchange $d,e$ if necessary so that a four-cycle
can omit only $a$ or $e$. Put
\[
\begin{gathered}
 f=d+e=2s,\quad h=de-w,\quad F=t(t-a)-x,\quad H=t^2-ft+h,\\
 \widehat p=H[(t-c)F-P(t-a)]-YF-Z_1(t-a)-Z_5(t-e),\\
 A=r-a,\quad \kappa=a-c,\quad \delta=f-a,\quad
 z=-F(r),\quad \beta=H(r),\quad D_{45}=z+\beta>0 .
\end{gathered}
\]
The triangle and the edge $23$ give $\Phi(F)=\Phi((t-a)H)=0$.
In particular $\Phi(tH)=aD_{45}$. To find $\Phi(tF)$, use $F-H=(f-a)t-x-h$ and $\Phi(t^2)=ar+x$.
As $p_{123}=(t-c)F-P(t-a)$, the inequality for $45$ gives
\[
 T:=\Phi(tF)=(f-r)x-Ah=(f-r)z-A\beta\ge AP,
 \qquad T=AP\text{ if }w>0 .
\]
Subtracting the complementary quartics gives
\[
\begin{aligned}
 M_1-M_3&=(x-P-\kappa A)D_{45}-Z_1,\\
 M_3-M_4&=(c-d)T+P(x-eA)+Z_4 ,
\end{aligned}
\]
and similarly with $4,5$ interchanged. Here $x-eA=D_{15}\ge0$.
For the first identity we used $\Phi(tH)=aD_{45}$ and $Y=\kappa D_{45}$.

\paragraph{The last pair.}
To make the fourth mark zero we need $h\le0$, since then we can use $d=0,e=f,w=-h$. We therefore examine the sign of $h$. If $Z_5>0$ the last mark occurs outside $H$ as well, so we consider this case first.
Suppose $Z_5>0$, so $r=e>a$. If $d=0$, then $T=Aw\ge AP$ gives $w\ge P$, and $M_1=0\le M_3$ gives $x\le P+\kappa A$. Hence $D_{45}=x-eA-w\le(\kappa-e)A<0$, a contradiction. Thus $d>0$. If $w>0$ we could increase $e$ slightly, reducing $d$ and adjusting $w$ at fixed $f,h$. This would increase the constant by $Z_5$ times the increase in $e$. Hence $w=0$, $h>0$, $\beta=0$ and $z=D_{45}>0$.

If $Z_5=0$, take $d=e=s$ at fixed $H$. This increases $de$ weakly, so the new edge $w=s^2-h$ is nonnegative. For $f=0$, the inequality
$T\ge0$ forces $w>0$, $A>0$, so $Z_1=0$. Then $M_3-M_4>0$ forces
$c=0$. This gives the third construction with $a=S$.

Take $f>0$. Now $M_4=M_5=0$. If $s\ge c$, then
\[
 P(x-sA)\ge(s-c)T\ge(s-c)AP
\]
by $M_3\ge0$. This gives $x\ge(f-c)A$, which also follows from $x\ge sA$ when $s<c$. If $w=0$, we have
$h=s^2$ and $T\ge AP$ gives $r\le f$. If $w>0$ and $A=0$, then
$T=0$ gives $a=f$. Again $h>0$. Indeed, if $Z_1=0$, the equality
$M_1=M_4$ gives $Ph=xD_{45}$. If $Z_1>0$, a value $h\le0$ would allow
$d=0$, $e=f=a$, contrary to Lemma~\ref{omitted}.

For $w,A>0$ the two expressions for $T$ are equal to $AP$. Dividing by $A$ gives $h=(f-r)x/A-P$, so it is natural to use $x/A$ as a variable.
Then $Z_1=0$. Put $t_0=x/A$. Using $T,D_{45}$ and $M_1=M_4$ we obtain
\[
 D_{45}=\delta(t_0-r)-P,\qquad
 [P-A(t_0-\kappa)]D_{45}=PA(t_0-f+c).
\]
The bracket is nonnegative by $M_3\ge0$. If $\delta\ge0$, then $D_{45}>0$ gives $t_0>r$ and
$\delta(t_0-r)>P\ge A(t_0-\kappa)\ge A(t_0-r)$. Thus $\delta>A$.
The bracket is strictly smaller than $P$, so the second identity gives
$h-a\delta+\kappa A=D_{45}-A(t_0-f+c)>0$. Since $a\ge\kappa>0$ and $\delta>A$, we obtain $h>0$ and $r<f$.

\paragraph{When the join remains.}
We now obtain the last row of Figure~\ref{shapes}. Keep $w,A>0$ and suppose $f<a$. To use that row we first need $c=0$. If $c>0$, then $M_1=M_3=M_4=0$. The two mark comparisons give $x=P+\kappa A$ and $x=(f-c)A$, hence $P=A\delta<0$.
Thus $c=0$. Write $k=a-f>0$. We know $t_0\ge f$ from $x\ge(f-c)A$. If $t_0\ge a$, the bracket in the preceding identity is at most $P$, so $D_{45}\ge A(t_0-f)\ge Ak$. But $D_{45}=k(r-t_0)-P<Ak$. Thus $f\le t_0<a$. By $T=AP$ we get $h=-(k+A)t_0-P<0$. Use marks $0,f$ and the edge $-h$, keeping $H$ fixed. This gives the third form with joining weight $P$. For $g=af-c_2=x+P-h$ we obtain
\[
                        v=-g-2h=kt_0\ge kf .
\]
We will also need to know what happens at equality of the two end marks.
Keep $S>0$ and $c_2$ fixed and let $a$ tend to $S/2$. Since $f=S-a\le t_0<a$, we have $t_0\to S/2$. By $\sum d_i^2\ge S^2/5$,
\[
  x\le X=e_2-c_2\le 2S^2/5-c_2 .
\]
Thus $A=x/t_0$ and $r=a+A$ stay bounded. As $k=a-f\to0$, the bound $0<P<k(r-t_0)$ gives $P\to0$. Thus every limiting realization is a product.

\paragraph{Locating a real root.}
The preceding cases give either the join or the inequalities $h>0$, $r\le f$. In the latter case the signs of $\widehat p$ at an end mark and at the larger zero of $F$ will locate a root $\lambda$ with $X_{\lambda}=-F(\lambda)>0$.
Both roots of $H$ are positive since $h>0$, $d+e>0$ and the discriminant is $(d-e)^2+4w$. For $Z_5=0$ we can use these roots as marks with $w=0$ without changing $\widehat p$, hence without changing $r$. For $Z_5>0$ we already have $w=0$. Thus both roots are at most $r$ and $\beta\ge0$. From $T\ge AP$ we get $(f-r)z\ge A(P+\beta)$, so $z>0$ if $A>0$ and $z=x>0$ otherwise.

As in \cite[Proposition~3.1]{Quad}, we use an eigenvalue of a principal
block to locate a real root. Let $\theta$ be the larger root of $F$.
Since $F(r)=-z<0$, we have $\theta>r$ and $H(\theta)>0$. Hence
\[
 \widehat p(\theta)=-P(\theta-a)H(\theta)-Z_1(\theta-a)-Z_5(\theta-e)<0 .
\]
If $Z_5>0$, then $\widehat p(e)=YD_{45}>0$. Otherwise
$\widehat p(a)=\kappa x(x-\delta A)>0$ since $x\ge(f-c)A$ and $x>0$.
There is a real root $\lambda$ strictly between the indicated mark
and $\theta$. The interval matrix has Perron root $\rho>\theta$,
since $\widehat p$ is monic and $\widehat p(\theta)<0$. Put $q=\lambda-a>0$ and
$X_{\lambda}=-F(\lambda)>0$.

To realize the quartic we will need either $q<s$ or $Y>q^3$. Suppose $q\ge s$. We will show that $q<\kappa$ and $r=a$. Together with $x>\lambda q$ this gives $Y=\kappa D_{45}\ge\kappa x>q^3$.

In the original last pair, both marks are positive, either by $d>0$ when $Z_5>0$ or by equalization when $Z_5=0$.
We average the comparisons of $M_3$ with $M_4=M_5=0$ and use $M_1=0$.
With $\Psi =\beta-A(r-s)$ we find
\[
 P\Psi +Z_1=(z+A(A+c))D_{45}-(s-c)T+Z_5/2
 \ge z[z+A^2-s(f-r)]>zX_{\lambda} .
\]
For the first inequality use $D_{45}\ge z$ and $0\le T\le(f-r)z$. For the strict inequality use $z-X_{\lambda}=\lambda q-rA\ge(s-A)(r+s)$ and
\[
 (s-A)(r+s)+A^2-s(f-r)=(s-A)^2+(r-s)(2s-A)>0 .
\]
Here $r\ge s$ and $2s\ge r>A$. As $h\le s^2$, we have $\beta\le(r-s)^2$, hence $\Psi \le(a-s)(r-s)$. The positivity of $P\Psi +Z_1$ forces $a>s$ when $Z_1=0$. When $Z_1>0$, this follows from Lemma~\ref{omitted}. Thus $\lambda=a+q>2s\ge r$, so $H(\lambda)>\beta$ and
\[
 qH(\lambda)\ge s[a^2-(s^2-h)]\ge ah\ge a\beta .
\]
Indeed $H(t)=(t-s)^2-s^2+h$, $\lambda-s\ge a$, and $s(a^2-s^2+h)-ah=(a-s)(s(a+s)-h)>0$. Also $\beta\le h$ since $r\le f$. Evaluation at $\lambda$ gives
\[
 \kappa X_{\lambda}D_{45}=(\lambda-c)X_{\lambda}H(\lambda)+PqH(\lambda)
                   +Z_1q+Z_5(\lambda-e).
\]
The first term on the right is at least $\kappa X_{\lambda}\beta$ and the
last is nonnegative. Also $P\beta+Z_1\ge P\Psi +Z_1>zX_{\lambda}$. If $Z_1=0$,
then $PqH(\lambda)\ge aP\beta>\kappa zX_{\lambda}$. If $q\ge\kappa$, then
$PqH(\lambda)+qZ_1\ge\kappa(P\beta+Z_1)>\kappa zX_{\lambda}$.
Both contradict $D_{45}=\beta+z$. Thus $Z_1>0$, $r=a$, $q<\kappa$
and $Y=\kappa D_{45}\ge\kappa x>q^3$ since $x>\lambda q$.

\paragraph{The four remaining roots.}
Let $q_4=\widehat p/(t-\lambda)$. We will construct a quartic with the same nonconstant coefficients and a root $\zeta $ in $[0,\rho)$. It will exceed $q_4$ by $-q_4(\zeta )$, exactly the weight we can subtract with a four-cycle if $q_4(\zeta )\le0$.
The trace $f+c-q$ is positive, since $q\ge s$ implies $q<\kappa\le f$. Also $\widehat p(0)=h(cx+aP)+xY+aZ_1+eZ_5>0$, so $q_4(0)<0$. Nonreal roots occur in conjugate pairs with positive product. Thus if $q_4$ has a second positive root, it has three positive roots counted with multiplicity and one negative root. Pair the negative root with $\rho$ and use the other two as scalars. Otherwise $q_4(\zeta )<0$ for $0\le \zeta <\rho$.

If $q\le c$, the two roots of $H$ leave trace $c-q\ge0$ for the last pair. Put $R=(t-c)F-P(t-a)$ and choose a root $\zeta $ of $H$.
Then $0<\zeta \le r<\rho$ and
\[
 q_4=H[t^2-(c-q)t-X_{\lambda}-P-cq]-(Y-R(\lambda))(t-\zeta )+q_4(\zeta ).
\]
This identity follows by dividing the cubic $R$ by $t-\lambda$ and determining the remaining constant at $\zeta $.
Take the roots of $H$ starting with $\zeta $, followed by the pair, a
triangle of weight $Y-R(\lambda)>0$ and a full cycle of weight $-q_4(\zeta )$.

If $q>c$, the roots of $H$ use more than the available trace. Give the trace to two equal marks $\zeta =(f+c-q)/2=s-(q-c)/2$. Then $0<\zeta <s<\rho$.
With marks $\zeta ,\zeta ,0,0$ an edge on the last pair contributes twice its weight to the second power sum and nothing to the third. A triangle on the last three indices contributes three times its weight to the third.
The power sums of $q_4$ satisfy
\[
 \nu_2=f^2-2h+c^2+q^2+2P+2X_{\lambda}\ge2\zeta ^2,\qquad
 \nu_3=f^3-3fh+c^3-q^3+3(Y+cP+aX_{\lambda})\ge2\zeta ^3 .
\]
Indeed $h\le s^2$ gives $f^2-2h\ge2s^2$ and $f^3-3fh\ge2s^3$. Either $Y>q^3$ or $q<s$, in which case $\zeta >c$ and
$2(s^3-\zeta ^3)=(q-c)(s^2+s\zeta +\zeta ^2)>q^3-c^3$. Thus
\[
 q_4=(t-\zeta )^2\left(t^2-\frac{\nu_2-2\zeta ^2}{2}\right)
 -\frac{\nu_3-2\zeta ^3}{3}(t-\zeta )+q_4(\zeta )
\]
gives nonnegative weights on the marks $\zeta ,\zeta ,0,0$. In each case we
can split off the scalar $\lambda$.
\end{proof}

\section{Two triangles}\label{two}
We distinguish the triangles by the pairs they omit. The sums of the marks on the two pairs determine how we can redistribute triangle weight, and the two omitted edges are the only edges that can multiply a triangle weight.
\begin{lemma}\label{omitmatch}
Suppose two positive triangles are needed among the representations with largest $Z$, and choose such a representation with two triangles and as few edges as possible. Then $Z=0$, $r>\max_i d_i$ and the edges outside the two omitted pairs form a matching.
\end{lemma}
\begin{proof}
Lemma~\ref{fourone} gives $Z=0$ and Lemma~\ref{few:triangles} gives different sums of omitted marks. If $r$ were a mark, a transfer toward the larger sum could be compensated by a four-cycle omitting that mark, preserving $K$ by \eqref{test}. This contradicts the choice of $Z$. Thus $r>\max_i d_i$.
Suppose two edges outside the omitted pairs meet. Their product does not occur in $\widehat p$. A transfer at fixed sum can therefore be corrected first by changing the total triangle weight to fix $c_3$, then by redistributing it to fix $L$, both changes being affine.
Since the omitted edges stay fixed, $K$ also varies affinely. It is maximal at an interior point, so it stays fixed up to an endpoint where we lose an edge or a triangle.
\end{proof}
We use this choice in Sections~\ref{disjoint} and~\ref{shared-reduction}. The configuration at the end of Section~\ref{tworeached} enters only in Section~\ref{shared}.

\subsection{Disjoint omitted pairs}\label{disjoint}

Our aim is to split off a quadratic. We first give a criterion that allows us to do this by comparing the signs of the quintic at the four roots of the two omitted quadratics. We will then verify the criterion by removing the other edges and determining the fifth mark.
\needspace{7\baselineskip}
\begin{lemma}\label{factor}
Let $F_i=t^2-h_it+j_i$, $h_1\ge h_2\ge0$, with $F_1(r)=F_2(r)<0$
for some $r>h_1$. For $y,z>0$ the polynomial
\[
              t F_1 F_2-yF_1-zF_2
\]
is the product of a realizable quadratic and a cubic realizable by
a nonnegative companion matrix.
\end{lemma}

\begin{proof}
The inequality $j_i=F_i(r)-r(r-h_i)<0$ gives roots of opposite sign. If $h_1=h_2$, then $F_1=F_2$, and the factors are $F_1$ and $tF_1-y-z$.

Suppose $h_1>h_2$. The equality at $r$ determines the entire linear polynomial $F_1-F_2=(h_1-h_2)(r-t)$. Thus $F_1$ is positive at the negative root of $F_2$ and negative at its positive root.
Writing $\eta_i<\theta_i$ for the roots of $F_i$, we get $\eta_2<\eta_1<0<r<\theta_2<\theta_1$. At a zero of $F_2$ the quintic reduces to $-yF_1$, and at a zero of $F_1$ to $-zF_2$. Hence its signs in this order are $-,+,+,-$.
Choose roots $\beta$ between the negative roots and $\lambda$ between
the positive roots. Adding the strict bounds $\eta_2<\beta<\eta_1$ and $\theta_2<\lambda<\theta_1$ gives $h_2<h=\beta+\lambda<h_1$. Thus $(t-\beta)(t-\lambda)$ is realizable.
The remaining cubic has trace $h_1+h_2-h>0$, constant
$(-yj_1-zj_2)/(\beta\lambda)<0$ and linear coefficient
\[
 j_1+j_2-\lambda\beta-(h_1-h)(h-h_2)
 <\theta_1\eta_1+(\theta_1-\theta_2)|\eta_2|<0 .
\]
Indeed, $\lambda|\beta|<\theta_1|\eta_2|$ gives the first strict inequality. For the second, $\theta_2>r>h_1$ gives $\theta_1-\theta_2<\theta_1-h_1=|\eta_1|$, and $|\eta_2|\le\theta_2<\theta_1$.

Thus the last row of the companion matrix of the cubic consists of three positive entries.
\end{proof}

\begin{lemma}\label{disjointpair}
Under the hypotheses of Lemma~\ref{omitmatch}, disjoint omitted pairs give a product.
\end{lemma}
\begin{proof}
Let the triangles of weights $y,z$ omit $12,34$, respectively.
Denote the quadratics on the two pairs by $F_1,F_2$, the edges by
$x,v$ and the marks by $a,b,c,d,e$. Put $A=r-a,\ldots,E=r-e$
and $T_i=\Phi(tF_i)$. Since $\Phi(F_1)=\Phi(F_2)=0$, we have
$x=AB-m$ and $v=CD-m$.
\paragraph{Edges between the pairs.}
Take $23$ as a positive edge between the two pairs and put $P=b_{23}$. Lemma~\ref{omitmatch} allows at most one more edge outside the pairs, on $14$, $15$ or $45$. Interchanging the pairs identifies the last two possibilities.
If $Q=b_{14}>0$, the matching excludes all further edges outside the pairs. The inequality for $34$ reads $T_1-z\ge0$. Use the equality for $23$ to express $T_1$, obtaining
\[
 0<z\le T_1=(d-b)(AE-m)+(Q-x)E\le(b-d)m
\]
by $Q\le AD-m$. Interchanging $1,4$ and $2,3$ gives
$0<y\le(c-a)m$. Interchanging $1,2$ and $3,4$ instead gives the
contradictory inequality $0<z\le(a-c)m$.

If $b_{14}=0$, the matching outside the pairs allows at most one
other edge, say $Q=b_{15}\ge0$ after interchanging the pairs.

With $Q$ on $15$, the complements of $34$ and $23$ have polynomials $(t-b)p_{15}-x(t-e)-z$ and $(t-d)p_{15}$, respectively. Subtract the second from the first and apply $\Phi$.
We obtain
\[
 0<z\le(d-b)(AE-m-Q)-xE=-ADE+(E-d+b)m-(d-b)Q .
\]
Since $D_{15}\ge0$, we have $d>b$. Also $x\ge A(d-b)$ by $m\le AD$,
so $z\le(d-b)(-m-Q)$ and $-m>Q$. If $E\ge d-b$, all three terms on the right of the expanded bound would be nonpositive. Thus $E<d-b$ and $e>b$. As $x>0$, comparing $12$ with $15$ gives $y=T_2\ge PD$. We will now compare the positive mark $e$ with $a$. By \eqref{difference},
\[
 p_{\bar5}-p_{\bar1}=(e-a)[(t-b)F_2-P(t-d)]-xF_2+y(t-b).
\]
Applying $\Phi$ gives
\[
 M_5-M_1=(r+e-a-b)y+(a-e)PD>0 .
\]
Indeed $r+e-a-b>0$. For $e\ge a$ bound $PD$ above by $y$, giving the lower bound $(r-b)y>0$. For $e<a$ both terms are positive. Since $e>0$ we have $M_5=0$, a contradiction.

\paragraph{The fifth mark.}
Only a possible edge to vertex $5$ remains outside the pairs, say $15$. Its equality would give $T_2=0$, whereas $12$ gives $T_2\ge y>0$. Hence $\widehat p=(t-e)F_1F_2-yF_1-zF_2$.
To apply Lemma~\ref{factor} we still need $e=0$, $r$ larger than both traces and $m<0$. These three facts will follow in turn from comparing $5$ with one index in each pair.
Order the traces so that $h_1>h_2$ and equalize the marks within each pair at fixed $F_1,F_2$. Then $v=(r-h_2/2)^2-m>(r-h_1/2)^2-m=x\ge0$. The equality for $34$ and inequality for $12$ give $T_1=z$, $T_2=y+g$ with $g\ge0$. Comparing marks gives
\[
 M_5-M_1=(r+e-h_1)y+(e-h_1/2)g,\qquad
 M_5-M_3=(r+e-h_2)z .
\]
Since $h_1/2>0$ we have $M_1=0$. If $r+e<h_1$, then $e<h_1/2$ because $r>h_1/2$, and the first comparison would give $M_5<0$. Thus $r+e\ge h_1>h_2$. The second comparison gives $M_5>0$, so $e=0$. It follows that
\[
 (r-h_1)y\ge M_5\ge(r-h_2)z>0 .
\]
Hence $r>h_1$ and $y>z$. Finally $F_1-F_2=(h_1-h_2)(r-t)$ gives $(h_1-h_2)m=T_1-T_2<0$ on multiplying by $t$ and applying $\Phi$. Since $F_i(r)=m$, Lemma~\ref{factor} applies.
\end{proof}

\subsection{The omitted pairs have a common index}\label{shared-reduction}
\begin{lemma}\label{commonpair}
Under the hypotheses of Lemma~\ref{omitmatch} suppose the omitted pairs have a common index. Label them $12,13$ with $b>c$. Then $b_{12}=b_{14}=b_{15}=0$.
\end{lemma}
\begin{proof}
The omitted pairs have different sums of marks. With the larger sum on $12$, their common mark cancels in the comparison and $b>c$. We first show what changes are possible if $23$ is positive.
Let the triangles of weights $y,z$ omit $12,13$, respectively.
For the marks $a,b,c,d,e$ write $A=r-a,\ldots,E=r-e$ as before,
and put $T_{ij}=\Phi(t p_{ij})$. Then
\[
 \Delta=b-c,\qquad x=b_{12}=AB-m,\qquad
 v=b_{13}=x+A\Delta>0,\qquad u=b_{23}.
\]
Indeed $v-x=A(C-B)=A\Delta$, so $13$ always has positive weight.
More precisely, we want $x=b_{14}=b_{15}=0$. Write
$J=p_{123}$, $H=p_{45}$ and $Y=y+z$.

\paragraph{Changing edges and triangles together.}
Suppose $u>0$. By Lemma~\ref{omitmatch} the only possible join
between $123$ and $45$ is $R=b_{14}$ up to symmetry. Thus
\[
 \widehat p=HJ-R(t-e)p_{23}-y p_{12}-z p_{13}.
\]
If $x>0$ we can vary all three edges on $123$ at fixed $J$. Their contributions to the linear and constant coefficients of $J$ depend only on $x+v+u$ and $cx+bv+au$.
Take rates $(b-a,a-c,c-b)$ for $(x,v,u)$, perpendicular to $(1,1,1)$ and $(c,b,a)$. The change in $-R(t-e)p_{23}$ has linear coefficient $-R\Delta$ per unit of the parameter. Changing $y,z$ at rates $R,-R$ cancels it since $p_{12}-p_{13}=\Delta(r-t)$ at the starting point. Only the constant changes, with quadratic coefficient $R(b+c-2a)$. If $R=0$, maximality forces zero slope and we can continue until an edge vanishes. For $R>0$ the quadratic coefficient is nonpositive, giving $2A\le B+C$.

It remains to show that $R>0$ itself is impossible. We do not yet know that $x>0$ in this case, so we first use the edge inequalities alone.
The inequality for $45$ and equality for $14$ give
\[
 0\le\Phi(J)=(B+C)m-2ABC+(A-E)D_{23}.
\]
The first two terms are at most $AB(B-C)<0$. Thus $A>E$. Now $m\le BE<AB$, so $x>0$. We can use $2A\le B+C$, which gives $E+B+C-A>0$. Inserting $D_{23}\le BC-m$ and then $m\le BE$ yields
\[
 \Phi(J)\le -ABC+BE(B+E-A)<0
\]
since $B+E-A<B<C$ and $E<A$.

\paragraph{Joins between the triple and the pair.}
Suppose there is a join. It excludes $45$ by Lemma~\ref{omitmatch} and $23$ by the preceding argument.
We again transfer between edges that meet, as in Lemma~\ref{omitmatch}. This time the starting edge lies on an omitted pair. The two triangle weights still change affinely to restore $c_3,L$, but the constant may now be quadratic. Its quadratic term comes entirely from the product of the starting edge and its opposite triangle.
For a transfer from $12$ the only quadratic term in $K$ comes from $xy$, giving coefficient $-y'$ since both triangle weights vary affinely. Thus $y'\ge0$. At equality $K$ would stay fixed by stationarity. For a small transfer both triangles remain positive, so we would still have $v-x=A\Delta$ at the same $r$, though only $x$ changed among these two edges. Hence $y'>0$. Similarly a transfer from $13$ requires $z'>0$.

The inequality for $45$ gives $\Phi(J)=T_{12}-vB=T_{13}-xC\ge0$.
Suppose no join starts at $1$ and $x>0$. Both $T$'s are positive,
so a single join is impossible. Indeed a lone $24$ would give $T_{13}=0$ and a lone $35$ would give $T_{12}=0$. After interchanging $4,5$ if necessary, take $b_{24},b_{35}>0$.

We can now apply the sign rule twice, once from $12$ to $24$ and once from $13$ to $35$. For instance the first transfer changes $\widehat p$ at rate $(a-d)p_{35}+v(t-e)-y$ before correcting the triangles. Canceling the coefficients of $t^2$ and $t$ gives the required rates.
We obtain
\[
 0<\Delta y'=(a-d)(e-a)-v,\qquad 0<\Delta z'=x-(a-e)(d-a),
\]
whose right sides add to $x-v<0$.

Suppose $R=b_{14}>0$. An additional join $35$ requires $T_{12}=BR$
and $T_{13}\ge CR$. Hence $R\ge v$ and $m\le-R$ by
$T_{12}-T_{13}=m\Delta$, which is impossible since $v=AC-m$.
Write $P=b_{25}\ge0$. Subtracting the equality for $14$ from the
inequalities for $13,34$ gives
\[
 z=(c-d)D_{25},\qquad 0\le(c-a)D_{25}-xE.
\]
Thus $c>d$ and $D_{25}>0$. If $x>0$, the transfers from $12,13$
to $14$ give $(b-d)(e-a)>P$ and $(c-d)(e-a)<0$, a contradiction.
For $x=0$, the comparison with $34$ gives $c\ge a$ and $D_{23}=B(C-A)\ge0$ gives $a\ge c$. Thus $a=c>d$ and $p_{12}=p_{23}$. Moving $y$ to the triangle opposite $23$ preserves the polynomial. Both $M_1,M_3$ vanish since $a=c>0$. However, the change removes $-y(t-b)$ from $p_{\bar1}$ and adds $-y(t-b)$ to $p_{\bar3}$. Their difference has degree at most two because $a=c$. The unchanged triangle of weight $z$ fixes $\Phi$ through degree two at the same $r$. Thus $M_1-M_3$ changes by $2yB>0$, a contradiction.
Thus a join forces $x=0$ and none can start at $1$.

\paragraph{An isolated pair.}
It remains to exclude $x>0$ without a join. The simultaneous variation gives $u=0$, so $\widehat p=HJ-y p_{12}-z p_{13}$.

For two positive triangles in the same representation, their omitted quadratics have equal values at $r$ by \eqref{test}. We want to contradict this equality. We first derive bounds keeping $S,c_2,c_3,L$ fixed. These bounds will let us change the omitted pairs while preserving the whole polynomial and hence $r$.
If $a>0$ and $c=0$, vary $a$ at fixed $a+b,H,J,Y,bz$. Indeed the contribution of the triangles to $L$ is $(a+b)Y-bz$. Write $j=[t]J$. Then $bv=J(0)>0$ is fixed, $x=ab-j-v$, and the variable part of $K$ is $-Yv+z(j+2v)$. As a function of $1/b$ this has quadratic coefficient $2(bz)(bv)>0$. Both signs of a small change are possible, contradicting maximality.

Scale to $r=1$ and equalize the last marks at fixed $H$, writing $H=(t-\ell)^2-w$. Then $D=1-\ell$. Increasing $v$ and decreasing $x$ at rate one gives $J'=\Delta$. To keep $c_3,L$ fixed we take $y'=2\ell-a-c$, $z'=a+b-2\ell$. The quadratic coefficient $z'-y'$ in $K$ is nonpositive, giving $4\ell\ge2a+b+c>0$. Also $D_0=H(1)-m>0$ since $M_1-M_2=vD_0-zC\ge0$.

Suppose $c>0$.

We look for independent variables in each of which $K$ has degree at most two. Since $p_{12}(1)=p_{13}(1)=m$, consider trials preserving equality of these values while allowing their common value $m_0$ to change. Then $\widehat p(1)$ depends on $y,z$ only through $Y$.
Put $k=A+B+C$ and vary $A,m_0,H_0$ near $A,m,H(1)$,
keeping $k,\ell$ fixed and setting $x=AB-m_0,v=AC-m_0,H(1)=H_0$.
Write $1,k,U,J_0$ for the coefficients of $J$ in descending powers
of $t-1$ and put $V_0=J_0-Y$. We have
\[
 U=BC+2m_0,\qquad J_0=(k+A)m_0-AU,\qquad
 \widehat p(1)=(H_0-m_0)J_0+m_0V_0 .
\]
The coefficients of $(t-1)^3$ and $(t-1)^2$ in $\widehat p$ are $U+H_0+2Dk$ and $V_0+2DU+kH_0$. Keeping them fixed gives $U,V_0$ for given $H_0$. Now $B+C=k-A$, $BC=U-2m_0$ recover $B,C$ smoothly since $B<C$. Finally $Y=J_0-V_0$ and the fixed $\widehat p'(1)$ determine $y,z$, since their coefficients in $\widehat p'(1)$ differ by $\Delta$.

If $w>0$, varying $H_0=D^2-w$ alone gives positive quadratic coefficient $A$ in $\widehat p(1)$, as $U$ has slope $-1$ and $J_0$ has slope $A$. Hence $w=0$. If $a>0$, keep $H_0$ fixed and vary $A,m_0$. The expression for $\widehat p(1)$ is affine in $A$ with slope $(H_0-m_0)(m_0-U)$. At the maximum this vanishes, so $m=U$, and its derivative in $m_0$ is then $D_0>0$.

The quadratic term for increments $t_1,t_2$ in $A,m_0$ has the form $D_0t_1t_2+\gamma t_2^2$. Taking $t_1$ a sufficiently large multiple of $t_2$ makes it positive, a contradiction. Thus $a=0$.

\paragraph{Two bounds for changing the omitted pair.}
We now have $a=0$ and $x=B+M,v=C+M$, where $M=-m$.
Our next change will replace one of the two omitted pairs by $45$. We will need room either to decrease an edge or to lower the trace of the other omitted pair. The estimates we use are
\begin{equation}\label{room:est}
 c>0\ \Longrightarrow\ M>\tfrac12,\qquad c=0\ \Longrightarrow\ \ell>\tfrac45 b .
\end{equation}
The equalities
for $12,13$ give $y-z=\Delta D_0$. If $c>0$, comparing marks gives
\[
 0=M_2-M_3=\Delta[z-(1+B)D_0],\qquad 0\le M_1-M_2=vD_0-zC.
\]
Since $z=(1+B)D_0$ and $y-z=(C-B)D_0$, we have $Y=(k+1)D_0$. The other comparison gives $v\ge(1+B)C$, or $M\ge BC>0$. Since $\ell>0$, we have
\[
 0=M_2-M_4=(M-BC)(M-D)-(k-D)[(M-D)^2+M(1-M)],
\]
where we used $\Phi((t-1)^3)=D^2+(1-2D)M$ from the equality for $12$.
If $M\le1/2$, the bracket is positive and $M\ge BC$, so $M>D$. Replacing $M-BC$ by $M$ and keeping only $M(1-M)$ in the bracket gives
\[
  M-D\ge(k-D)(1-M)>(1-D)/2,
\]
impossible since $D>0$. Thus $M>1/2$.

Take $c=0$. The trace fixes $\ell$ once $b$ is chosen. Then $w$ and $c_2$ determine the sum $x+v$. To separate the weights we use the ratio of their difference to $b$, which equals one at the maximum.
Use coordinates $b,w,q=(v-x)/b$, with $q=1$ at the maximum. Put $2\ell=S-b$ and $h_0=\ell^2-w$. Then
\[
 \begin{aligned}
 U_*&=x+v=h_0+2b\ell-c_2,\qquad v=(U_*+bq)/2,\\
 K&=4\ell vx+bv^2-c_3v-q(L+U_*h_0).
 \end{aligned}
\]
We keep $c_3,L$ fixed by taking $y=(L+2\ell bv+U_*h_0)/b$ and $z=bv+2\ell U_*-bh_0-c_3-y$. Suppose $w>0$. At fixed $b$, varying $w,q$ at rates $1,1/b$ keeps $v$ fixed since $U_*'=-1$. We get
\[
 K''=2[h_0+2(v-b)]/b\le0 .
\]
Combining this with $0<D_0=v-2\ell+h_0$ gives $v<2b-2\ell$. We can also vary $b$ at fixed $q,U_*$ by adjusting $w$. Now $K''=9b/2-2\ell-2v>b/2+2\ell>0$, a contradiction.

Consequently $w=0$. Keep it zero and write $s=b-\ell$. The mark and
edge inequalities give
\[
 M^2-B-s^2=M_2-M_4+(1-s)\Phi(J)\ge0 .
\]
Indeed $M_2=M_4=0$ and $1-s>0$. Thus $M^2\ge B+s^2$. The alternative $M\le-\sqrt B$ would contradict $x=B+M>0$ since $0<B<1$. Hence $M>0$.

We need $\ell>4b/5$, or equivalently $s<b/5$. The next variation would have a positive second derivative throughout the opposite range.
Replace $(b,q)$ by $(b+\epsilon,q+\epsilon)$ at fixed $S,c_2,c_3,L$ and $w=0$. At $\epsilon=0$ we have $q=1$ and
\[ \ell'=-\tfrac12,\quad U_*'=\ell-b,\quad U_*''=-\tfrac32,\quad v'=\tfrac{1+\ell}{2},\quad v''=\tfrac14,\quad x'=U_*'-v',\quad x''=-\tfrac74 . \]
Differentiating the expression for $K$ above twice and substituting $c_3=bv+2\ell U_*-b\ell^2-2z-bD_0$ gives
\[
\begin{aligned}
 2K''={}&z+(2-b+10s)(M-s)+(17-2b)s^2\\
        &+(4b^2-3b+16)s+2+b-5b^2-2b^3 .
\end{aligned}
\]
For $s\ge b/5$ the factor $2-b+10s$ is positive and $M-s\ge0$. The remaining quadratic in $s$ is increasing for $s\ge0$, with value $(1-b)(32b^2+155b+50)/25>0$ at $b/5$. This contradicts $K''\le0$. Thus $s<b/5$ as required.

\paragraph{Changing the omitted pair.}
We want the new triangles to omit $12$ and $45$. The second omitted quadratic will then be $H$. To find a first quadratic that can be used in the cubic as well, start with the weighted average of the old ones.
Put $F=(y p_{12}+z p_{13})/Y$. Then $\widehat p=HJ-YF$, where
\[F=t^2-ht+h-1-M,\qquad h=(by+cz)/Y\in((b+c)/2,b),\]
since $y-z=\Delta D_0>0$.

The desired contradiction will come from two positive triangles whose omitted quadratics have different values at $1$. We already know $H(1)-F(1)=D_0>0$. Replace $F$ by $F'=F+\xi(F-H)$ so this gap grows, and absorb the correction in $J$.
For $\xi>0$ put $\tau=\xi D_0$, $u=h-\xi(2\ell-h)$ and $Y'=Y/(1+\xi)$. We obtain $\widehat p=H(J-\xi Y')-Y'F'$, with
\[
 \begin{aligned}
 F'&=(1+\xi)F-\xi H=t(t-u)-V',\qquad V'=1+M-u+\tau,\\
 J-\xi Y'&=(t-b-c+u)F'-P(t-u)-g,\\
 P&=x+(u-c)(1+b-u)-\tau,\\
 g&=(u-b)(u-c)(2-u)+\tau[b+c-2u+Y/(D_0+\tau)] .
 \end{aligned}
\]
We seek $c\le u\le b$, $P\ge0$ and $g>0$. Indeed we can then use marks $u,0,b+c-u,\ell,\ell$, edges $V',P$ on $12,23$ and triangles $g,Y'$ on $123,345$. Also $V'>0$ since $u\le b<1$ and $M>0$. The same polynomial fixes $r=1$. Even if $\Phi(t^2)$ changes, \eqref{test} requires $H(1)=F'(1)$, whereas $H(1)-F'(1)=(1+\xi)D_0>0$.

For $c>0$ either endpoint $u=c,b$ would make the first term in $g$ vanish. We need a stopping rule also when $u$ moves very little, for instance when $2\ell=h$.
For $c>0$, increase $\tau$ from zero to $\Delta^2/2$ or until $u$ reaches either endpoint. Then $\tau<1/2<M\le\min(x,D_0)$, so $P>0$ and $Y/(D_0+\tau)>(k+1)/2$. The bracket in $g$ exceeds $(2-u)/2$ since $3u<2+b+c$. This gives $g>0$ at an endpoint and also at $\tau=\Delta^2/2$, using $(b-u)(u-c)\le\Delta^2/4$.

For $c=0$ use $u$ itself as a parameter. Indeed $2\ell> b>h$ by \eqref{room:est}. We would like to take $u=0$, so that $g>0$. If $P$ becomes negative there, we will use a zero of $P$ instead. Set $u_*=bx/(x+v)<b/2$, chosen so that $(b-u_*)(x+v)=bv$.
For $0\le u\le u_*$ we have
$\xi=(h-u)/(2\ell-h)>0$. With $s_+=\max(s,0)$,
$D_0=x+b-2\ell+\ell^2\le x+s_+^2\le x(1+s_+)$ since
$2\ell>b$, $\ell<1$ and $x\ge M\ge s_+$. At $u=u_*$ this gives
\[
 \tau\le\frac{(b-u_*)x(1+s_+)}{b-2s_+}
 <\frac{2(b-u_*)x}{b}=x+u_*
\]
since $s_+<b/5$. Hence $P>0$ at $u=u_*$. If $P\ge0$ at $u=0$, take that value. Otherwise continuity gives a zero of $P$ in $(0,u_*)$. At that zero
\[
 g=(b-u)[x+v+u(b-u)]-bv+\xi Y'>0,
\]
since $(b-u)(x+v)>bv$. This excludes the last case with $x>0$.
This proves Lemma~\ref{commonpair}.
\end{proof}

\subsection{One omitted pair has no edge}\label{shared}
In Figure~\ref{switch} we began with just one triangle. Thus minimality of the number of triangles is no longer available. The next lemma uses only the properties that survive both reductions.
\begin{lemma}\label{sharedend}
Suppose a polynomial attaining the maximum in \eqref{penalty} has a representation with $Z=0$, $r>\max_i d_i$ and exactly two positive triangles $y,z$ omitting $12,13$ with $b>c$. Suppose $b_{12}=b_{14}=b_{15}=0$ and the edges outside the omitted pairs form a matching. Then we have a product or, in the original scale,
\[
 \widehat p=t(t^2-at-v)^2-y(t-a)^2,\qquad 2a=S
\]
for some $v,y>0$, where $a$ here denotes the common positive mark in this last representation.
\end{lemma}
\begin{proof}
Since $b>0$, divide the marks by $b$ and each weight of size $j$ by $b^j$. Write $a,1,c,d,e$ for the marks, where $c<1$, and put $A=r-a>0$, $B=r-1>0$. The first triangle gives $m=AB$. For $i=3,4,5$, the two bounds $A(r-d_i)\ge m$, $B(r-d_i)\ge m$ give $d_i\le\min(a,1)$.
The edge on $13$ weighs $v=A(1-c)$. By the matching hypothesis the
other possible edges are, up to symmetry, $24,35,45$ of weights
$P,Q,w$ with $w(P+Q)=0$, and $23$ of weight $u$ if $P=Q=0$.

Put $F=(t-a)(t-c)-v$, $H=(t-d)(t-e)-w$ and $G=(t-1)(t-d)-P$.
Then
\[
 \widehat p=F[(t-1)H-P(t-e)-z]-Q(t-a)G-y(t-a)(t-1)-u(t-a)H .
\]
Write $D_0=H(r)-m\ge0$ and $\delta=a-1$. Since
$M_1-M_3=-QD_{24}-uD_0-yB<0$, we have $M_3>0$. Thus the third mark vanishes, $c=0$, and $v=A$.

\paragraph{Changing both omitted pairs.}
Suppose $P=Q=0$ and $D_0>0$. Put $Y=y+z$, $h=y/Y$, $k=A+1-h$ and $F_h=(t-a)(t-h)-A(1-h)$.

The mean $F_h=h p_{12}+(1-h)p_{13}$ still takes the value $m$ at $r$. If we could make the two triangles omit pairs with polynomials $F_h,H$, then $D_0>0$ would contradict \eqref{test}. We use this obstruction to prove the following inequality, which will exclude $u>0$ and later $a>1$.
\begin{equation}
                 u+A(a-2+2h)+h(1-h)\le0.                 \label{ineq:change}
\end{equation}
Indeed, $\widehat p=HJ-YF_h$. Division of $J$ by $F_h$ gives a linear remainder which we write as $-N_0(t-\eta)$,
\[
 \begin{aligned}
 J&=(t-1)F-u(t-a)=(t-1+h)F_h-N_0(t-\eta),\\
 N_0&=u+hk,\qquad N_0\eta=ua+hk\eta_0,\qquad k\eta_0=A+(1-h)r.
 \end{aligned}
\]
Here $k>0$ and $N_0>0$. Thus $\eta$ lies between $a$ and $\eta_0$, both nonnegative. Since $k^2 F_h(\eta_0)=-A(1-h)B^2<0$ and $F_h(a)<0$, convexity gives $F_h(\eta)<0$.

To choose the first mark $\alpha$ we need $\alpha\le a+h$ for the second mark, $F_h(\alpha)\le0$ for the edge and $\alpha>\eta$ for a positive triangle, since $-N_0(t-\eta)=-N_0(t-\alpha)-N_0(\alpha-\eta)$.
The left side of \eqref{ineq:change} equals $N_0(a+h-\eta)/h$. If it were positive, continuity would allow $\eta<\alpha<a+h$ with $F_h(\alpha)<0$. Use marks
$\alpha,a+h-\alpha,1-h,d,e$, edges $-F_h(\alpha),N_0,w$ on $12,23,45$
and triangles $N_0(\alpha-\eta),Y$ on $123,345$. This preserves $J$
and $\widehat p$. The two positive triangles now require $H(r)=F_h(r)=m$ by \eqref{test}, contrary to $D_0>0$.

If $u>0$, then $P=Q=0$. The equalities for $13,23$ give
$z=\delta D_0>0$, so $D_0>0$ and $a>1$. We can apply \eqref{ineq:change}.
From $M_1=M_2$ we have $u=A(1-\delta)-\delta^2 h/(1-h)$.
By \eqref{ineq:change} and $u>0$ we need $\delta<1-2h$. Thus $0<\delta<1-h$. Substitution makes the left side of \eqref{ineq:change} equal to $h[2A+1-h-\delta^2/(1-h)]>0$, a contradiction. Hence $u=0$.

\paragraph{The remaining joins.}
The factor $t-e$ in the contribution of $P$ can be written as $(t-1)+(1-e)$. This will let us remove $P$ provided $Q$ is zero, since otherwise $P$ occurs in $G$ as well.
If $Q>0$, the edge $35$ gives $\Phi(t p_{12})=AP$, whereas $45$ gives $\Phi(t p_{12})\ge vB$. Thus $P\ge B>0$ and $\Phi(tF)=AQ$ by $24$. Subtracting these two equalities gives $P-Q=B$. Here $w=0$.

Suppose $d>0$. As $w=0$, we have $(t-1)H-P(t-e)=(t-e)G$. Thus we can keep both terms involving $G$ fixed by transferring a small $\epsilon>0$ from the mark $d$ to the second mark, adjusting $P$ to preserve $G$.
Only the term $-y(t-a)(t-1)$ changes, by $\epsilon y(t-a)$. A four-cycle of weight $\epsilon y$ omitting $1$ would restore $\widehat p$, contrary to $r>a$. Thus $d=0$. Since $M_4-M_5=-eAQ$, positive $e$ would give $M_4<0=M_5$. Thus $e=0$.
Comparing $13$ with $35$ gives $z=aD_{24}=a(B\delta-Q)>0$, so $a>0$ and $\delta>0$. Substituting $P=B+Q$ and this value of $z$ in $M_1=M_2$ gives
\[
 \delta y=Q(Q-\delta^2)-AB\delta^2=(Q-B\delta)(Q+A\delta)<0
\]
since $B-\delta=A$ and $Q<B\delta$. This excludes $Q>0$.

We may now write $P(t-e)=P(t-1)+(1-e)P$. Since $e\le1$, we can add $P$ to $w$ and $(1-e)P$ to $z$ and set $P=0$.
Equalize $d=e=s$ at fixed $H$. Write $T=\Phi(tF)\ge0$, with
equality if $w>0$. Put $\Gamma =A+(a-s)^2-w$. The edge $13$ and the differences for the marks give
\begin{align*}
 z&=B\Gamma +T,\qquad M_2-M_4=(1-s)T-yA,\\
 M_1-M_2&=AB[w-B-(s-\delta)^2]-\delta y-(A+1)T .
\end{align*}
If $s>0$ then $a\ge s>0$, so both differences vanish. In particular $(1-s)T=yA>0$, giving $s<1$ and $T=yA/(1-s)>0$. Thus $w=0$. The last identity is impossible since $\delta+(A+1)A/(1-s)>\delta+A=B>0$. Hence $s=0$.

\paragraph{Comparing the two remaining marks.}
We now have just two possibly positive marks, $a,1$. For $w=0$ the last comparison forces $a<1$, since $a\ge1$ would give $M_1-M_2<0$ despite $M_2=0$. Suppose $w>0$, so $T=0$.
The equation $M_1=M_2$ will be useful if $a>0$. We first prove this positivity by reversing part of the transfer from $24$ to $45$. This will also bound the smaller of $w$ and $z$.
Move $0<\epsilon<\min(w,z)$ from $45$ to $24$ and subtract $\epsilon$ from $z$. This preserves $\widehat p$ and $r$. Since $45$ stays positive we still have $\Phi(tF)=0$. Together with $\Phi(F)=0$ this fixes the moments through degree three. The inequalities
$\Phi(p_{24})\ge0$ and $\Phi(p_{124})\ge0$ read $aB-\epsilon\ge0$ and $A(B-\epsilon)\ge0$. Thus $a>0$. Letting $\epsilon$ tend to $\min(w,z)$ and using $M_1=M_2$ before this transfer gives
\[
 \min(w,z)\le\min(a,1)B,\quad \sigma=\frac y{AB},\quad
 w=B+\delta(\delta+\sigma),\quad z=B\Gamma ,\quad \Gamma =a-\delta\sigma.
\]
For $a=1$ we have $w=z=v=B$ and the polynomial is
$t(t^2-t-v)^2-y(t-1)^2$. This gives the exceptional polynomial of Lemma~\ref{sharedend} upon restoring the scale.

If $a>1$, then $w>B$, so $z\le B$ and $\Gamma \le1$. From $\Gamma =a-\delta\sigma$ we obtain $\sigma\ge1$, hence $h=y/(y+z)\ge A/(1+A)$. Since $D_0=\Gamma +aA>0$, \eqref{ineq:change} applies. But
\[
 A(a-2+2h)+h(1-h)=A(a-1+h^2)+(1-h)[h-A(1-h)]>0 .
\]
This excludes $a>1$.

Take $a<1$ and write $\omega =1-a$. For $w>0$ we have $z>aB$, hence
$w\le aB$ and $\sigma\ge A$. The inequality $\Phi(p_{345})\ge0$
gives $\sigma(B^2-\omega )\le a(2A+a)$. It follows that $A<2$, since
otherwise $B\ge1+a$ and $B^2-\omega \ge a(3+a)$, giving
$A(3+a)\le2A+a$. Whether $w$ is positive or zero we now have
$w\le aB$, $\Gamma =A+a^2-w\ge a+\omega A$ and $w\le a(1+a)$. Also $z=B\Gamma +T>w$, since $z>aB$ for $w>0$ and $z>0$ otherwise.

\paragraph{Two real roots.}
For $a<1$ we can find a real root by comparing two signs. The point of locating a second root carefully is to leave a cubic that we can realize by a companion matrix. We therefore look for a pair sum in $(a,1+a)$ with the second root of sign opposite to $\widehat p(0)$, allowing zero for a zero constant.
Put $J=(t-1)(t^2-w)-z$, so $\widehat p=FJ-y(t-a)(t-1)$.
Since $F(1)=-B$, we have $\widehat p(1)>0$, whereas $\widehat p<0$ at the larger
root of $F$. Choose a zero $\lambda$ between these two points. Put
\[
 q=\lambda-1,\qquad \ell =\lambda-a,\qquad
 X_{\lambda}=-F(\lambda)>0,\qquad U=-J(\lambda)=y\ell q/X_{\lambda}>0 .
\]

Subtracting $\lambda$ from the proposed interval for the pair sum gives $(-\ell ,1-\ell )$. The equation at $\lambda$ lets us remove $y$ from both endpoint evaluations.
Using $B=X_{\lambda}+q(1+\ell )$ and $\Gamma =X_{\lambda}+\lambda \ell +a^2-w$ we obtain
\[
 \frac{-\ell q\,\widehat p(-\ell )}{X_{\lambda}(\lambda+\ell )}
       =z-(B-X_{\lambda})(\Gamma -X_{\lambda})\ge X_{\lambda}(B+\Gamma -X_{\lambda})>0 .
\]
Here $z=B\Gamma +T\ge B\Gamma $ and $B-X_{\lambda}>0$.
At the other endpoint put $E_{\lambda}=A-\ell q=X_{\lambda}+\ell $. Subtraction gives
\[
 \begin{aligned}
 \frac{\widehat p(1-\ell )}{q+\ell }
 &=U+(E_{\lambda}+q)(\Gamma -E_{\lambda})\\
 &=(2E_{\lambda}-\omega )\Gamma -E_{\lambda}^2-(A-E_{\lambda})(1+a-\Gamma )+T .
 \end{aligned}
\]
The first line is positive for $E_{\lambda}\le \Gamma $. Otherwise $w>0$, since for $w=0$ we have $\Gamma =A+a^2>E_{\lambda}$. From $A>E_{\lambda}>\Gamma \ge a+\omega A$ we get $A>1$, hence $\Gamma \ge1+\omega (A-1)\ge1$ and $1<E_{\lambda}<A<2$. Using this lower bound for $\Gamma $ and $2E_{\lambda}-\omega >1$ in the second line gives at least
\[
 3E_{\lambda}-E_{\lambda}^2-A-\omega (2-A)=a(2-A)+(E_{\lambda}-1)(2-E_{\lambda})>0 .
\]

Choose a root $\beta\in(-\ell ,1-\ell )$ of sign opposite to $\widehat p(0)$,
or zero if $\widehat p(0)=0$. For $\ell <1$ this follows from the endpoint signs.
For $\ell \ge1$ we have $\ell q\ge a$, $\lambda q\ge a(1+a)\ge w$ and
$z-w=U+\lambda(\lambda q-w)\ge U$, giving
$\widehat p(0)=A(z-w)-ay>X_{\lambda}U-y\ell q=0$.

Now $a<k=\lambda+\beta<1+a$. The cubic left after removing this pair has trace $1+a-k>0$ and linear coefficient
$-X_{\lambda}-w-(k-a)(\lambda+1-k)<0$. Its constant is
$\widehat p(0)/(\lambda\beta)<0$, or $-\widehat p'(0)/\lambda<0$ if $\beta=0$ since
$\widehat p'(0)=a(z-w)+Aw+(1+a)y$. We can therefore use a companion matrix.
This gives the product in Lemma~\ref{sharedend}.
\end{proof}

\subsection{Returning to the given coefficient}\label{limit}
\begin{proof}[Conclusion of the proof of Proposition~\ref{forms}]
For each $N$ we can now follow Table~\ref{case-tree} to a scalar, a product, a join or the exceptional polynomial. In the last case the coefficients through $c_3$ already determine the remaining two. Indeed,
\[
 \widehat p=t(t^2-at-v)^2-y(t-a)^2,\qquad
 2a=S,\quad 2v=a^2-c_2,\quad y=2av-c_3 .
\]
Hence $S,c_2,c_3$ determine $L=v^2+2ay$. If this equals $L_*$, the penalized values eventually lie strictly below it by Lemma~\ref{penalty:lemma}. Otherwise convergence to $L_*$ suffices to exclude it.

For every sufficiently large $N$ we therefore have a representation in Proposition~\ref{forms}. At least one of the three forms occurs infinitely often. For a product pass to a further subsequence so that the four-cycle omits the same endpoint, choosing either one if $Z=0$.
The weights are bounded, so we can take a further subsequence on which they converge. Nonnegativity is preserved, and all coefficients depend continuously on the weights. By Lemma~\ref{penalty:lemma} the limit has $L=L_*$ and constant at least $M_*$, hence equal to $M_*$. The scalar and product forms persist since zero weights are allowed. The only strict condition to check for a join is $a>S/2$. If $a$ tends to $S/2$, its joining edge tends to zero by Lemma~\ref{single:end}, leaving a product. Otherwise $S/2<a\le S$, with $v=-g-2h\ge(a-f)f$ if $a<S$.
\end{proof}

For the given constant $K\le M_*$, a full cycle of weight $M_*-K$ completes the construction. We next recover suitable entries directly from the coefficients of the given quintic $p$.

\section{Choosing the scalar}\label{scalar}
The last entry to choose in $\mathcal H$ is $V$. If the other entries give $p(t)+v$ with $v\ge0$, we put $V=v$. Proposition~\ref{forms} gives us three ways to obtain the other entries.
In the table $h$ is the isolated mark, $F$ and $J$ are the quadratic and cubic on $12$ and $345$, and $r$ is the mark omitted by the four-cycle. The last row uses the consecutive edge weights $x,U,0,d$ and the triangle weight $Y$ on $345$.
\begin{center}\small
\begin{tabular}{@{}lll@{}}\toprule
Construction & What to check before inserting $V$ &$V$\\ \midrule
Scalar (Section~\ref{scalar}) & $0\le h\le S$, $p(h)\le0$, $D_hp$ realizable & $-p(h)$\\
Product (Section~\ref{product}) & $FJ-Z(t-r)$, with $Z=L_0-L\ge0$ & $K_0+rZ-K$\\
Join (Section~\ref{choose}) & $x,U,d,Y\ge0$ at the given $L$ & $K_0-K$\\ \bottomrule
\end{tabular}\end{center}
Here $L_0,K_0$ are the coefficients of $t,1$ before a four-cycle is inserted. We take the rows in order and in each case check every entry, including $V$, for nonnegativity and the characteristic polynomial for equality with $p$. We stop as soon as a matrix passes both checks. If no matrix passes, the list is not realizable.

Once the first mark $h$ is given, \eqref{div} determines all four remaining eigenvalues before we insert $V$. Write $q_h=D_hp$. We shall use real roots of auxiliary polynomials to find $h$. Each time a polynomial has multiple roots, we count them with their multiplicities.
\begin{test}[A scalar and a quartic]\label{test:scalar}
Given the quintic $p$ with $S>0$, start with $h=0,S$ and the real zeros of $p$ in $[0,S]$. Add the following candidates.
\begin{enumerate}[label=\textup{(\arabic*)}]
\item \emph{Five real roots.} Take every root as a possible $h$ from each of the following polynomials having only real roots.
\[
\begin{array}{@{}ll@{}}
 (t-b)^3(t^2+(3b-S)t+6b^2-3Sb+c_2) &p''(b)=0,\\[2pt]
 (t-b)(t^2-kt+j)^2 &c_3=-2kj-b(k^2+2j),\\[2pt]
 (t^2-u)J(t) &u\ge0,\quad u(2u+c_2)\disc_t J=0 .
\end{array}
\]
Use real parameters only. In the second row substitute $2k=S-b$ and $2j=c_2-k^2-2bk$ before solving for $b$. In the third,
$J(t)=t^3-St^2+(c_2+u)t+c_3-Su$.
For a monic polynomial with roots $\lambda_i$, the discriminant $\disc$ is $\prod_{i<j}(\lambda_i-\lambda_j)^2$. It vanishes precisely at a repeated root.
\item \emph{Two isolated marks.} Their sum $k$ lies in $[0,S]$. Put $f=S-k$ and take the following four choices for their product $j$.
\[
 j=0,\quad k^2/4,\quad c_2-kf-f^2/3,\quad (c_2+3k^2-2Sk)/2 .
\]
On each curve put $u=c_2-kf-j$, $v=c_3+ku+fj$. Take $k=0,S$, the intersections with the other curves and the zeros of $\frac{d}{dk}(ju-kv)$ after substitution. Include both real roots of $t^2-kt+j$.
\item \emph{One isolated mark.} First take $h=S-a$ for the real solutions of
$c_2=S(h+2a)-3(h^2+a^2)$ after substitution. Next put
\[
 \Gamma=5S^2/4-3c_2,\qquad \omega=18Sc_2+27c_3-5S^3.
\]
If $\Gamma>0$, take the roots $0\le X\le\sqrt{\Gamma/5}$ of
\[
 (\omega+2X^3)^2=36X^4(\Gamma-X^2).
\]
Set $Y=\sqrt{\Gamma-X^2}$ and include $h=(Y+S/2)/3$ only if $2X^2(3Y-X)=\omega$.
\end{enumerate}
For each candidate $h\in[0,S]$ with $p(h)\le0$, apply Test~\ref{test:quartic} to $q_h$. On success put its matrix on $2345$, take $d_1=h$, $V=-p(h)$ and return $\mathcal H$. If no choice works, continue with Test~\ref{test:product}.
\end{test}

\paragraph{Maximizing the coefficient of $t$.}
We can calculate the four-cycle on $2345$ last. Its contribution $-w(t-h)$ leaves the value at $h$ unchanged. It therefore suffices to reach a coefficient of $t$ at least as large as $L$.
Consider trials $(t-h)\widetilde q$ with the given $S,c_2,c_3$, where the quartic $\widetilde q$ comes from independent nonnegative weights. Require $0\le h\le S$ and $p(h)\le0$, evaluating the given $p$. Maximize the linear coefficient over these trials. Omitting four-cycles leaves a closed bounded set of weights, so a maximum exists if there is any trial.

A successful scalar gives a trial reaching at least $L$ after dropping its four-cycle. Thus we can correct the linear coefficient at a maximum. The corrected polynomial agrees with $p$ except for its constant and vanishes at $h$. It is therefore $p(t)-p(h)$, with quotient $q_h$.
Suppose some scalar works but the initial trials fail. At the maximum we then have $0<h<S$ and $p(h)<0$, since the same $h$ works after the correction. For fixed $h$ the first three quartic coefficients are fixed and an increase in the quartic constant increases the linear coefficient by the same amount. This gives the three cases of Section~\ref{quartic}.

\paragraph{Real roots.}
Let the quartic split into two real pairs, each of positive sum.
Suppose we can choose four distinct roots of the trial quintic, say $r_1,\ldots,r_4$. Hold the fifth root fixed. A change in $r_i$ changes the first four power sums at rates $1,2r_i,3r_i^2,4r_i^3$. The determinant of these columns is $24\prod_{i<j}(r_j-r_i)$ by the Vandermonde formula. It is nonzero since the four roots are distinct.
The inverse function theorem says here that every nearby choice of the four sums comes from four nearby real roots. In particular we can change the fourth sum while keeping the first three fixed. Newton's identities then say that decreasing the fourth by $4\epsilon$ increases the linear coefficient by $\epsilon$ without changing $S,c_2,c_3$. For a small change the pair sums stay positive and the inequalities on $h$ stay strict. Thus there are at most three distinct roots.

Five roots taking at most three distinct values give a triple root or two double roots, allowing higher multiplicities. The second derivative of the trial is $p''$ since only the linear and constant terms can differ. Try a triple root $b$ with $p''(b)=0$.
The quotient by $(t-b)^3$ is
$t^2+(3b-S)t+6b^2-3Sb+c_2$. For two double roots use
$(t-b)(t^2-kt+j)^2$, where
\[
 2k=S-b,\qquad 2j=c_2-k^2-2bk,\qquad c_3=-2kj-b(k^2+2j).
\]
After substituting $k$ and $j$, the last right hand side has leading term $-5b^3/8$.

If a pair has sum zero, we lose the freedom to move its two roots independently. Write them as $\sqrt u,-\sqrt u$, $u\ge0$. This gives
\[
 (t^2-u)J,\qquad J=t^3-St^2+(c_2+u)t+c_3-Su .
\]
The linear coefficient is $-u(c_2+u)$. Try the endpoint $u=0$, the stationary point $u=-c_2/2$ and the real zeros in $u$ of $\disc J$, the discriminant of the cubic in $t$. The coefficient of $u^3$ in this discriminant is $-4$. Away from these zeros the three simple real roots of $J$ persist under a small change, with one near $h$ and the other two still of positive sum $S-h$. The test includes every singleton $h$ leaving two real pairs of nonnegative sum. The quartic test checks the actual quotient $q_h$ in every case.

\paragraph{Two isolated marks.}
For two isolated marks $h,a$ of given sum $k=h+a$ their product $j=ha$ runs from $0$ to $k^2/4$, with the largest value at $h=a$. Conversely they are the roots of $t^2-kt+j$.
Write the trial as $(t^2-kt+j)J$, where $J=t^3-ft^2+ut+v$ has a positive triangle. Then $f=S-k$,
$u=c_2-kf-j$ and $v=c_3+ku+fj$. The bounds on the marks and the cubic give
\[
 0\le k\le S,\qquad \max\{0,c_2-kf-f^2/3\}\le j\le k^2/4 .
\]
As $j$ increases, $u$ decreases at rate one and $v$ changes at rate $f-k$. Hence the linear coefficient $ju-kv$ is strictly concave in $j$, with derivative $c_2+3k^2-2Sk-2j$. We try its vertex and the two ends of the interval.
We obtain
\[
 j=0,\quad k^2/4,\quad c_2-kf-f^2/3,\quad (c_2+3k^2-2Sk)/2 .
\]
The other tests $J(d)<0$ of Section~\ref{blocks} and $p(h)<0$ remain strict for small feasible changes. This holds even at $h=a$, since the two roots approach the same mark.

Next allow the sum $k$ to vary. Along any of the four curves the coefficient can have a local maximum away from an endpoint or intersection only where its derivative in $k$ vanishes.
For each choice try $k=0,S$, the intersections of the four curves
and the stationary points of $ju-kv$ after substitution. The
coefficients of $k^2$ in $j$ are $0,1/4,2/3,3/2$, and those of
$k^4$ in $ju-kv$ are $-1,-5/16,5/9,5/4$, respectively. Try both
roots of $t^2-kt+j$ as $h$.

\paragraph{One isolated mark.}
Suppose the quartic has a positive edge $x$ at the mark $a$ omitted by a positive triangle of weight $y$. We have two marks to choose, $h$ in the quintic and $a$ in the quartic. To allow for the possibility that the other two marks both vanish, we first keep their sum fixed.
Put $f=S-h-a$. The quartic has trace $S-h>0$, so \eqref{traces} gives $a>f$. In \eqref{opt} we have $A=S-h$, $B=c_2-h(S-h)$, $x=M(a)/2$ and $j=a(f-a)-x<0$. The excess over $L$ equals the excess over the constant of $q_h$. By \eqref{opt},
\[
 W(h,a)=x^2-q_h(a),\qquad 2x=2(S-h)a-3a^2-c_2+h(S-h).
\]
Replace $(a,h)$ by $(a+\epsilon,h-\epsilon)$. This keeps $f$ fixed and works for both signs of small $\epsilon$, even if $f=0$, since $h,a,x,y>0$, $p(h)<0$ and $j<0$.
To differentiate without dividing by $a-h$, use $q_h(a)=a^4-(S-h)a^3+Ba^2+(c_3+hB)a+L+h(c_3+hB)$. Substitution gives
\[
 0=(\partial_a-\partial_h)W=(h+a-f)\{h(h-a)-x\}.
\]
Since $h+a-f>0$, we have $x=h(h-a)$, hence $h>a$, and
$c_2=S(h+2a)-3(h^2+a^2)$. For $f=0$ try the roots of this quadratic with $h=S-a$.

If $f>0$ we can also vary $a$ at fixed $h$. Then $W_a=0$ gives $y=(a-f)x$ by \eqref{traces}. Substitution and the second derivative test give
\[
 c_3=6a^2h+2a^3+S(2h^2-4ah-a^2),\qquad
 W_{aa}=2(h+a-f)(3a-S)\le0 .
\]
Since $h+a-f>0$, the sign of $W_{aa}$ bounds $a$ by $S/3$. Completing the squares in the equation for $c_2$ gives a circle.
Write $X=S-3a\ge0$, $Y=3h-S/2$. Then $2(Y-2X)=h+7a-5f>0$ since $h>a>f$. The equations become
\[
 X^2+Y^2=5S^2/4-3c_2=\Gamma,\qquad
 2X^2(3Y-X)=18Sc_2+27c_3-5S^3.
\]
For $\Gamma>0$ put $Y=\sqrt{\Gamma-X^2}$. There is at most one
solution in $[0,\sqrt{\Gamma/5}]$, since the derivative of the left
side of the second equation is $6X(2Y+X)(Y-X)/Y>0$ away from zero.
Move $-2X^3$ to the right and square once to obtain a sextic. Check the original equation and recover $a=(S-X)/3$, $h=(Y+S/2)/3$.

\paragraph{Recovering the matrix of Example~\ref{running}.} Start with
\[p(t)=t^5-8t^4-15t^3+184t^2+115t-1426.\]
The sextic in this example is $(248+2X^3)^2=36X^4(125-X^2)$, since $\Gamma=125$ and $18Sc_2+27c_3-5S^3=248$. At $X=2$ we get $Y=11$ and the unsquared equation reads $2\cdot4(33-2)=248$.
This gives $a=2$, $h=5$, $f=1$, $x=5(5-2)=15$ and $y=(a-f)x=15$. In fact $p(2)=-676$ and $p(5)=-1$, so $q_5(2)=(-676+1)/(2-5)=225=x^2$. Thus the four-cycle has weight zero.
The other pair has trace $1$ and constant $j=a(f-a)-x=-17$. Take marks $0,1$ and edge weight $17$. Finally $V=-p(5)=1$. This recovers Figure~\ref{chain}.

\needspace{7\baselineskip}
\begin{corollary}\label{shortcut}
Suppose $p$ is a quintic of positive trace with Perron root $\rho$. Assume $p$ is nonpositive throughout $[0,\min(S,\rho)]$. This includes the case of two nonreal conjugate pairs. Then every realizable $p$ has a realization with its first mark isolated before inserting $V$. Equivalently, realizability is decided by the scalar test alone.
\end{corollary}

\begin{proof}
For two nonreal conjugate pairs both quadratic factors are positive on the real axis, while $t-\rho\le0$ on the interval. A successful scalar test gives a matrix. For the converse take any realization and order its marks $d_1\ge\cdots\ge d_5$.
Since $d_1\le S$ and $d_1\le\rho$ by comparison with the diagonal matrix, every $h\in[0,d_1]$ passes the sign test. We need only reach a linear coefficient at least $L$ with such a scalar.
Drop the four-cycles and place the triangles on $345$, which omits the largest sum $d_1+d_2$. Exchange weight between meeting edges as in Section~\ref{setup}, keeping $S,c_2,c_3$ fixed and never decreasing the linear coefficient.
If the triangles disappear, take the middle matching root as $h$ and pair the others from the outside in. By Lemma~\ref{matching} the pair sums are nonnegative. Setting all marks to zero or all to $d_1$ gives middle roots $0,d_1$, respectively, so $0\le h\le d_1$.

Otherwise the edges are disjoint. If an edge $1j$ of weight $u$ remains, it is the only one at $1$. As we have five indices, some $k$ meets no edge.
Move this edge, if present, to $kj$ and add $u(d_1-d_k)$ to the triangle to restore $c_3$. Disjoint edge products are unchanged. For the remaining indices $l,m$ the gain in $L$ is
$u(d_1-d_k)(d_1+d_2-d_l-d_m)\ge0$. This isolates $h=d_1$.
In either case restore $L$ with the quartic four-cycle and insert $V=-p(h)\ge0$.
\end{proof}

\section{Choosing the quadratic and the cubic}\label{product}
In this section $h$ denotes the trace of the quadratic block, so $h$ is the sum of two marks. Its constant $j$ and this sum determine the cubic.
Use $F=t^2-ht+j$, $J=t^3-ft^2+ut+v$ as in Section~\ref{blocks}.
Comparison of coefficients in the product gives
\[
\begin{gathered}
 0\le h\le S,\qquad f=S-h,\qquad u=c_2-hf-j,\qquad v=c_3+hu+fj,\\
 L_0=ju-hv,\qquad K_0=jv .
\end{gathered}
\]
Write $Z=L_0-L$. If the four-cycle omits a mark $r$, the constant before inserting $V$ is $\ck=K_0+rZ$. When $Z=0$ we simply have $\ck=K_0$.

\begin{test}[A quadratic and a cubic]\label{test:product}
For the quintic $p$ with $S>0$, calculate $(h,j)$ in the three ways below. Use only real solutions. Unless the marks are specified, use the constructions of Section~\ref{blocks} for $F$ and $J$ on $12$ and $345$ respectively.
\begin{enumerate}[label=\textup{(\arabic*)}]
\item \emph{No four-cycle.} Take $s=0$, the zeros of $p'$ and the zeros of $s^4+c_2s^2+L$. Divide $p(t)-p(s)$ by $t-s$ and find all real roots of the quotient. Include $s$ and take every pair from this list, counting multiplicities. Use its sum and product for $h,j$.
Also solve $L_0=L$ for $j$ at $h=0,S$ and for $h$ along $j=c_2-hf-f^2/3$. Require $Z=0$ throughout this part.
\item \emph{Vary the omitted mark $r$.} In each row set $\ell=(f-r)/2$ where needed. Substitute $j=c_2-hf-u$ and $v=c_3+hu+fj$ into $\ck$. Use the endpoints and all zeros of $d\ck/dr$ in the given interval.
\[
\begin{array}{@{}ccccc@{}}
 \toprule
 \text{Condition}&r&u&\text{Marks of } F&\text{Marks of }J\\
 \midrule
 h=r &[0,S]& f^2/3 & r,0& f/3,f/3,f/3\\
 f=r &[0,S]& 0 & h/2,h/2&0,0,r\\
 h=0 &[S/3,S]& 2r\ell+\ell^2&0,0&\ell,\ell,r\\
 \bottomrule
\end{array}
\]
Omit index $1$ in the first row and $5$ in the other two. Also take $h=r=S$, $j=(S^3+2Sc_2+c_3)/(4S)$, with marks $S,0$ on $12$ and index $1$ omitted. Use Section~\ref{blocks} for this last cubic.
\item \emph{Two parameters.} To get the remaining pairs of marks $\ell,r$ we calculate the distance $d=r-\ell$. Put
\[
 s=S-5\ell,\quad B=p'''(\ell)/6,\quad C=p''(\ell)/2,\quad D=p'(\ell).
\]
Set $\delta=2d-s$, $x=d^2-2d\delta-B$ and form
\[
 g_2=B(3d^2-2sd+B)+D,\qquad g_4=d^2\delta^2-x^2-C\delta .
\]
Take the roots $0<\ell<S/3$ of $\operatorname{Res}_d(g_2,g_4)$, the determinant defined in Section~\ref{prod:last}. At each root take every positive root $d$ of $g_4$ satisfying $g_2=0$, even if $B=D=0$. Use $r=\ell+d$, $h=S-r-2\ell$, $u=2r\ell+\ell^2$, $j=c_2-hf-u$, with marks $h,0,\ell,\ell,r$ and index $5$ omitted.
\end{enumerate}
For the table and part~(3), take $b_{12}=d_1d_2-j$, $b_{45}=0$, $Y_{345}=-J(d_5)$. For the extra choice $h=r=S$ use $b_{12}=-j$. Insert $Z$ as $Z_i$ when index $i$ is omitted. Put $V=\ck-K$. Return the first nonnegative matrix with characteristic polynomial $p$. If all choices fail, use Test~\ref{test:join}.
\end{test}

For $Z=0$ we will find a product whenever one has $K_0\ge K$. For $Z>0$ Proposition~\ref{forms} lets us restrict the search to products attaining the largest constant $M$ among all independent weights at $L$.

\subsection{Without a four-cycle}\label{pureproduct}
Part~(1) allows us to vary the constant without keeping any particular mark. We maximize the constant among products at fixed $S,c_2,c_3,L$.
As $h$ varies from $0$ to $S$, the constant $j$ lies between $c_2-hf-f^2/3$ and $h^2/4$ by Section~\ref{blocks}. The other tests and $L_0=L$ define a closed subset of this compact region.

Only the constant can differ from $p$, so knowing one root $s$ gives the whole polynomial $p(t)-p(s)$. The derivatives are unchanged by this shift of the constant, as is the odd part. Thus a repeated root satisfies $p'(s)=0$, and a nonzero opposite pair satisfies $p(s)-p(-s)=2s(s^4+c_2s^2+L)=0$. Try $s=0$ as well.
A repeated root is real since the quadratic has real roots and a cubic has no room for a repeated nonreal pair. For each real $s$ so obtained divide out $t-s$, solve the quartic and try all real pairs among the five roots.
Also try $h=0,S$ and $u=f^2/3$. In the first two cases solve $L_0=L$
for $j$, and in the last case for $h$ after substituting
$j=c_2-hf-f^2/3$. The leading terms are $-j^2$ and $5h^4/9$,
respectively.

At a maximum outside this list $F$ and $J$ would be relatively prime. Consider a linear dependence between the five first derivatives of the product. It reads $\dot FJ+F\dot J=0$ with $\deg\dot F<2$ and $\deg\dot J<3$. The two distinct roots of $F$ are not roots of $J$, so they are both zeros of $\dot F$. Hence $\dot F=\dot J=0$.
The derivative is therefore an invertible $5\times5$ matrix. If the inequalities on the blocks are strict, the inverse function theorem lets us increase the constant alone while preserving the factorization into realizable blocks. The only remaining boundary is $J(d)=0$. Then Section~\ref{blocks} gives two real pairs and a singleton. We excluded repeated, zero and opposite roots, so the roots are simple and both pair sums and the singleton are positive. A small increase of the constant preserves this grouping as in Section~\ref{quartic}. Keeping one pair and taking the other three roots together gives the required two blocks, again contradicting maximality.

\subsection{With a four-cycle}\label{withcycle}
The term $rZ$ in the constant suggests a variation. Keep both block polynomials fixed and increase the omitted diagonal mark $r$. This keeps $Z=L_0-L$ fixed and, for $Z>0$, increases the constant.
Assume the constant is the global maximum $M$. Without triangles, Section~\ref{matchfive} gives a scalar or a product
with a positive triangle. Indeed, $D\ge d>0$ there, so the term $Du$
either gives a triangle or leaves $D$ isolated. Without edges we
already have a scalar. Otherwise Corollary~\ref{fixed:test} and
Lemma~\ref{omitted} give a unique largest mark $r$. Recall that $m=r^2-\Phi(t^2)$ in Section~\ref{variation}. The positive triangle in the cubic leaves the pair $F$, so $\Phi(F)=0$ gives $m=F(r)$. For any pair containing the index of $r$, the pair inequality reads $-b_{ij}-m\ge0$. Thus $m\le0$. If $m=0$, no edge meets $r$. Move the triangle to omit the two largest marks and restore $L$ with the four-cycle. Both omitted quadratics vanish at $r$, so the polynomial keeps its value at $r$ and hence its constant. This isolates $r$.

Suppose $m<0$. The two roots of $F$ lie on opposite sides of $r$.
If $r$ belongs to the pair, its edge has weight $-m>0$. As long as the partner mark $h-r$ is positive, increase $r$, decrease its partner and adjust the edge to keep the determinant $j$. This would improve the constant. Thus $r=h$.
If $r$ belongs to the cubic, we have $h<r$. Otherwise the pair could use marks $r,h-r$ and edge $-m$, giving either a tie at the largest mark or a larger mark to omit.

When the cubic contains $r$, we have $J(r)<0$ since the triangle is positive. Put $\ell=(f-r)/2$. The remaining marks have sum $2\ell$ and product at most $\ell^2$, so $u\le2r\ell+\ell^2$. In fact the choice of equal marks attains this bound before we insert an edge.
Use marks $\ell,\ell$ beside $r$, an edge of weight $2r\ell+\ell^2-u$ between them and a triangle of weight $-J(r)$. If $r<f$ and the edge were positive, both weights would remain positive on increasing $r$ slightly. Thus either $r=f$ or $u=2r\ell+\ell^2$ with $0<\ell<r$. We can use independent weights in this variation. For $r=f$ we still have to exclude $u<0$ before putting $r$ last in the matrix, since the edge on $34$ is absent. When $r$ belongs to the pair, start the cubic with its distinguished mark, leaving $45$ as its only possible edge.

The three rows of Test~\ref{test:product}(2) have $u=d_3d_4+d_3d_5+d_4d_5$, as does part~(3). Hence
\[ J(t)=(t-d_3)(t-d_4)(t-d_5)+J(d_5), \]
which explains the triangle and the absence of an edge. In the last row $h=0$ and $r<f$, so $0<\ell<r$ gives $S/3<r<S$. The pair edge, triangle and four-cycle stay positive under small changes of $r$. Thus the derivative of $\ck$ vanishes there.
In the three rows the leading terms of $\ck$ are $r^5/3,2r^5,-9r^5/16$, respectively, so the derivatives are quartics. We next justify the first two rows.

\subsection{When a single mark carries the trace of a block}
In the first two rows the omitted index has mark $r$. Its block has trace $r$, which means $h=r$ in the first row and $f=r$ in the second. We compare constants by evaluating at the omitted mark. The four-cycle contributes zero there. Thus $F(r)J(r)=P_0(r)+\ck$ with $P_0=p-K$. We fix $r$ for the moment and choose $m=F(r)$ as our variable.
Put $\alpha=2r-h$, $\beta=r+2h-S$. Substituting $j=m-r^2+hr$ gives $J(r)=\gamma-\beta m$, hence
\[
 \mathcal K=m\gamma-\beta m^2-P_0(r),\qquad
 \gamma=\begin{cases}
 4r^3-3Sr^2+2c_2r+c_3& (h=r),\\
 Sc_2+c_3-2rh^2&(f=r).
 \end{cases}
\]
At fixed $r$ raising $m$ raises $j$ and lowers $u$ by the same amount. For small changes the pair edge, triangle and four-cycle stay positive by continuity, so only a boundary in $u$ needs separate treatment.
For $h=r$ we have $J(d)<0$ and the boundary $u=f^2/3$. For $f=r$ we have $J(r)<0$ and the boundary $u=0$ since both other cubic marks are zero. Varying $r$ along these equalities gives the first two rows of Test~\ref{test:product}(2), with both endpoints included.

When $m$ is free, the derivative $\gamma-2\beta m$ vanishes and the second derivative $-2\beta$ is nonpositive. Thus $\gamma=2\beta m$, $J(r)=\beta m$ and $\beta\ge0$. At $r=S$ this gives the extra choice above for $h=r$ since $\beta=2S$ and $j=m$. For $f=r=S$ it would give $J(r)=0$, a contradiction.

Otherwise both $r,m$ are free.
The identity $J(r)=\beta m$ determines the form of the remainder on dividing $J$ by $F$. Comparing the two highest coefficients gives quotient $t-r+\beta$. At $t=r$ the remainder vanishes, so it is a multiple of $t-r$. Write $w=t-r$.
With $\eta=J'(r)-m-\alpha\beta$ we get
\[
 F=w^2+\alpha w+m,\qquad J=(w+\beta)F+\eta w.
\]
In $\gamma',\beta'$ we vary $r$ along the given trace condition. In $(FJ)'(r)$ we differentiate the fixed polynomial in $t$ and then set $t=r$. Thus the first derivative test in $r$ and the four-cycle formula give
\[
 m\gamma'-\beta'm^2=P_0'(r)=(FJ)'(r)-Z .
\]
A maximum in each variable separately need not be a maximum in the plane. We check all slopes $\nu$ by varying $r,m$ at rates $1,\nu$. If $N=\tfrac12\nabla^2\mathcal K$ is half the matrix of second derivatives, we need $N_{rr}+2\nu N_{rm}+\nu^2N_{mm}\le0$ for every $\nu$.
Here $N_{mm}=-\beta$. The last column below is used only when $\beta>0$.
\[
\begin{array}{@{}cccc@{}}
 \toprule
 \text{Condition}& Z & N_{rm} & N_{rr}+N_{rm}^2/\beta\\
 \midrule
 h=r &-m\eta &\alpha\beta+\eta-m & \beta m+\alpha(\eta-m)+(\eta-m)^2/\beta\\
 f=r &m\eta &\alpha\beta+m &(\beta-\alpha)m-\alpha\eta+m^2/\beta\\
 \bottomrule
\end{array}
\]
To check the first column of values, use $(FJ)'(r)=m(2\alpha\beta+m+\eta)$ in the stationarity equation. For the other columns use $\beta'=3$ when $h=r$ and $\beta'=-1$ when $f=r$. We have
\[
 N_{rm}=\gamma'/2-\beta'm,\qquad
 N_{rr}=m\gamma''/2-(FJ)''(r)/2,
\]
with $(FJ)''(r)/2=2\alpha m+\beta(\alpha^2+2m)+\alpha\eta$ by the displayed product.

For $f=r$ we have $\beta=h>0$. For $h=r$, if $\beta=0$, the first row gives $\eta>0$ since $Z=-m\eta>0$. Then $N_{rm}=\eta-m>0$, so a large positive $\nu$ contradicts the inequality. Thus $\beta>0$.
Completing the square in $\nu$ gives the last column minus $\beta(\nu-N_{rm}/\beta)^2$. Choose $\nu=N_{rm}/\beta$.
That column is therefore nonpositive. This excludes $f=r$, since then $\eta<0$, $\beta=h<r<\alpha$ and all three terms are positive.

For $h=r$ we have $\eta>0$. Put $\tau=(\eta-m)/\beta>0$. Dividing the inequality by $\beta$ gives $\tau^2-(\beta-r)\tau+\eta\le0$. The quadratic is positive at zero and nonpositive at $\tau$, so it has two positive roots $u_1\le u_2$, possibly equal. Their sum is $\beta-r=2r-S<r$ and their product is $\eta$.
The point of these roots is that they supply precisely the sum and product needed to expand $(F+u_1w)(F+u_2w)$.
Put $F_i=F+u_iw$. Using $F=tw+m$ we find
\[
 FJ-Zw=(t+\beta-r)F^2+\eta w(F+m)
      =tF_1F_2+m(u_2F_1+u_1F_2).
\]
Both $F_i(r)=m<0$ and their traces are $r-u_i\in(0,r)$. Since $-mu_2,-mu_1>0$, Lemma~\ref{factor} gives a product without a four-cycle.

\subsection{The remaining product}\label{prod:last}
The last row of Test~\ref{test:product}(2) covered $h=0$ when the cubic contains $r<f$. Suppose $0<h<r<f$, $f=r+2\ell$ and $u=2r\ell+\ell^2$. Use pair marks $h,0$ and $J=(t-r)(t-\ell)^2-Y$ with $Y>0$.
We will vary $r$ and the repeated mark $\ell$. The trace fixes $h=S-r-2\ell$, then $u$ fixes $j$ and the next coefficient fixes $v$, hence $Y=-r\ell^2-v$.
Put $x=-F(r)>0$, $d=r-\ell>0$, $\delta=r+\ell-h>0$. We have $j=-x-r(r-h)<0$, so the pair edge stays positive. The strict inequalities $0<h<r$, $0<\ell<r$, $Y,Z>0$ persist for small changes in either variable. With $h=S-r-2\ell$, differentiating $x=-r(r-h)-j$ and $Y=-r\ell^2-v$ gives
\[
 x_r=-2(d+\delta),\quad x_\ell=-2\delta,\quad
 Y_r=x,\quad Y_\ell=2(x+d\delta).
\]
Since $\ck=xY-P_0(r)$, setting the two partial derivatives to zero gives
\[
  0=-2\delta Y+2x(x+d\delta),\qquad
  P_0'(r)=-2(d+\delta)Y+x^2 .
\]
The derivative $P_0'(r)$ also comes from the polynomial before inserting $V$. Here we hold all weights fixed, including $Z$.
As $F'(r)=2r-h=d+\delta$ and $J'(r)=d^2$, we get $P_0'(r)=-(d+\delta)Y-xd^2-Z$. Hence
\[
 Y=x(x/\delta+d),\qquad Z=dx(x/\delta+\delta).
\]

The full cycle changes only the constant, even after a translation. We choose the translation that makes the repeated mark zero.
Write $p(t+\ell)=t^5-st^4+Bt^3+Ct^2+Dt+\text{constant}$, where
$s=S-5\ell$, $B=p'''(\ell)/6$, $C=p''(\ell)/2$ and $D=p'(\ell)$.
Before the last decrease in the constant the shifted polynomial is
\[
 [(t-d)(t+\delta)-x][t^2(t-d)-Y]-Z(t-d).
\]
We can read off $s=2d-\delta$ and $B=d^2-2d\delta-x$. For instance the next coefficient is $d(d\delta+x)-Y$, so $C=d^2\delta-x^2/\delta$. Together we get
\[
 \delta=2d-s,\quad x=d^2-2d\delta-B,\quad C\delta=d^2\delta^2-x^2,\quad D=xB .
\]
We are looking for a positive root $d$ common to the last two equations after we substitute the first two. These are precisely $g_2=g_4=0$ from Test~\ref{test:product}(3). We have $3\ell<h+r+2\ell=S$, so the interval for $\ell$ includes every possibility. If $B=D=0$, the equation $D=xB$ is automatic, but $g_4$ still has leading term $-5d^4$.

Evaluation at $d$ is a linear operation on the six coefficients of a polynomial of degree at most five. A common root gives zero on evaluating each of $d^3g_2,d^2g_2,dg_2,g_2,dg_4,g_4$. The resultant is the determinant of the Sylvester matrix formed by their six coefficient rows in descending powers.
At a common root $d$ the matrix annihilates $(d^5,d^4,\ldots,1)^{\mathsf T}\ne0$, so the determinant vanishes.

Each polynomial has total degree four. Thus a coefficient of $d^j$ in either argument has degree at most $4-j$ in $\ell$. We need the sum of the six indices $j$ in any determinant term.
The column degrees sum to $5+4+\cdots+0=15$. The shifts of the rows sum to $(3+2+1+0)+(1+0)=7$, leaving $15-7=8$ powers of $d$ in the original arguments. Since each has total degree four, the degree in $\ell$ is
at most $6\cdot4-8=16$. Its leading coefficient is the resultant
of the top homogeneous parts at $\ell=1$, namely
$5(6d^2+20d+21)$ and $-5(d^2+4d+5)(d^2+4d+6)$. This gives
$21\,515\,625$ independently of the input.

\section{Choosing the joining edge}\label{choose}
We come to the third form of Proposition~\ref{forms}. On the diagonal we have $a,0,0,0,f$ with $a>f$. The weights on $12,23,45$ are $x,U,d$ respectively, with $d=-h$ in the proposition, and the triangle on $345$ has weight $Y$. We first solve for $x$.
For $S/2<a\le S$ put $f=S-a$, $k=a-f$, $g=af-c_2$. Matching the coefficients of $p$ through $L$ gives
\begin{equation}\label{join:matrix}
\begin{aligned}
 x&=\frac{a^2g-ac_3+d(g-d)-L}{ak}, & U&=g-d-x,\\
 Y&=aU+f(g-d)+ad-c_3, & K_0&=xY-adU .
\end{aligned}
\end{equation}
The denominator $ak$ is positive. Take $V=K_0-K$.

\begin{test}[Joining the blocks on $12$ and $345$]\label{test:join}
For a quintic of positive trace that has failed Tests~\ref{test:scalar} and~\ref{test:product}, take the following choices of $a,d$ in \eqref{join:matrix}.
\begin{enumerate}[label=\textup{(\arabic*)}]
\item \emph{All trace at one mark.} Put $a=S$. Since $x+U=g-d$, we need $d\in[0,g]$. Solve the three quadratic inequalities $x,U,Y\ge0$ there. Take every endpoint, including isolated points, and the zeros of $\partial K_0/\partial d$ in these intervals.
The interval is empty for $g<0$. The derivative in $d$ has degree at most three. If it vanishes identically, the endpoints suffice.
\item \emph{Two positive marks.} For $S/2<a<S$ write
\begin{equation}\label{join:change}
 R(a)=g^2+4a^2g-4ac_3-4L,\qquad
 v=2d-g,\qquad x=\frac{R(a)-v^2}{4ak}.
\end{equation}
With $R'=dR/da$ form the quartic in $v$
\begin{equation}\label{join:quartic}
 T(a,v)=(R-v^2)(R-v^2-kR'-2k^2v)+16ak^2p(a).
\end{equation}
Solve $\disc_v(T)/(256k^4)=0$ for $a$. Retain only $S/2<a<S$ with $R(a)>0$. For each such $a$, calculate the positive root of
\[
 T_v/2=2v^3+3k^2v^2+(kR'-2R)v-k^2R=0 .
\]
Keep only $T(a,v)=0$ and put $d=(g+v)/2$.
\end{enumerate}
In both parts require $x,U,d,Y,V\ge0$. Return the first such $\mathcal H$ with characteristic polynomial $p$. If neither part succeeds, the list is not realizable.
\end{test}

\paragraph{From a sign condition to a double root.}
At $a=S$, the constraint $x+U=g-d\ge0$ leaves only the intervals of part~(1). The maximum of $K_0$ on each interval is attained at one of the listed points. To see the role of $T$ in part~(2), we complete the square in $d(g-d)$, giving \eqref{join:change}, and substitute in $K_0$. This gives
\begin{equation}\label{join:sign}
 T(a,v)=16ak^2(K-K_0).
\end{equation}
Thus a realization gives $T\le0$. To obtain equality and a vanishing derivative as well, we increase the first mark as far as possible.
Suppose all earlier trials failed, including $a=S$. If the polynomial comes from independent weights, Proposition~\ref{forms} gives a join at $a_0\in(S/2,S)$ and $v_0\ge(a_0-f)f\ge0$, with $f=S-a_0$. Maximize $a$ subject to
\[
 a_0\le a\le S,\quad v\ge0,\quad T\le0,\quad x,U,d,Y\ge0 .
\]
This set is closed since $ak$ stays positive. It is bounded since $x\ge0$ gives $v^2\le R(a)$. Thus the maximum is attained, with $a<S$ since the endpoint trial failed. Also $x,U,Y>0$.
Indeed, before inserting $V$, the equality $x=0$ isolates the first
mark, $U=0$ splits the matrix after the second index, and $Y=0$
splits it after the third. The latter two products have $Z=0$.
Any such equality would have given a successful earlier trial. We have $R>0$ and $d>0$ by $g=v+2x+2U$.

The strict signs of $x,U,d,Y$ persist near this point. If we could make $T$ negative by a small change in $v$, we could then increase $a$, a contradiction. Thus $T=0$ and $v$ is a local minimum of $T$ on $[0,\infty)$. It is interior since $T_v(a,0)=-2k^2R<0$.
Hence $T=T_v=0$.
The cubic $T_v/2$ starts below zero, is strictly convex for $v>0$ and tends to infinity. Hence there is only one positive zero. A common zero of $T$ and $T_v$ makes the discriminant vanish, as required in Test~\ref{test:join}.

\paragraph{The degree.}
We show that the discriminant equation has degree twenty for every input by computing its leading coefficient.
The cubic coefficient in $T$ is $2k^2$. Translating all four roots by $k^2/2$ preserves their differences and removes this term. Put $z=v+k^2/2$. We obtain $T=(z^2-\xi)^2+4k^3bz+k^2\varepsilon$, where
\[
 \xi=R-kR'/2+3k^4/4,\quad b=(k^3-R')/4,\quad
 \varepsilon=16ap(a)-(R')^2/4-k^2R+k^3R'-3k^6/4 .
\]
For a monic quartic with roots $z_i$, the product $\prod_i T_z(z_i)$ is its discriminant, since the six pairs give sign $(-1)^6=1$. Equivalently we take the resultant with the derivative in $z$.
After dividing by $256k^4$, which is positive in our interval, we get
\[
 (\xi^2+k^2\varepsilon)\varepsilon^2-2k^2\xi(8\xi^2+9k^2\varepsilon)b^2-27k^8b^4.
\]
The leading terms of $k,\xi,b,\varepsilon$ are $2a,21a^4,5a^3,-152a^6$. Each term in the display has degree at most twenty. Substituting these leading terms gives coefficient $-13568$ at $a^{20}$.

Checking $T=0$ and the signs removes any extraneous solutions. This proves Theorem~\ref{main} in order five. \hfill\(\square\)

\subsection{The number of entries below the diagonal}
In Figure~\ref{chain} we used four of the seven places below the diagonal of $\mathcal H$. We show that four always suffice in order five, although their positions may depend on the list.
For a bound on the total number of nonzero entries in arbitrary order see Laffey \cite{Sparse}.
\needspace{7\baselineskip}
\begin{corollary}\label{sparse}
For $n=4,5$ a list of $n$ complex numbers is realizable if and only if it is the spectrum of a nonnegative lower Hessenberg matrix with at most $n-1$ nonzero entries strictly below the diagonal. In each order some lists require $n-1$ such entries in every nonnegative lower Hessenberg realization.
\end{corollary}
\begin{proof}
Call an entry below the diagonal a \emph{return}. Its length is that of the cycle it closes. In $\mathcal H$ its value is the cycle weight since the forward arrows have weight one. Sections~\ref{zero}, \ref{quartic} and~\ref{scalar}--\ref{choose} give the following possibilities.
\[
\begin{array}{ll}
\toprule
\text{Construction}&\text{Possible returns}\\ \midrule
\text{Quartic}& b_{23}, b_{45},Y_{345}, Z_1\\
\text{Scalar}& b_{23}, b_{45},Y_{345}, Z_1,V\\
\text{Product or trace zero in order five}& b_{12},b_{45},Y_{345}, Z,V\\
\text{Joining edge}& x,U,d,Y,V\\ \bottomrule
\end{array}
\]
Here $Z$ occupies at most one of the places $Z_1,Z_5$. Each row of the table lists $n$ possible returns. If one vanishes, we already have the desired bound. Suppose all $n$ are positive.

In the first three rows we have one return of each length $2,\ldots,n$ and a second return of length two. We can therefore vary two edge weights. Keep the diagonal fixed and change $b,c$ to $b-s,c+s$ for $0\le s\le b$. The sum stays fixed, so the coefficient of $t^{n-2}$ does too.
For $j=3,\ldots,n$ in order, restore the coefficient of $t^{n-j}$ by changing the return of length $j$. Its contribution is minus its weight times a monic polynomial of degree $n-j$. The coefficient we restore thus has slope $-1$ in this weight and higher powers are unaffected. Each correction is unique and continuous in $s$. Stop at the first zero of any return. Such a zero occurs at the latest when $s=b$, and all the entries are then nonnegative.

For the last row we vary only $d$ in \eqref{join:matrix} and calculate $x,U,Y$ and $V$ in that order. Keeping $a$ fixed gives continuous functions of $d$ since $a(a-f)>0$. As $d$ decreases to zero, we use the first value for which any return vanishes.
In the first three rows the edges and the corrected triangle weight are affine in $s$. Products of disjoint cycles can only pair two edges or an edge and a triangle. Thus the remaining weights have degree at most two in $s$. In the last row $x,U,Y$ have degree at most two in $d$, so $V$ has degree at most four. This gives the required matrix. The reverse implication follows from nonnegativity.

To force a cycle of each length from two to $n$, consider
\[
 t^n-\sum_{j=0}^{n-2}t^j .
\]
Its companion matrix is nonnegative. Trace zero forces every diagonal entry in any nonnegative realization to be zero. Unused indices give factors $t$. At most two disjoint cycles of length at least two fit on $n\le5$ indices, and two contribute positively. Thus each negative coefficient of $t^{n-j}$ requires a cycle of length $j$. In a lower Hessenberg matrix, start a cycle at its smallest index. Every forward step increases the index by one and the first backward step closes the cycle. A return from $k$ to $i$ therefore has length $k-i+1$. The $n-1$ different lengths require $n-1$ different returns.
\end{proof}

\needspace{11\baselineskip}
\subsection{The least increase of the first eigenvalue and Meehan's bound}\label{mee:sub}
We return to $(3,3,-2,-2,-2)$. In Section~\ref{zero} the two edges could not supply a sufficiently large coefficient of $t$. Increasing one $3$ to $3+s$ allows us to put some weight on the diagonal. Cronin and Laffey \cite[Section~2.1]{CL} give $0.39671\ldots$ and $0.51931\ldots$ as lower and upper bounds on the least such increase. They attribute the upper bound and the matrix used below to Meehan \cite{Meehan}.

\begin{corollary}\label{meehan}
The list $(3+s,3,-2,-2,-2)$ is realizable if and only if $s\ge s_*$, where $s_*$ has degree $16$ over $\mathbb Q$ and
\[
 0.519310982048602 < s_* < 0.519310982048603 .
\]
It is the unique $s$ in this interval for which the polynomial in \eqref{mee:quartic} has a positive double root.
\end{corollary}

\begin{proof}
A negative $s$ gives a negative trace. At $s=0$ we have already seen that the list is impossible. It suffices to find the first realization in $0<s\le13/25=0.52$ and to show that we can further increase the first root. We use the three forms of Proposition~\ref{forms} directly.
Write
\[
\begin{aligned}
 p_s(t)&=(t-3-s)(t-3)(t+2)^3=t^5-st^4-bt^3+ct^2+Lt+K,\\
 b&=15+3s,\qquad c=6s-10,\qquad L=60+28s,\qquad K=72+24s .
\end{aligned}
\]
A realization gives independent weights. By Proposition~\ref{forms} one of the three forms then gives $p_s+V$ for some $V\ge0$.

\smallskip\noindent
\emph{The scalar and the product.}
The scalar would give $p_s(h)=-V\le0$ at $0\le h\le s$, whereas both $h-3-s$ and $h-3$ are negative and $h+2>0$. For the product use Test~\ref{test:product}, writing $v_{\rm c}$ for the constant of the cubic. We have $f=s-h$, $u=-b-hf-j$ and $v_{\rm c}=c+hu+fj$. Hence
\[
\begin{aligned}
 L+Z&=ju-hv_{\rm c}=(j-h^2)(u-hf)-hc-h^3f,\\
 (j-h^2)+(u-hf)&=-b-2hs+h^2 .
\end{aligned}
\]
The product of two real numbers is at most a quarter of the square of their sum. Since $0\le h\le s$, $c<0$ and $Z\ge0$, we obtain
\[
 4L\le(b+2hs-h^2)^2-4hc\le(b+s^2)^2-4sc .
\]
But $(b+s^2)^2-4sc-4L=s^4+6s^3+15s^2+18s-15$ increases for $s\ge0$ and is still negative at $0.52$.

\smallskip\noindent
\emph{The trace on the first index.}
Only the join remains. Use $S=s$ in \eqref{join:change} and \eqref{join:quartic}. The first diagonal entry increases as $k$ goes from its initial value to $s$. We shall keep $v$ fixed and follow just two inequalities.
Put $a=(s+k)/2$, $f=(s-k)/2$, $g=af+b$, and let $\widehat R(k)=R((s+k)/2)$ with $R$ as in \eqref{join:change}. Thus $0<k\le s$ and
\[
 \widehat R=g^2+4a^2g-4ac-4L,\qquad \widehat R'=R'(a)/2.
\]
Write $D=\widehat R-v^2$ and $Q(k,v)=T((s+k)/2,v)$. By \eqref{join:change}--\eqref{join:sign},
\[
 D=4akx\ge0,\qquad Q=D^2-2kD(\widehat R'+kv)+16ak^2p_s(a)=-16ak^2V\le0.
\]
We retain only $D\ge0$ and $Q\le0$. Since $D\ge0$, replacing $v$ by $|v|$ leaves $D$ unchanged and can only decrease $Q$. We may take $v\ge0$ without claiming that the modified entries are all nonnegative.
We claim that both inequalities persist up to $k=s$.

Indeed, $g\ge15$, $2a^2<1$ and
\[
 \widehat R'=(2s+k)g-2a^2 k-2c\ge20+18s+14k,\qquad
 \widehat R''=b+3as+s^2/2-9a^2>0 .
\]
Thus $D$ increases. Differentiating $Q$ at fixed $v$ and using $da/dk=1/2$ gives
\[
 \frac{Q_k}{2k}=-\widehat R'(\widehat R'+kv)-D(\widehat R''+2v)+(8s+12k)p_s(a)+4akp_s'(a).
\]
For $0\le t\le s$ we have $0<p_s'(t)\le L<75$. For the lower bound use
$p_s'(t)\ge60-4(0.52)^4-3(16.56)(0.52)^2-20(0.52)>0$.
For the upper bound combine $5t^4-3bt^2\le0$ with $c<0$. Hence $p_s(a)\le p_s(s)=3(3-s)(2+s)^3<120$, the last expression being increasing up to $0.52$. It follows that
\[
\begin{aligned}
 \frac{Q_k}{2k}&\le -(20+18s+14k)^2+960s+1596k\\
 &=-(20-18s-14k)^2-480(s-k)-4k<0 .
\end{aligned}
\]

\smallskip\noindent
\emph{The first double root.}
Every realization therefore gives some $v\ge0$ with $v^2\le \widehat R(s)$ and $Q(s,v)\le0$. Put $R_*(s)=\widehat R(s)=3(s+1)(4s^2+11s-5)$. From $R_*(s)\ge0$ we get $s\ge s_0=(\sqrt{201}-11)/8>0.39$. The other inequality reads $G_s(v)\le0$, where
\begin{equation}\label{mee:quartic}
\begin{aligned}
 G_s(v)&=Q(s,v)=v^4+2s^2v^3+B(s)v^2-2s^2 R_*(s)v+C(s),\\
 B(s)&=30+4s-24s^2-6s^3-4s^4,\\
 C(s)&=225+60s-756s^2-306s^3-33s^4-162s^5-36s^6 .
\end{aligned}
\end{equation}
On $[s_0,0.52]$ we have $B>22$ and $0\le R_*<8.3$. Thus $G_s''(v)\ge44$ for $v\ge0$, with primes on $G_s$ denoting derivatives in $v$. Since $G_s'(0)\le0$ and $G_s'(0.11)\ge44(0.11)-2(0.52)^2(8.3)>0$, the minimum occurs at a unique $v_s\in[0,0.11)$.

Let $m(s)=G_s(v_s)$. This minimum is continuous since we can use the same compact interval $[0,0.11]$ for every $s$. It decreases strictly. Indeed, $B$ decreases and $R_*$ increases. The only possible positive term in $\partial G_s(v)/\partial s$ besides the $60$ in $C'$ is $4sv^3$, and
\[
 60-1512s+4sv^3<0\qquad (s_0\le s\le0.52,\quad 0\le v\le0.11).
\]

\noindent\emph{Isolating the minimum.}
Take the following three numbers as exact terminating decimals.
\[
 \ell=0.519310982048602,\qquad u=0.519310982048603,\qquad
 w=0.089637369026 .
\]
The bound $G_s''\ge44$ gives $G_s(v)\ge G_s(w)+G_s'(w)(v-w)+22(v-w)^2$ for $v\ge0$. Minimizing this quadratic and substituting in \eqref{mee:quartic} gives
\[
 m(\ell)\ge G_\ell(w)-G_\ell'(w)^2/88>7\cdot10^{-13},
 \qquad m(u)\le G_u(w)<-3\cdot10^{-13}.
\]
Thus $m$ has a unique zero $s_*$ in $(\ell,u)$. At this value $G_{s_*}$ has a double root $v_*=v_{s_*}>0$. All smaller $s$ have been excluded. Figure~\ref{touch} illustrates the change of sign of the minimum.

\begin{figure}[!htb]\centering
\begin{tikzpicture}[x=1cm,y=1cm,line cap=round,font=\small]
\draw[-{Stealth},ink] (0,-.7)--(0,3.54) node[above] {$G_s(v)$};
\draw[-{Stealth},ink] (0,0)--(8.86,0) node[right] {$v$};
\foreach \x/\a in {0/0,2.1/0.05,4.2/0.10,6.3/0.15,8.4/0.20}{
\draw[mid!30,line width=.28pt] (\x,-.07)--(\x,-.69);\draw[mid] (\x,0)--(\x,-.06);
\node[below,text=mid] at (\x,-.71) {$\a$};}
\foreach \y/\b in {0/0,.85/0.1,1.7/0.2,2.55/0.3}
{\draw[mid] (-.06,\y)--(0,\y) node[left=3pt] {$\b$};}
\fill[teal!7] (.01,-.65) rectangle (8.4,-.01);
\draw[mid,densely dotted,line width=.95pt] plot[smooth] coordinates {
(0.0000,2.22824) (0.1050,2.13604) (0.2100,2.04644) (0.3150,1.95945) (0.4200,1.87505) (0.5250,1.79326)
(0.6300,1.71408) (0.7350,1.63749) (0.8400,1.56351) (0.9450,1.49213) (1.0500,1.42336) (1.1550,1.35719)
(1.2600,1.29363) (1.3650,1.23267) (1.4700,1.17433) (1.5750,1.11858) (1.6800,1.06545) (1.7850,1.01493)
(1.8900,0.96701) (1.9950,0.92170) (2.1000,0.87901) (2.2050,0.83892) (2.3100,0.80145) (2.4150,0.76658)
(2.5200,0.73433) (2.6250,0.70470) (2.7300,0.67767) (2.8350,0.65326) (2.9400,0.63147) (3.0450,0.61229)
(3.1500,0.59573) (3.2550,0.58178) (3.3600,0.57046) (3.4650,0.56175) (3.5700,0.55566) (3.6750,0.55219)
(3.7800,0.55134) (3.8850,0.55311) (3.9900,0.55750) (4.0950,0.56452) (4.2000,0.57416) (4.3050,0.58642)
(4.4100,0.60131) (4.5150,0.61882) (4.6200,0.63896) (4.7250,0.66173) (4.8300,0.68712) (4.9350,0.71515)
(5.0400,0.74580) (5.1450,0.77908) (5.2500,0.81500) (5.3550,0.85355) (5.4600,0.89472) (5.5650,0.93854)
(5.6700,0.98499) (5.7750,1.03407) (5.8800,1.08579) (5.9850,1.14014) (6.0900,1.19714) (6.1950,1.25677)
(6.3000,1.31904) (6.4050,1.38396) (6.5100,1.45151) (6.6150,1.52171) (6.7200,1.59455) (6.8250,1.67003)
(6.9300,1.74816) (7.0350,1.82894) (7.1400,1.91236) (7.2450,1.99843) (7.3500,2.08715) (7.4550,2.17853)
(7.5600,2.27255) (7.6650,2.36922) (7.7700,2.46855) (7.8750,2.57053) (7.9800,2.67517) (8.0850,2.78246)
(8.1900,2.89241) (8.2950,3.00502) (8.4000,3.12028)};
\node[anchor=west,text=mid] at (8.5,3.1203) {$s=0.51925$};
\draw[ink,line width=1.23pt] plot[smooth] coordinates {
(0.0000,1.67971) (0.1050,1.58744) (0.2100,1.49776) (0.3150,1.41070) (0.4200,1.32623) (0.5250,1.24436)
(0.6300,1.16510) (0.7350,1.08844) (0.8400,1.01438) (0.9450,0.94293) (1.0500,0.87408) (1.1550,0.80784)
(1.2600,0.74420) (1.3650,0.68317) (1.4700,0.62474) (1.5750,0.56892) (1.6800,0.51571) (1.7850,0.46511)
(1.8900,0.41712) (1.9950,0.37173) (2.1000,0.32896) (2.2050,0.28880) (2.3100,0.25124) (2.4150,0.21630)
(2.5200,0.18398) (2.6250,0.15426) (2.7300,0.12716) (2.8350,0.10267) (2.9400,0.08080) (3.0450,0.06154)
(3.1500,0.04490) (3.2550,0.03087) (3.3600,0.01947) (3.4650,0.01068) (3.5700,0.00451) (3.6750,0.00096)
(3.7800,0.00003) (3.8850,0.00172) (3.9900,0.00603) (4.0950,0.01297) (4.2000,0.02252) (4.3050,0.03471)
(4.4100,0.04951) (4.5150,0.06694) (4.6200,0.08700) (4.7250,0.10969) (4.8300,0.13500) (4.9350,0.16294)
(5.0400,0.19351) (5.1450,0.22671) (5.2500,0.26254) (5.3550,0.30101) (5.4600,0.34210) (5.5650,0.38583)
(5.6700,0.43220) (5.7750,0.48120) (5.8800,0.53283) (5.9850,0.58710) (6.0900,0.64401) (6.1950,0.70356)
(6.3000,0.76575) (6.4050,0.83058) (6.5100,0.89805) (6.6150,0.96816) (6.7200,1.04091) (6.8250,1.11631)
(6.9300,1.19436) (7.0350,1.27505) (7.1400,1.35839) (7.2450,1.44437) (7.3500,1.53301) (7.4550,1.62429)
(7.5600,1.71823) (7.6650,1.81481) (7.7700,1.91405) (7.8750,2.01595) (7.9800,2.12050) (8.0850,2.22770)
(8.1900,2.33756) (8.2950,2.45008) (8.4000,2.56526)};
\node[anchor=west,text=ink] at (8.5,2.5653) {$s=s_*$};
\draw[teal,dashed,line width=.95pt] plot[smooth] coordinates {
(0.0000,1.14875) (0.1050,1.05641) (0.2100,0.96666) (0.3150,0.87952) (0.4200,0.79498) (0.5250,0.71304)
(0.6300,0.63371) (0.7350,0.55697) (0.8400,0.48285) (0.9450,0.41132) (1.0500,0.34240) (1.1550,0.27608)
(1.2600,0.21237) (1.3650,0.15126) (1.4700,0.09276) (1.5750,0.03687) (1.6800,-0.01641) (1.7850,-0.06709)
(1.8900,-0.11516) (1.9950,-0.16062) (2.1000,-0.20346) (2.2050,-0.24370) (2.3100,-0.28133) (2.4150,-0.31635)
(2.5200,-0.34875) (2.6250,-0.37854) (2.7300,-0.40572) (2.8350,-0.43028) (2.9400,-0.45223) (3.0450,-0.47157)
(3.1500,-0.48829) (3.2550,-0.50239) (3.3600,-0.51387) (3.4650,-0.52274) (3.5700,-0.52899) (3.6750,-0.53261)
(3.7800,-0.53362) (3.8850,-0.53201) (3.9900,-0.52777) (4.0950,-0.52092) (4.2000,-0.51144) (4.3050,-0.49934)
(4.4100,-0.48461) (4.5150,-0.46725) (4.6200,-0.44728) (4.7250,-0.42467) (4.8300,-0.39944) (4.9350,-0.37158)
(5.0400,-0.34108) (5.1450,-0.30796) (5.2500,-0.27221) (5.3550,-0.23383) (5.4600,-0.19281) (5.5650,-0.14916)
(5.6700,-0.10288) (5.7750,-0.05396) (5.8800,-0.00241) (5.9850,0.05178) (6.0900,0.10861) (6.1950,0.16808)
(6.3000,0.23018) (6.4050,0.29493) (6.5100,0.36231) (6.6150,0.43234) (6.7200,0.50502) (6.8250,0.58033)
(6.9300,0.65829) (7.0350,0.73890) (7.1400,0.82216) (7.2450,0.90806) (7.3500,0.99661) (7.4550,1.08781)
(7.5600,1.18166) (7.6650,1.27816) (7.7700,1.37732) (7.8750,1.47913) (7.9800,1.58359) (8.0850,1.69071)
(8.1900,1.80049) (8.2950,1.91293) (8.4000,2.02802)};
\node[anchor=west,text=teal] at (8.5,2.0280) {$s=0.51937$};
\fill[ink] (3.76477,0) circle[radius=2.2pt];
\draw[mid,line width=.4pt,-{Stealth}] (5,1.5) node[above right=-2pt] {$v_*$} -- (3.82,.07);
\end{tikzpicture}
\caption{For $s=0.51925$ the necessary inequality $G_s(v)\le0$ has no solution with $v\ge0$. At $s=s_*$ it holds only at the double root. Increasing $s$ to $0.51937$ gives an interval of solutions.\FigCredit}\label{touch}
\end{figure}
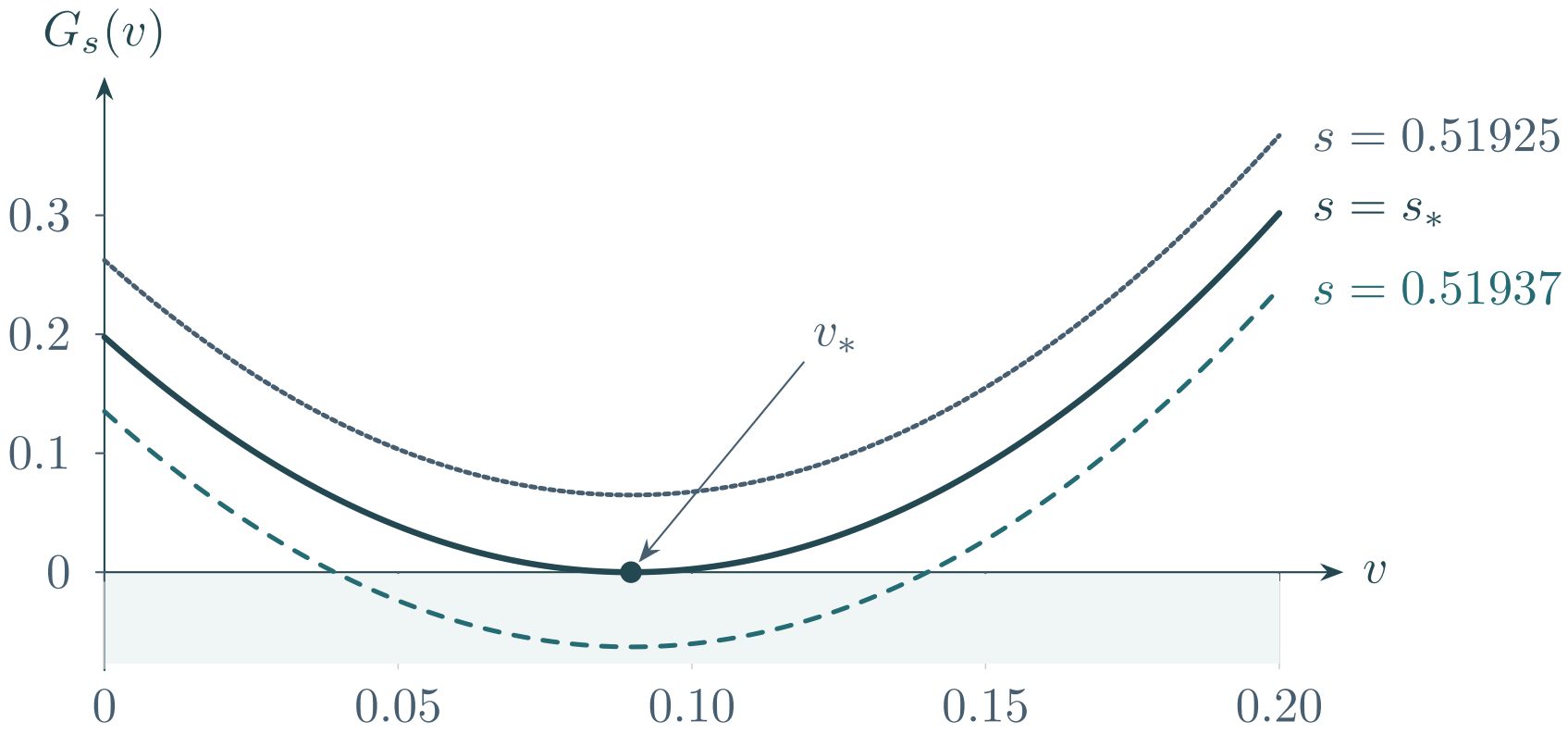

\medskip\noindent\emph{Algebraic degree.}
The double root makes $s_*$ a zero of $\Psi(s)=-\operatorname{disc}_v(G_s)/(12288s^4)$. Expanding gives an integer polynomial of degree $16$ with leading coefficient $25$. Reduce it modulo $31$ and divide by the leading coefficient. The resulting monic polynomial $F$ has coefficients in descending order
\[
 (1,14,0,14,12,19,15,3,12,18,2,12,18,29,15,1,8).
\]
For a short check of irreducibility, take successive powers modulo $F$. Starting with $r_0=s$ and taking $r_{i+1}$ to be the remainder of $r_i^{31}$ modulo $F$ gives $r_{16}=s$ and $\gcd(r_8-s,F)=1$. Recall that an irreducible polynomial over $\mathbb F_{31}$ divides $s^{31^m}-s$ precisely when its degree divides $m$. Every irreducible factor of $F$ therefore has degree dividing $16$ and none has degree dividing $8$. Thus $F$ is irreducible and so is $\Psi$ over the rationals.

\medskip\noindent\emph{Attainment.}
Set $s=s_*$, $v=v_*$ and put
\[
 d=(b+v)/2,\quad x=\frac{R_*(s)-v^2}{4s^2},\quad
 U=(b-v)/2-x,\quad Y=s(b-x)-c .
\]
As $0.519<s<0.52$ and $0<v<0.11$ we have $8<R_*(s)<8.3$, $0<x<7.8$ and $(b-v)/2>8$. Hence all four entries are positive. Direct expansion gives
\[
 A=\begin{pmatrix}
 s&1&0&0&0\\ x&0&1&0&0\\0&U&0&1&0\\0&0&0&0&1\\0&0&Y&d&0
 \end{pmatrix},
 \qquad
 \det(tI-A)=p_s(t)-\frac{G_s(v)}{16s^3}=p_s(t).
\]
The largest modulus is $3+s_*$. Take a nonnegative eigenvector $q$ for this eigenvalue normalized by $\mathbf1^{\mathsf T}q=1$. For $\delta\ge0$ the matrix $A+\delta q\one^{\mathsf T}$ is nonnegative. In a basis starting with $q$, adding $\delta q\mathbf1^{\mathsf T}$ changes only the first row and increases the first diagonal entry by $\delta$. Hence only the root $3+s_*$ increases, giving all larger values.
\end{proof}
\needspace{11\baselineskip}

\section{What can come after the second eigenvalue?}\label{ordered}
Consider again $(3+s,3,-2,-2,-2)$ at $s=s_*$ in Corollary~\ref{meehan}. Dividing by $3+s_*$ gives a list starting with $1$ and $3/(3+s_*)$, followed by three copies of $-2/(3+s_*)$. If we keep just the first two numbers, which values can we put in the third position? To answer we have to complete the list without changing the order of the moduli. Section~\ref{conditional} explains why we may use stochastic matrices after this normalization.

A \emph{stochastic matrix} is a nonnegative matrix with each row sum equal to one. Thus a stochastic matrix $A$ satisfies $A\one=\one$, where $\one$ is the column of ones. If $Av=zv$ with $v\ne0$, take $i$ with $|v_i|$ largest. Then
\[
 |z|\,|v_i|=\left|\sum_j a_{ij}v_j\right|\le\sum_j a_{ij}|v_i|=|v_i|,
\]
so $|z|\le1$.

Karpelevi\v{c} \cite{Karp} determined which points of the closed unit disk occur as eigenvalues in order $n$. Write $\Theta_n$ for this region. Kirkland, Laffey and \v{S}migoc \cite[Corollary~5.2]{KLS} showed that every point of $\Theta_n$ can even occur as an eigenvalue of largest modulus after we remove one copy of $1$.

The distinction between two ways of counting first arises at the next position. A nonreal second eigenvalue supplies its conjugate as a possible third eigenvalue. If we want to know what can accompany the pair, we have to count the pair once. We count each real eigenvalue separately.

\subsection{Ordering the factors}
Each real eigenvalue gives one linear factor. A nonreal pair gives one real quadratic factor since $(t-z)(t-\bar z)=t^2-2(\Re z)t+|z|^2$.
For a stochastic matrix $A$ of order $n\ge2$ write
\[
 f_z(t)=
 \begin{cases}
 t-z & z\in\R,\\
 (t-z)(t-\bar z)& z\notin\R,
 \end{cases}
 \qquad
 \det(tI-A)=(t-1)\prod_{j=2}^m f_{z_j}(t),
 \qquad 1\ge |z_2|\ge\cdots\ge |z_m|.
\]
Here $m$ counts the real linear and irreducible quadratic factors with repetitions, so $m$ can be smaller than $n$. We reserve one copy of $t-1$ for the first position and count factors
with multiplicity. For a quadratic we can choose either root, and we
can order ties freely. Denote by $\Theta_{n,k}$ the set of possible
values of $z_k$ as the matrix and the ordering vary, with $m\ge k$.
Write $C_j$ for the cyclic shift $(v_1,\ldots,v_j)\mapsto(v_2,\ldots,v_j,v_1)$. For each $\xi$ satisfying $\xi^j=1$ the vector with entries $1,\xi,\ldots,\xi^{j-1}$ is an eigenvector with eigenvalue $\xi$.
For $\omega=e^{2\pi i/5}$, the matrix $C_5$ gives
\[ \begin{array}{ll}\text{roots}&1,\ \omega,\ \bar\omega,\ \omega^2,\ \bar\omega^2,\\ \text{real factors}&t-1,\ f_\omega,\ f_{\omega^2}.\end{array} \]
Here all moduli are one. We could equally well put $f_\omega$ last.

Since all moduli are at most one, an extra root $1$ can always precede the factor we are interested in.
We use the description of $\Theta_n$ in \cite{Karp,VG} and the result of \cite{KLS} on the second eigenvalue.
Take a stochastic matrix of order $n-k+2$ with the desired value in second position. Adjoin $k-2$ absorbing states, each of which stays where it is with probability one. This gives the block diagonal matrix $A\oplus I_{k-2}$ when $A$ is the original matrix. Placing the extra copies of $t-1$ before the chosen factor gives
\[
 \Theta_{n,2}=\Theta_n,\qquad
 \Theta_{n-k+2}\subseteq\Theta_{n,k}\subseteq\Theta_n
 \qquad(2\le k\le n).
\]
More generally, for $0\le a\le1$ we can append $a$ to the list of eigenvalues of a stochastic matrix $A$. Take
\[
  \begin{pmatrix}A&0\\ (1-a)e_1^{\mathsf T}&a\end{pmatrix},
  \qquad e_1=(1,0,\ldots,0)^{\mathsf T}.
\]
The row sums are still one, and the characteristic polynomial is now $(t-a)\det(tI-A)$.

Now count the roots one by one. Write $\lambda_1=1$ and $1\ge|\lambda_2|\ge\cdots\ge|\lambda_n|$, ordering ties independently of the factors. The distinction between $z_3$ and $\lambda_3$ first appears for a conjugate pair. In fact for $n\ge3$ every point of $\Theta_n$ can occur as $\lambda_3$.
A nonreal second root can exchange places with its conjugate. For $x\in[-1,1]$ use
\[
 B_x=\tfrac12\begin{pmatrix}1+x&1-x\\1-x&1+x\end{pmatrix}.
\]
Its eigenvalues are $1,x$, with eigenvectors $(1,1)^{\mathsf T}$ and $(1,-1)^{\mathsf T}$. Append $1$ and then zeros if needed.
We therefore compare the third factor with the fourth individual root.

\needspace{10\baselineskip}
\begin{theorem}[Ties in every order]\label{tie}
Let $n\ge4$. A complex number $z$ occurs in the third factor of a stochastic matrix of order $n$ if and only if $z$ occurs as the fourth individual eigenvalue of a stochastic matrix of that order. For each such $z$ we can use one matrix for both positions, choosing the two orderings separately.

For every $z\in\Theta_{n,3}$ we can choose a matrix and an ordering for which $z_3=z$ and $|z_2|=|z|$.
If $z$ lies on the boundary $\partial\Theta_{n,3}$ and outside $\Theta_{n-1}$, every realization with $z_3=z$ has this tie.
\end{theorem}

For a given matrix the two positions need not give the same set. We illustrate this by adding states to a matrix of order three. Put
\[
        B=(I+5C_3)/6,\qquad z=-\tfrac14+\tfrac{5\sqrt3}{12}i .
\]
Since $C_3$ has eigenvalues $1,(-1\pm i\sqrt3)/2$, the eigenvalues of $B$ are $1,z,\bar z$. Here $|z|^2=7/12$.
For $B\oplus I_2$ one possible ordering is
\[ \begin{array}{ll}\text{roots}&1,\ 1,\ 1,\ z,\ \bar z,\\ \text{real factors}&t-1,\ t-1,\ t-1,\ f_z .\end{array}\]
Thus $\lambda_4$ can equal $z$, while $z_3$ can only equal $1$.

To see why a boundary point may have a realization without a tie, take $B\oplus[1]$.
The factors are $t-1,t-1,f_z$. Hence $z_3=z$ and $|z_2|=1>|z|$. Yet $z\in\partial\Theta_{4,3}\cap\Theta_3$. Indeed, if $-1/4+ib$ occurred third with $b>\Im z$, the second factor would have a real root $\tau$ with $|\tau|\ge|-1/4+ib|>1/2$. As the trace $S=1/2+\tau$ is nonnegative, $\tau>1/2$, so $\tau>S/4$. Case 2 of Section~\ref{four} now gives $3b^2\le25/16=3(\Im z)^2$, a contradiction. Thus points arbitrarily close above $z$ are missing from $\Theta_{4,3}$. Appending $|z|$ to $B$ gives a realization with a tie.

\subsection{Fixing the second factor}\label{conditional}
We now retain the second factor. A nonreal $z$ in the third factor of a quartic uses two roots, so the second factor has to give a real root $w$.
For $w\in[-1,1]$ the question is whether
\[
  (1,w,z,\bar z)\ \text{is realizable and}\ 1\ge |w|\ge |z|.
\]
We can use Section~\ref{four} to decide the first condition.
For the geometry of these lists, Egleston, Lenker and Narayan \cite[\S1.2]{ELN} asked for the possible triples $(w,\Re z,\Im z)$. Benvenuti \cite{Ben} fixed $w$ and determined the possible $z$. Johnson and Paparella \cite[\S8]{JP} gave explicit realizations in parts of this region. In \cite{Quad} we fixed $z$ and varied $w$.

In any order, for $z_2=w$ and $z_3=z$ we need a nonnegative matrix of order $n$ with characteristic polynomial
\[
 (t-1)f_w(t)f_z(t)g(t),\qquad 1\ge|w|\ge|z|\ge\rho(g),
\]
where $g$ is monic of degree $n-1-\deg f_w-\deg f_z$ with real coefficients and $\rho(g)$ is the largest modulus of its roots, with $\rho(1)=0$.

We show that this condition suffices for a stochastic realization. Suppose first that a matrix $B$ realizing the list has a positive right eigenvector $v$ for the root $1$. Write $D$ for the diagonal matrix with $D_{ii}=v_i$. We have

\[
 (D^{-1}BD)\one=D^{-1}Bv=\one .
\]
This is a similarity, and it multiplies the entry in position $(i,j)$ by $v_j/v_i>0$. Thus both the spectrum and nonnegativity are preserved. If a positive eigenvector is unavailable, add $\epsilon>0$ to every entry of the original realization and divide by its new Perron root. The Perron--Frobenius theorem gives a positive eigenvector for this positive matrix. Apply the same diagonal change. As $\epsilon\downarrow0$, the Perron root used for division tends to one by continuity of the roots of a polynomial in its coefficients. The stochastic matrices have entries in $[0,1]$, so a subsequence converges. Its limit is stochastic and has the required characteristic polynomial by continuity of the determinant.

Fixing $g$ as well fixes the entire spectrum. We have then recovered the nonnegative inverse eigenvalue problem with Perron root one.
A related question was studied for monotone stochastic matrices of order three by Vagenende, Verbeken and Guerry \cite[Theorem~4.4]{VVG}, who determined which two nontrivial eigenvalues can occur together. In that class the probability of moving to a state at least $j$ is nondecreasing in the starting state, for every $j$.

Suppose $z$ is nonreal. By conjugation take $\Im z>0$ and let $r=|z|$. In order four write $T(z)$ for the set of real $w\in[-1,1]$ completing $(1,z,\bar z,w)$, as in Appendix~\ref{geometry}. The additional condition on $w\in T(z)$ is $|w|\ge r$. In order five two places remain after $1,z,\bar z$. A nonreal $w$ uses both. A real $w$ leaves room for one more real eigenvalue of modulus at most $r$.

When we are free to choose $w$, Theorem~\ref{tie} allows us to impose $|w|=r$. To decide whether $z\in\Theta_{n,3}$ we can now apply Theorem~\ref{main}. We need just one realizable list among
\[
\begin{array}{c@{\qquad}l@{\qquad}l}
 n=4 & (1,\ \pm r,\ z,\ \bar z) &\\
 n=5 & (1,\ \pm r,\ u,\ z,\ \bar z) & u\in[-r,r]\\
     & (1,\ w,\ \bar w,\ z,\ \bar z) & |w|=r,\quad \Im w>0 .
\end{array}
\]
In order four there are just two tests. In order five only one real parameter remains, $u$ or $\Re w$, since $\Im w=\sqrt{r^2-(\Re w)^2}$ for the last list.
In the last family the trace $1+2\Re w+2\Re z$ determines the test. Negative trace rules out the list, zero trace calls for Test~\ref{test:zero} and positive trace permits Corollary~\ref{shortcut}.

\subsection{A local change of the eigenvalue}
Fix a nonreal eigenvalue $\zeta$ and suppose another eigenvalue besides the reserved $1$ has strictly larger modulus. In the least order realizing $\zeta$ we shall see that this strict inequality lets us move $\zeta$ in every direction.

We first work in the smallest order in which the nonreal pair can occur. The example with $B\oplus[1]$ shows the importance of this restriction. We use the invariant polygon of an eigenvector \cite{DD,VG}.

Suppose $Av=\zeta v$ for a stochastic matrix $A$. Plot $v_1,\ldots,v_n$ in the complex plane. Multiplication by $\zeta$ sends each point $v_i$ to $\zeta v_i=\sum_j a_{ij}v_j$, an average with nonnegative weights of sum one. The set of all such averages is the convex hull $Q$ of the points. Thus $\zeta Q\subseteq Q$.

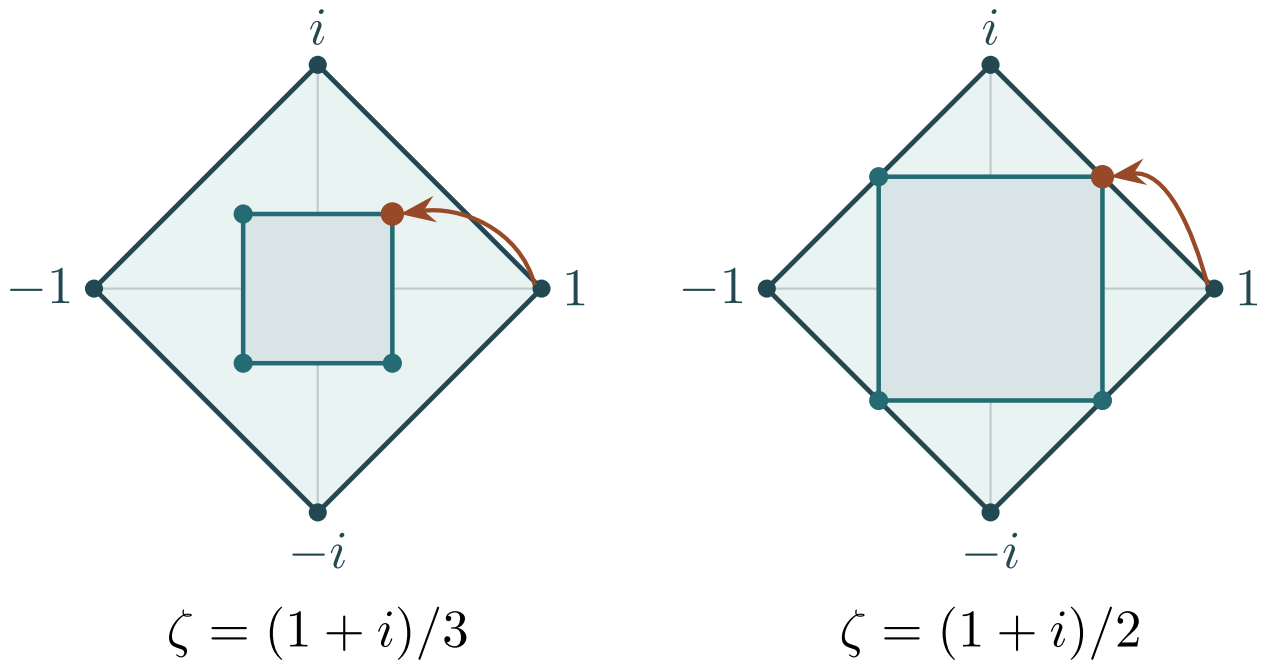
\begin{figure}[htbp]\centering
\begin{tikzpicture}[font=\small,x=1.48cm,y=1.48cm]
\foreach \offset/\c/\lab in {0/0.333333/{(1+i)/3},4.45/0.5/{(1+i)/2}}{
\begin{scope}[xshift=\offset cm]
\filldraw[fill=pale,draw=ink,line width=.9pt] (1,0)--(0,1)--(-1,0)--(0,-1)--cycle;
\draw[ink!29,thin] (-1,0)--(1,0) (0,-1)--(0,1);
\filldraw[fill=teal!18,draw=teal,line width=.85pt] (\c,\c)--(-\c,\c)--(-\c,-\c)--(\c,-\c)--cycle;
\foreach \x/\y/\s/\pos in {1/0/1/right,0/1/i/above,-1/0/-1/left,0/-1/-i/below}{
\fill[ink] (\x,\y) circle(1.7pt) node[\pos] {$\s$};}
\foreach \x/\y in {1/1,-1/1,1/-1,-1/-1}{\fill[teal] (\x*\c,\y*\c) circle(1.8pt);}
\draw[rust,->,>=Stealth,thick] (.97,.015) to[out=105,in=8] (\c+.035,\c);
\fill[rust] (\c,\c) circle(2.2pt);
\node at (0,-1.54) {$\zeta=\lab$};
\end{scope}}
\end{tikzpicture}
\caption{The rows express vertices of $\zeta Q$ as averages of vertices of $Q$. An interior image (left) permits a choice of weights. An image on an edge (right) can use only its two endpoints.\FigCredit}\label{averages}

\end{figure}

In Figure~\ref{averages}, the image of $1$ is obtained on the left with weights $(5,5,1,1)/12$ and on the right with weights $(1,1,0,0)/2$ in the order $1,i,-1,-i$. The freedom to change the weights on the left is what we need.
The figure illustrates the equation for one row. We now ask what happens when we also require another eigenvalue of larger modulus.

\needspace{7\baselineskip}
\begin{lemma}\label{motion}
Let $A$ be a stochastic matrix with a nonreal eigenvalue $\zeta$. Suppose no smaller stochastic matrix has eigenvalue $\zeta$.
Delete one copy each of $1,\zeta,\bar\zeta$ from the spectrum and call the remaining list $U$. Put $\rho(U)=\max_{u\in U}|u|$, with $\rho(\varnothing)=0$.
If $\rho(U)>|\zeta|$, then for each $\lambda$ sufficiently close to $\zeta$ there is a stochastic matrix of the same order with eigenvalue $\lambda$ and $\rho(U_\lambda)>|\lambda|$, where $U_\lambda$ is obtained by the corresponding deletions.
\end{lemma}

\begin{proof}
Take an eigenvector $v$ for $\zeta$ and form $Q$ as above. The vector is nonconstant since $A\one=\one$ and $\zeta\ne1$. Multiplication by a nonreal number changes the direction of any segment, so $\zeta Q\subseteq Q$ rules out a segment as well. The polygon $Q$ has positive area. We could keep only its vertices, since each image would still be a weighted average of those vertices. The weights would give a stochastic matrix on this smaller set, with the same eigenvalue. Minimality therefore makes the coordinates distinct vertices.
Number them counterclockwise.

\emph{One image lies in the interior.}
Suppose $\zeta v_i$ is interior to $Q$. The freedom to change row $i$ will allow us to enforce its equation last.
Put $i$ first for this step and write
\[
 A=\begin{pmatrix}a&b\\ c&D\end{pmatrix},\qquad
 x(\lambda)=\binom{1}{(\lambda I-D)^{-1}c}.
\]
To see that the inverse exists at $\zeta$, suppose $Dy=\zeta y$ with $y\ne0$. Let $\pi$ be a nonnegative left Perron vector of $D$ with $\pi\one=1$. Then $\zeta\pi y=\pi Dy=\rho(D)\pi y$, so $\pi y=0$. The row deficits $\one-D\one$ are nonnegative. Hence
\[
  D+(\one-D\one)\pi
\]
is stochastic and still maps $y$ to $\zeta y$, contradicting minimality. It follows also that $v_i\ne0$, since otherwise the remaining coordinates give an eigenvector of $D$. Thus $x(\zeta)=v/v_i$, and $(\lambda I-D)x_{\rm rest}=c$ gives all but the first row equation for nearby $\lambda$, where $x_{\rm rest}$ denotes the column below the first entry of $x(\lambda)$.

At $\lambda=\zeta$ the desired first coordinate of the image is $\zeta$, interior to $Q/v_i$. We can express this point with positive weights on every vertex. Indeed, if $q$ is the average of the vertices of $Q/v_i$, the point $(\zeta-\epsilon q)/(1-\epsilon)$ is still inside for small $\epsilon>0$. Give weight $\epsilon$ to $q$ and the remaining weight to a representation of this point. Take a convex combination of this new row with the original first row, putting just enough positive weight on the new row to make all entries positive while retaining the strict gap.

The advantage of positive weights is that we can change them slightly in either direction. We choose three entries of the new row $p$ to satisfy
\[
 p\one=1,\qquad p\Re x(\lambda)=\Re\lambda,\qquad
 p\Im x(\lambda)=\Im\lambda .
\]
Vary just the entries at three noncollinear vertices. At $\zeta$ the determinant of their coefficients is twice the signed area of the triangle they form, hence is nonzero. The solution varies continuously and remains positive. In both changes of row the strict gap persists for small changes, even for multiple roots. Indeed the quotient of the characteristic polynomial by $(t-1)(t-\lambda)(t-\bar\lambda)$ has continuous coefficients, so the largest modulus of its roots varies continuously.

\emph{All images lie on the boundary.}
Multiplication by $\zeta$ is a rotation and a dilation. Thus the images of the vertices occur in cyclic order on $\partial Q$. A line through a side has the whole polygon on one side of it. An average on this line can give positive weight only to vertices on the line. In the original counterclockwise ordering the rows therefore have the form
\[
 p_j(a)=(1-a)e_j^{\mathsf T}+ae_{j+1}^{\mathsf T},
 \qquad 0\le a<1 ,
\]
where $e_j$ is the $j$th coordinate vector and indices are cyclic. We assign a vertex to its outgoing side.

The order of the images controls the signs of the determinants on three rows and three columns. We use that a cyclic permutation of three objects is even.
For distinct sides expand the rows in their two endpoints. A nonzero term selects three distinct endpoints in cyclic order, giving a positive permutation sign. If two rows use the same side, put them first in side order by a cyclic permutation of the three rows. Expanding $p_j(a),p_j(b)$ gives the determinant with $e_j^{\mathsf T},e_{j+1}^{\mathsf T}$ multiplied by $(1-a)b-a(1-b)=b-a\ge0$. The same order argument applies. Three rows on one side give zero.

The link with the gap comes from the three columns $\one,\Re v,\Im v$. Their determinants measure areas, and multiplication by $\zeta$ multiplies areas by $|\zeta|^2$.
Index rows and columns by increasing triples $I,J$ and set
\[
  C_3(A)_{IJ}=\det A[I,J],\qquad W=(\one,\Re v,\Im v),\qquad
  u_I=\det W[I,\{1,2,3\}].
\]
Here $A[I,J]$ uses rows $I$ and columns $J$. We have shown that the matrix $C_3(A)$, called the third compound of $A$, is nonnegative. Each $u_I$ is twice the signed area of a counterclockwise triangle, so $u_I>0$. For $\zeta=a+ib$ the eigenvector equation reads
\[
 AW=W\begin{pmatrix}1&0&0\\0&a&b\\0&-b&a\end{pmatrix}.
\]
Taking determinants on the rows $I$ gives $|\zeta|^2u_I$ on the right. On the left the Cauchy--Binet formula gives $\sum_J C_3(A)_{IJ}u_J$ by expanding in triples of intermediate indices. Consequently $C_3(A)u=|\zeta|^2u$. Conjugating by the diagonal matrix of $u$ gives constant row sum $|\zeta|^2$, so $\rho(C_3(A))=|\zeta|^2$.

The same determinant formula says that taking third compounds preserves products. Triangularize $A$ over $\mathbb C$. For an upper triangular matrix a minor on triples $I,J$ can be nonzero only if $i_k\le j_k$ for $k=1,2,3$. Indeed, if $i_k>j_k$, the first $k$ columns have nonzero entries in at most $k-1$ of the selected rows. Listing the triples in lexicographic order (compare the first entries that differ) therefore gives an upper triangular compound. Its diagonal entries are the products of three diagonal entries at distinct positions. The compound of the change of basis is invertible, since its product with the compound of the inverse is the identity. Thus for $w\in U$ with $|w|=\rho(U)$, the product $1\cdot\zeta w$ is an eigenvalue of $C_3(A)$. Its modulus exceeds $|\zeta|^2$, a contradiction.
\end{proof}

\subsection{From one further root to a tie}
\begin{proof}[Proof of Theorem~\ref{tie}]
Let $z$ be nonreal. We first translate the two orderings into one condition on an unordered list of roots.
Delete one occurrence each of $1,z,\bar z$. If $\lambda_4=z$, at most one of the roots in positions two and three is deleted, so some remaining root has modulus at least $|z|$. If $z_k=z$ for $k\ge3$, a root of the preceding factor remains and gives the same inequality.

Conversely, assume there is such an additional root. We shall first find a tie farther along the same ray, possibly at $z$ itself. We can then shrink all moduli except the reserved one by a common factor.
Among stochastic spectra of order at most $n$ of the form
\[
  \{1,\zeta,\bar\zeta\}\uplus U,\qquad
  \zeta=s z,\quad s\ge1,\qquad \rho(U)\ge|\zeta|,
\]
maximize $|\zeta|$. Here $\uplus$ joins lists keeping repetitions. A maximum exists. For each of the finitely many orders the matrices and their listed roots form a closed bounded set, since entries lie in $[0,1]$, roots lie in the closed unit disk, and the coefficient identities and modulus inequalities are closed conditions.

Choose the least order attaining this maximum \emph{with the additional root}. We distinguish this minimum from the least order for $\zeta$ alone.
If a smaller matrix realizes $\zeta$, all roots left after deleting $1,\zeta,\bar\zeta$ in that matrix have modulus strictly less than $|\zeta|$ by our choice of order. Append $|\zeta|$ to the smaller spectrum. There is room for this one extra state. Otherwise $\zeta$ occurs in its least possible order. A strict inequality $\rho(U)>|\zeta|$ would allow us to increase $s$ by Lemma~\ref{motion}, contradicting maximality. In both cases the largest modulus left after the deletions equals $|\zeta|$.

Append zeros to reach order $n$. With $h=|z|/|\zeta|$, replace the
stochastic matrix $P$ by
\[
                         hP+(1-h)\one\one\T/n .
\]
The second matrix in this convex combination sends every vector to a multiple of $\one$. In a basis starting with $\one$ we obtain

\[
 P\sim\begin{pmatrix}1&*\\0&D\end{pmatrix},\qquad
 \one\one\T/n\sim\begin{pmatrix}1&*\\0&0\end{pmatrix}.
\]
The lower right block becomes $hD$. Thus each eigenvalue after the reserved $1$ is multiplied by $h$, including any further copies of $1$. The tie persists and $h\zeta=z$.
Put the further tied factor second and $f_z$ third. In the individual
ordering we can put a tied root and $\bar z,z$ in positions two to
four, ending with $z$. For real $z\in[-1,1]$ start with $B_z$, append $|z|$ twice and then append zeros as needed. Among the three tied roots $|z|,|z|,z$ we can put $z$ in either required position.

The ordered root lists form a compact set by the same coefficient argument. Projecting onto the fourth coordinate shows that $\Theta_{n,3}$ is compact. In particular it contains its boundary. Suppose $z$ is on that boundary and $z\notin\Theta_{n-1}$. Then $z$ is nonreal since $[-1,1]\subseteq\Theta_{n-1}$. By adjoining zeros any smaller realization could be enlarged to order $n-1$, so $n$ is minimal for $z$ alone. A strict gap $|z_2|>|z|$ would now give the further root condition in a whole neighborhood of $z$ by Lemma~\ref{motion}. The construction above would put that neighborhood in $\Theta_{n,3}$, contradicting the boundary assumption.
\end{proof}

The same proof gives $\Theta_{n,k}\subseteq\Theta_{n,3}$ for $3\le k\le n$ and $n\ge4$.
\subsection{The third region in orders four and five}
Fix a direction in the complex plane. The scaling in the proof of Theorem~\ref{tie} gives every smaller radius once we know one attainable radius. We can therefore bisect the interval $[0,1]$ on this ray.
In order four we use the two lists with $w=\pm|z|$ from Section~\ref{conditional}. In order five delete $1,z,\bar z$ from a spectrum containing the nonreal pair, leaving $u,v$. For the third factor one of $u,v$ has to reach the modulus of $z$. For the last individual root both have to do so.
Thus for the third factor we test $\max(|u|,|v|)\ge|z|$ and for the last individual root we test $\min(|u|,|v|)\ge|z|$.
The first inequality asks for a spectrum with one further root of modulus at least $|z|$. By the proof of Theorem~\ref{tie} it gives $z\in\Theta_{5,3}$, possibly after changing the matrix. Under the second inequality we can put $z$ last in the given spectrum.

\begin{figure}[htbp]
\centering
\resizebox{.99\linewidth}{!}{%
\begingroup
\definecolor{krim}{HTML}{486982}
\definecolor{kbody}{HTML}{D6E4F2}
\definecolor{tbody}{HTML}{B2E2D6}
\definecolor{entry}{HTML}{A84514}
\begin{tikzpicture}[x=3.00cm,y=3.00cm,line cap=round,line join=round,
   tick/.style={font=\small,text=mid,inner sep=2pt},
   entryline/.style={draw=entry,line width=.91pt,dash pattern=on 2.45pt off 1.8pt}]

\begin{scope}[xshift=0cm]
\path[fill=kbody,draw=krim,line width=.67pt]
(1.00000,0.00000)--(0.00000,1.00000)--(-0.01716,0.98314)--(-0.03378,0.96740)--(-0.04993,0.95269)--
(-0.06953,0.93565)--(-0.08481,0.92301)--(-0.10350,0.90837)--(-0.11816,0.89753)--(-0.12542,0.89239)--
(-0.13622,0.88500)--(-0.14693,0.87801)--(-0.15403,0.87356)--(-0.16817,0.86516)--(-0.17873,0.85929)--
(-0.18576,0.85557)--(-0.19982,0.84861)--(-0.21039,0.84381)--(-0.21745,0.84081)--(-0.23164,0.83528)--
(-0.24598,0.83040)--(-0.26050,0.82619)--(-0.26784,0.82434)--(-0.27526,0.82267)--(-0.28276,0.82118)--
(-0.29034,0.81989)--(-0.29801,0.81879)--(-0.30580,0.81789)--(-0.31769,0.81695)--(-0.32579,0.81660)--
(-0.33404,0.81650)--(-0.34672,0.81683)--(-0.35541,0.81739)--(-0.36431,0.81826)--(-0.37810,0.82017)--
(-0.39250,0.82290)--(-0.40762,0.82657)--(-0.41816,0.82961)--(-0.42358,0.83132)--(-0.43477,0.83519)--
(-0.44055,0.83735)--(-0.45253,0.84219)--(-0.45874,0.84490)--(-0.47168,0.85093)--(-0.48539,0.85792)--
(-0.50000,0.86603)--(-0.50011,0.84902)--(-0.50043,0.83285)--(-0.50093,0.81744)--(-0.50160,0.80273)--
(-0.50243,0.78866)--(-0.50340,0.77518)--(-0.50573,0.74978)--(-0.50851,0.72623)--(-0.51005,0.71506)--
(-0.51253,0.69900)--(-0.51429,0.68871)--(-0.51707,0.67386)--(-0.52001,0.65963)--(-0.52311,0.64599)--
(-0.52635,0.63286)--(-0.52972,0.62022)--(-0.53321,0.60801)--(-0.53682,0.59620)--(-0.54055,0.58476)--
(-0.54438,0.57365)--(-0.54831,0.56286)--(-0.55371,0.54890)--(-0.55787,0.53873)--(-0.56356,0.52553)--
(-0.56794,0.51588)--(-0.57391,0.50331)--(-0.57849,0.49408)--(-0.58474,0.48202)--(-0.59113,0.47021)--
(-0.59768,0.45862)--(-0.60951,0.43879)--(-0.61648,0.42767)--(-0.62361,0.41668)--(-0.63089,0.40580)--
(-0.63834,0.39502)--(-0.65373,0.37364)--(-0.66980,0.35240)--(-0.68876,0.32852)--(-0.70869,0.30448)--
(-0.72969,0.28010)--(-0.75184,0.25522)--(-0.77524,0.22964)--(-0.80286,0.20018)--(-0.83238,0.16935)--
(-0.86401,0.13684)--(-0.89801,0.10232)--(-0.93855,0.06152)--(-1.00000,0.00000)--(-0.93855,-0.06152)--
(-0.89801,-0.10232)--(-0.86401,-0.13684)--(-0.83238,-0.16935)--(-0.80286,-0.20018)--(-0.77524,-0.22964)--
(-0.75184,-0.25522)--(-0.72969,-0.28010)--(-0.70869,-0.30448)--(-0.68876,-0.32852)--(-0.66980,-0.35240)--
(-0.65373,-0.37364)--(-0.63834,-0.39502)--(-0.63089,-0.40580)--(-0.62361,-0.41668)--(-0.61648,-0.42767)--
(-0.60951,-0.43879)--(-0.59768,-0.45862)--(-0.59113,-0.47021)--(-0.58474,-0.48202)--(-0.57849,-0.49408)--
(-0.57391,-0.50331)--(-0.56794,-0.51588)--(-0.56356,-0.52553)--(-0.55787,-0.53873)--(-0.55371,-0.54890)--
(-0.54831,-0.56286)--(-0.54438,-0.57365)--(-0.54055,-0.58476)--(-0.53682,-0.59620)--(-0.53321,-0.60801)--
(-0.52972,-0.62022)--(-0.52635,-0.63286)--(-0.52311,-0.64599)--(-0.52001,-0.65963)--(-0.51707,-0.67386)--
(-0.51429,-0.68871)--(-0.51253,-0.69900)--(-0.51005,-0.71506)--(-0.50851,-0.72623)--(-0.50573,-0.74978)--
(-0.50340,-0.77518)--(-0.50243,-0.78866)--(-0.50160,-0.80273)--(-0.50093,-0.81744)--(-0.50043,-0.83285)--
(-0.50011,-0.84902)--(-0.50000,-0.86603)--(-0.48539,-0.85792)--(-0.47168,-0.85093)--(-0.45874,-0.84490)--
(-0.45253,-0.84219)--(-0.44055,-0.83735)--(-0.43477,-0.83519)--(-0.42358,-0.83132)--(-0.41816,-0.82961)--
(-0.40762,-0.82657)--(-0.39250,-0.82290)--(-0.37810,-0.82017)--(-0.36431,-0.81826)--(-0.35541,-0.81739)--
(-0.34672,-0.81683)--(-0.33404,-0.81650)--(-0.32579,-0.81660)--(-0.31769,-0.81695)--(-0.30580,-0.81789)--
(-0.29801,-0.81879)--(-0.29034,-0.81989)--(-0.28276,-0.82118)--(-0.27526,-0.82267)--(-0.26784,-0.82434)--
(-0.26050,-0.82619)--(-0.24598,-0.83040)--(-0.23164,-0.83528)--(-0.21745,-0.84081)--(-0.21039,-0.84381)--
(-0.19982,-0.84861)--(-0.18576,-0.85557)--(-0.17873,-0.85929)--(-0.16817,-0.86516)--(-0.15403,-0.87356)--
(-0.14693,-0.87801)--(-0.13622,-0.88500)--(-0.12542,-0.89239)--(-0.11816,-0.89753)--(-0.10350,-0.90837)--
(-0.08481,-0.92301)--(-0.06953,-0.93565)--(-0.04993,-0.95269)--(-0.03378,-0.96740)--(-0.01716,-0.98314)--
(0.00000,-1.00000)--cycle;
\path[fill=tbody,draw=teal,line width=1.05pt]
(1.00000,0.00000)--(0.91470,0.05194)--(0.82625,0.10511)--(0.82140,0.10814)--(0.78548,0.13144)--
(0.74902,0.15580)--(0.71256,0.18097)--(0.67958,0.20453)--(0.66420,0.21581)--(0.64658,0.22897)--
(0.61638,0.25217)--(0.60090,0.26440)--(0.58602,0.27639)--(0.57169,0.28816)--(0.55559,0.30166)--
(0.54226,0.31307)--(0.52719,0.32624)--(0.51258,0.33927)--(0.49837,0.35222)--(0.48451,0.36511)--
(0.47095,0.37798)--(0.45764,0.39087)--(0.44269,0.40565)--(0.42795,0.42055)--(0.41337,0.43560)--
(0.39889,0.45087)--(0.38266,0.46835)--(0.36642,0.48625)--(0.35191,0.50258)--(0.33728,0.51937)--
(0.32247,0.53668)--(0.30360,0.55916)--(0.28219,0.58503)--(0.26198,0.60978)--(0.24308,0.63324)--
(0.22562,0.65524)--(0.20744,0.67849)--(0.19086,0.70007)--(0.17358,0.72300)--(0.16075,0.74035)--
(0.14747,0.75864)--(0.13369,0.77802)--(0.12227,0.79441)--(0.11047,0.81172)--(0.09825,0.83008)--
(0.08555,0.84964)--(0.07570,0.86523)--(0.06552,0.88172)--(0.05500,0.89923)--(0.04409,0.91791)--
(0.03658,0.93110)--(0.02493,0.95218)--(0.01688,0.96719)--(0.00858,0.98309)--(0.00000,1.00000)--
(-0.02090,0.95797)--(-0.04378,0.91139)--(-0.06454,0.86852)--(-0.08346,0.82888)--(-0.10077,0.79208)--
(-0.11664,0.75780)--(-0.13585,0.71553)--(-0.15515,0.67202)--(-0.15734,0.66819)--(-0.50000,0.86603)--
(-0.50000,0.50000)--(-0.50007,0.49142)--(-0.50045,0.47908)--(-0.50087,0.47117)--(-0.50172,0.45974)--
(-0.50282,0.44879)--(-0.50417,0.43826)--(-0.50573,0.42813)--(-0.50750,0.41835)--(-0.50947,0.40889)--
(-0.51163,0.39973)--(-0.51397,0.39083)--(-0.51735,0.37934)--(-0.52009,0.37097)--(-0.52399,0.36013)--
(-0.52710,0.35219)--(-0.53149,0.34186)--(-0.53496,0.33428)--(-0.53983,0.32436)--(-0.54367,0.31706)--
(-0.54903,0.30747)--(-0.55324,0.30038)--(-0.55910,0.29105)--(-0.56526,0.28183)--(-0.57173,0.27270)--
(-0.57852,0.26365)--(-0.58565,0.25465)--(-0.59313,0.24568)--(-0.59898,0.23897)--(-0.60337,0.23464)--
(-0.61049,0.22825)--(-0.61803,0.22189)--(-0.62594,0.21553)--(-0.63422,0.20913)--(-0.64580,0.20053)--
(-0.65490,0.19399)--(-0.66761,0.18514)--(-0.68447,0.17383)--(-0.69880,0.16454)--(-0.71391,0.15501)--
(-0.72989,0.14518)--(-0.74680,0.13504)--(-0.76471,0.12454)--(-0.78374,0.11364)--(-0.80396,0.10228)--
(-0.82552,0.09041)--(-0.84853,0.07797)--(-0.89276,0.05460)--(-0.94287,0.02881)--(-1.00000,0.00000)--
(-0.94287,-0.02881)--(-0.89276,-0.05460)--(-0.84853,-0.07797)--(-0.82552,-0.09041)--(-0.80396,-0.10228)--
(-0.78374,-0.11364)--(-0.76471,-0.12454)--(-0.74680,-0.13504)--(-0.72989,-0.14518)--(-0.71391,-0.15501)--
(-0.69880,-0.16454)--(-0.68447,-0.17383)--(-0.66761,-0.18514)--(-0.65490,-0.19399)--(-0.64580,-0.20053)--
(-0.63422,-0.20913)--(-0.62594,-0.21553)--(-0.61803,-0.22189)--(-0.61049,-0.22825)--(-0.60337,-0.23464)--
(-0.59898,-0.23897)--(-0.59313,-0.24568)--(-0.58565,-0.25465)--(-0.57852,-0.26365)--(-0.57173,-0.27270)--
(-0.56526,-0.28183)--(-0.55910,-0.29105)--(-0.55324,-0.30038)--(-0.54903,-0.30747)--(-0.54367,-0.31706)--
(-0.53983,-0.32436)--(-0.53496,-0.33428)--(-0.53149,-0.34186)--(-0.52710,-0.35219)--(-0.52399,-0.36013)--
(-0.52009,-0.37097)--(-0.51735,-0.37934)--(-0.51397,-0.39083)--(-0.51163,-0.39973)--(-0.50947,-0.40889)--
(-0.50750,-0.41835)--(-0.50573,-0.42813)--(-0.50417,-0.43826)--(-0.50282,-0.44879)--(-0.50172,-0.45974)--
(-0.50087,-0.47117)--(-0.50045,-0.47908)--(-0.50007,-0.49142)--(-0.50000,-0.50000)--(-0.50000,-0.86603)--
(-0.15734,-0.66819)--(-0.15515,-0.67202)--(-0.13585,-0.71553)--(-0.11664,-0.75780)--(-0.10077,-0.79208)--
(-0.08346,-0.82888)--(-0.06454,-0.86852)--(-0.04378,-0.91139)--(-0.02090,-0.95797)--(0.00000,-1.00000)--
(0.00858,-0.98309)--(0.01688,-0.96719)--(0.02493,-0.95218)--(0.03658,-0.93110)--(0.04409,-0.91791)--
(0.05500,-0.89923)--(0.06552,-0.88172)--(0.07570,-0.86523)--(0.08555,-0.84964)--(0.09825,-0.83008)--
(0.11047,-0.81172)--(0.12227,-0.79441)--(0.13369,-0.77802)--(0.14747,-0.75864)--(0.16075,-0.74035)--
(0.17358,-0.72300)--(0.19086,-0.70007)--(0.20744,-0.67849)--(0.22562,-0.65524)--(0.24308,-0.63324)--
(0.26198,-0.60978)--(0.28219,-0.58503)--(0.30360,-0.55916)--(0.32247,-0.53668)--(0.33728,-0.51937)--
(0.35191,-0.50258)--(0.36642,-0.48625)--(0.38266,-0.46835)--(0.39889,-0.45087)--(0.41337,-0.43560)--
(0.42795,-0.42055)--(0.44269,-0.40565)--(0.45764,-0.39087)--(0.47095,-0.37798)--(0.48451,-0.36511)--
(0.49837,-0.35222)--(0.51258,-0.33927)--(0.52719,-0.32624)--(0.54226,-0.31307)--(0.55559,-0.30166)--
(0.57169,-0.28816)--(0.58602,-0.27639)--(0.60090,-0.26440)--(0.61638,-0.25217)--(0.64658,-0.22897)--
(0.66420,-0.21581)--(0.67958,-0.20453)--(0.71256,-0.18097)--(0.74902,-0.15580)--(0.78548,-0.13144)--
(0.82140,-0.10814)--(0.82625,-0.10511)--(0.91470,-0.05194)--cycle;
\draw[mid!68,line width=.31pt,dash pattern=on 1.5pt off 1.8pt] (0,0) circle[radius=1];
\draw[mid!65,line width=.28pt] (-1.047,0)--(1.047,0) (0,-1.047)--(0,1.047);
\foreach \x in {-.5,.5} \draw[mid!70,line width=.33pt] (\x,-.018)--(\x,.018) (-.018,\x)--(.018,\x);
\node[tick,anchor=east] at (-1.041,0) {$-1$};
\node[tick,anchor=west] at (1.041,0) {$1$};
\node[tick,anchor=south] at (0,1.019) {$i$};
\node[tick,anchor=north] at (0,-1.016) {$-i$};
\node[font=\scriptsize,text=mid,inner sep=2pt,anchor=north east] at (0,0) {$0$};
\node[anchor=west,text=teal,font=\large,inner sep=0pt] at (-1.115,1.005) {$\boldsymbol{\Theta_{4,3}}$};
\draw[entry,line width=1.2pt] (1,0)--(0,1);
\foreach \a in {0,90,120,180,240,270} \filldraw[draw=white,fill=ink,line width=.54pt] (\a:1) circle[radius=2.1pt];
\end{scope}
\begin{scope}[xshift=8.03cm]
\path[fill=kbody,draw=krim,line width=.67pt]
(1.00000,0.00000)--(0.30902,0.95106)--(0.29886,0.94785)--(0.28397,0.94353)--(0.27426,0.94095)--
(0.26000,0.93754)--(0.25068,0.93555)--(0.23695,0.93300)--(0.22796,0.93159)--(0.21468,0.92988)--
(0.20164,0.92868)--(0.19306,0.92815)--(0.18034,0.92778)--(0.17196,0.92782)--(0.15951,0.92831)--
(0.15129,0.92893)--(0.14311,0.92979)--(0.13497,0.93090)--(0.12284,0.93305)--(0.11478,0.93483)--
(0.10674,0.93689)--(0.09872,0.93924)--(0.08668,0.94337)--(0.07865,0.94654)--(0.07060,0.95008)--
(0.06253,0.95401)--(0.05442,0.95835)--(0.04626,0.96316)--(0.03805,0.96846)--(0.02977,0.97430)--
(0.02140,0.98075)--(0.01293,0.98787)--(0.00434,0.99575)--(0.00000,1.00000)--(-0.01716,0.98314)--
(-0.03378,0.96740)--(-0.04993,0.95269)--(-0.06953,0.93565)--(-0.08481,0.92301)--(-0.10350,0.90837)--
(-0.11816,0.89753)--(-0.12542,0.89239)--(-0.13622,0.88500)--(-0.14693,0.87801)--(-0.15403,0.87356)--
(-0.16817,0.86516)--(-0.17873,0.85929)--(-0.18576,0.85557)--(-0.19982,0.84861)--(-0.21039,0.84381)--
(-0.21745,0.84081)--(-0.23164,0.83528)--(-0.24598,0.83040)--(-0.26050,0.82619)--(-0.26784,0.82434)--
(-0.27526,0.82267)--(-0.28276,0.82118)--(-0.29034,0.81989)--(-0.29801,0.81879)--(-0.30580,0.81789)--
(-0.31769,0.81695)--(-0.32579,0.81660)--(-0.33404,0.81650)--(-0.34672,0.81683)--(-0.35541,0.81739)--
(-0.36431,0.81826)--(-0.37810,0.82017)--(-0.39250,0.82290)--(-0.40762,0.82657)--(-0.41816,0.82961)--
(-0.42358,0.83132)--(-0.43477,0.83519)--(-0.44055,0.83735)--(-0.45253,0.84219)--(-0.45874,0.84490)--
(-0.47168,0.85093)--(-0.48539,0.85792)--(-0.50000,0.86603)--(-0.50011,0.85755)--(-0.50042,0.84955)--
(-0.50092,0.84197)--(-0.50158,0.83477)--(-0.50239,0.82791)--(-0.50441,0.81512)--(-0.50689,0.80338)--
(-0.50978,0.79253)--(-0.51301,0.78247)--(-0.51655,0.77308)--(-0.52038,0.76428)--(-0.52239,0.76008)--
(-0.52659,0.75205)--(-0.53102,0.74446)--(-0.53331,0.74081)--(-0.53805,0.73381)--(-0.54552,0.72392)--
(-0.55339,0.71471)--(-0.56165,0.70609)--(-0.57027,0.69798)--(-0.57925,0.69032)--(-0.58857,0.68307)--
(-0.59824,0.67619)--(-0.60824,0.66963)--(-0.61858,0.66335)--(-0.63289,0.65538)--(-0.64402,0.64966)--
(-0.65937,0.64233)--(-0.67129,0.63703)--(-0.68770,0.63016)--(-0.70041,0.62514)--(-0.71789,0.61858)--
(-0.73598,0.61211)--(-0.75466,0.60568)--(-0.80902,0.58779)--(-0.80916,0.56134)--(-0.80973,0.53088)--
(-0.81052,0.50647)--(-0.81161,0.48286)--(-0.81333,0.45548)--(-0.81509,0.43339)--(-0.81718,0.41189)--
(-0.81960,0.39093)--(-0.82236,0.37045)--(-0.82549,0.35040)--(-0.82899,0.33073)--(-0.83288,0.31140)--
(-0.83721,0.29237)--(-0.84198,0.27358)--(-0.84724,0.25499)--(-0.85183,0.24024)--(-0.85807,0.22191)--
(-0.86349,0.20731)--(-0.87087,0.18908)--(-0.87729,0.17450)--(-0.88602,0.15623)--(-0.89363,0.14154)--
(-0.90186,0.12675)--(-0.91076,0.11183)--(-0.92040,0.09674)--(-0.93088,0.08144)--(-0.94229,0.06589)--
(-0.95153,0.05403)--(-0.96487,0.03791)--(-0.97573,0.02555)--(-0.98740,0.01293)--(-1.00000,0.00000)--
(-0.98740,-0.01293)--(-0.97573,-0.02555)--(-0.96487,-0.03791)--(-0.95153,-0.05403)--(-0.94229,-0.06589)--
(-0.93088,-0.08144)--(-0.92040,-0.09674)--(-0.91076,-0.11183)--(-0.90186,-0.12675)--(-0.89363,-0.14154)--
(-0.88602,-0.15623)--(-0.87729,-0.17450)--(-0.87087,-0.18908)--(-0.86349,-0.20731)--(-0.85807,-0.22191)--
(-0.85183,-0.24024)--(-0.84724,-0.25499)--(-0.84198,-0.27358)--(-0.83721,-0.29237)--(-0.83288,-0.31140)--
(-0.82899,-0.33073)--(-0.82549,-0.35040)--(-0.82236,-0.37045)--(-0.81960,-0.39093)--(-0.81718,-0.41189)--
(-0.81509,-0.43339)--(-0.81333,-0.45548)--(-0.81161,-0.48286)--(-0.81052,-0.50647)--(-0.80973,-0.53088)--
(-0.80916,-0.56134)--(-0.80902,-0.58779)--(-0.75466,-0.60568)--(-0.73598,-0.61211)--(-0.71789,-0.61858)--
(-0.70041,-0.62514)--(-0.68770,-0.63016)--(-0.67129,-0.63703)--(-0.65937,-0.64233)--(-0.64402,-0.64966)--
(-0.63289,-0.65538)--(-0.61858,-0.66335)--(-0.60824,-0.66963)--(-0.59824,-0.67619)--(-0.58857,-0.68307)--
(-0.57925,-0.69032)--(-0.57027,-0.69798)--(-0.56165,-0.70609)--(-0.55339,-0.71471)--(-0.54552,-0.72392)--
(-0.53805,-0.73381)--(-0.53331,-0.74081)--(-0.53102,-0.74446)--(-0.52659,-0.75205)--(-0.52239,-0.76008)--
(-0.52038,-0.76428)--(-0.51655,-0.77308)--(-0.51301,-0.78247)--(-0.50978,-0.79253)--(-0.50689,-0.80338)--
(-0.50441,-0.81512)--(-0.50239,-0.82791)--(-0.50158,-0.83477)--(-0.50092,-0.84197)--(-0.50042,-0.84955)--
(-0.50011,-0.85755)--(-0.50000,-0.86603)--(-0.48539,-0.85792)--(-0.47168,-0.85093)--(-0.45874,-0.84490)--
(-0.45253,-0.84219)--(-0.44055,-0.83735)--(-0.43477,-0.83519)--(-0.42358,-0.83132)--(-0.41816,-0.82961)--
(-0.40762,-0.82657)--(-0.39250,-0.82290)--(-0.37810,-0.82017)--(-0.36431,-0.81826)--(-0.35541,-0.81739)--
(-0.34672,-0.81683)--(-0.33404,-0.81650)--(-0.32579,-0.81660)--(-0.31769,-0.81695)--(-0.30580,-0.81789)--
(-0.29801,-0.81879)--(-0.29034,-0.81989)--(-0.28276,-0.82118)--(-0.27526,-0.82267)--(-0.26784,-0.82434)--
(-0.26050,-0.82619)--(-0.24598,-0.83040)--(-0.23164,-0.83528)--(-0.21745,-0.84081)--(-0.21039,-0.84381)--
(-0.19982,-0.84861)--(-0.18576,-0.85557)--(-0.17873,-0.85929)--(-0.16817,-0.86516)--(-0.15403,-0.87356)--
(-0.14693,-0.87801)--(-0.13622,-0.88500)--(-0.12542,-0.89239)--(-0.11816,-0.89753)--(-0.10350,-0.90837)--
(-0.08481,-0.92301)--(-0.06953,-0.93565)--(-0.04993,-0.95269)--(-0.03378,-0.96740)--(-0.01716,-0.98314)--
(0.00000,-1.00000)--(0.00434,-0.99575)--(0.01293,-0.98787)--(0.02140,-0.98075)--(0.02977,-0.97430)--
(0.03805,-0.96846)--(0.04626,-0.96316)--(0.05442,-0.95835)--(0.06253,-0.95401)--(0.07060,-0.95008)--
(0.07865,-0.94654)--(0.08668,-0.94337)--(0.09872,-0.93924)--(0.10674,-0.93689)--(0.11478,-0.93483)--
(0.12284,-0.93305)--(0.13497,-0.93090)--(0.14311,-0.92979)--(0.15129,-0.92893)--(0.15951,-0.92831)--
(0.17196,-0.92782)--(0.18034,-0.92778)--(0.19306,-0.92815)--(0.20164,-0.92868)--(0.21468,-0.92988)--
(0.22796,-0.93159)--(0.23695,-0.93300)--(0.25068,-0.93555)--(0.26000,-0.93754)--(0.27426,-0.94095)--
(0.28397,-0.94353)--(0.29886,-0.94785)--(0.30902,-0.95106)--cycle;
\path[draw=teal,line width=1.15pt]
(1.00000,0.00000)--(0.97057,0.02965)--(0.93938,0.06157)--(0.90693,0.09532)--(0.87683,0.12713)--
(0.84868,0.15729)--(0.81647,0.19225)--(0.72013,0.29829)--(0.68894,0.33230)--(0.67242,0.35004)--
(0.65601,0.36739)--(0.63965,0.38434)--(0.62559,0.39855)--(0.60675,0.41700)--(0.59007,0.43265)--
(0.57312,0.44777)--(0.56329,0.45614)--(0.55582,0.46227)--(0.54062,0.47411)--(0.52764,0.48349)--
(0.51430,0.49233)--(0.50885,0.49570)--(0.49782,0.50218)--(0.44965,0.55035)--(0.44757,0.55270)--
(0.43721,0.57496)--(0.42829,0.59493)--(0.41779,0.61940)--(0.40870,0.64152)--(0.39948,0.66484)--
(0.39010,0.68950)--(0.37886,0.72009)--(0.36893,0.74811)--(0.36043,0.77295)--(0.35174,0.79938)--
(0.34284,0.82768)--(0.33557,0.85188)--(0.32816,0.87770)--(0.32251,0.89826)--(0.31485,0.92753)--
(0.30902,0.95106)--(0.25551,0.90598)--(0.20811,0.86685)--(0.17010,0.83609)--(0.16591,0.83409)--
(0.00000,1.00000)--(-0.01716,0.98314)--(-0.03378,0.96740)--(-0.04993,0.95269)--(-0.06953,0.93565)--
(-0.08481,0.92301)--(-0.10350,0.90837)--(-0.11816,0.89753)--(-0.12542,0.89239)--(-0.13622,0.88500)--
(-0.14693,0.87801)--(-0.15403,0.87356)--(-0.16817,0.86516)--(-0.17873,0.85929)--(-0.18576,0.85557)--
(-0.19982,0.84861)--(-0.21039,0.84381)--(-0.21745,0.84081)--(-0.23164,0.83528)--(-0.24598,0.83040)--
(-0.26050,0.82619)--(-0.26784,0.82434)--(-0.27526,0.82267)--(-0.28276,0.82118)--(-0.29034,0.81989)--
(-0.29801,0.81879)--(-0.30580,0.81789)--(-0.31769,0.81695)--(-0.32579,0.81660)--(-0.33404,0.81650)--
(-0.34672,0.81683)--(-0.35541,0.81739)--(-0.36431,0.81826)--(-0.37810,0.82017)--(-0.39250,0.82290)--
(-0.40762,0.82657)--(-0.41816,0.82961)--(-0.42358,0.83132)--(-0.43477,0.83519)--(-0.44055,0.83735)--
(-0.45253,0.84219)--(-0.45874,0.84490)--(-0.47168,0.85093)--(-0.48539,0.85792)--(-0.50000,0.86603)--
(-0.50011,0.84902)--(-0.50066,0.82506)--(-0.50160,0.80273)--(-0.50290,0.78185)--(-0.50451,0.76223)--
(-0.50639,0.74373)--(-0.50851,0.72623)--(-0.51085,0.70962)--(-0.51340,0.69382)--(-0.51707,0.67386)--
(-0.52103,0.65502)--(-0.52525,0.63718)--(-0.52972,0.62022)--(-0.53561,0.60010)--(-0.53929,0.58853)--
(-0.54309,0.57732)--(-0.54489,0.57420)--(-0.62461,0.57739)--(-0.69842,0.58087)--(-0.75427,0.58402)--
(-0.78477,0.58601)--(-0.80902,0.58779)--(-0.79125,0.54381)--(-0.77571,0.50375)--(-0.76206,0.46699)--
(-0.74813,0.42759)--(-0.74101,0.40653)--(-0.73443,0.38640)--(-0.72835,0.36712)--(-0.72137,0.34408)--
(-0.71625,0.32641)--(-0.71037,0.30520)--(-0.71097,0.30179)--(-0.73451,0.27462)--(-0.75950,0.24677)--
(-0.78608,0.21800)--(-0.81737,0.18495)--(-0.85108,0.15007)--(-0.88754,0.11291)--(-0.93472,0.06536)--
(-1.00000,0.00000)--(-0.93472,-0.06536)--(-0.88754,-0.11291)--(-0.85108,-0.15007)--(-0.81737,-0.18495)--
(-0.78608,-0.21800)--(-0.75950,-0.24677)--(-0.73451,-0.27462)--(-0.71097,-0.30179)--(-0.71037,-0.30520)--
(-0.71625,-0.32641)--(-0.72137,-0.34408)--(-0.72835,-0.36712)--(-0.73443,-0.38640)--(-0.74101,-0.40653)--
(-0.74813,-0.42759)--(-0.76206,-0.46699)--(-0.77571,-0.50375)--(-0.79125,-0.54381)--(-0.80902,-0.58779)--
(-0.78477,-0.58601)--(-0.75427,-0.58402)--(-0.69842,-0.58087)--(-0.62461,-0.57739)--(-0.54489,-0.57420)--
(-0.54309,-0.57732)--(-0.53929,-0.58853)--(-0.53561,-0.60010)--(-0.52972,-0.62022)--(-0.52525,-0.63718)--
(-0.52103,-0.65502)--(-0.51707,-0.67386)--(-0.51340,-0.69382)--(-0.51085,-0.70962)--(-0.50851,-0.72623)--
(-0.50639,-0.74373)--(-0.50451,-0.76223)--(-0.50290,-0.78185)--(-0.50160,-0.80273)--(-0.50066,-0.82506)--
(-0.50011,-0.84902)--(-0.50000,-0.86603)--(-0.48539,-0.85792)--(-0.47168,-0.85093)--(-0.45874,-0.84490)--
(-0.45253,-0.84219)--(-0.44055,-0.83735)--(-0.43477,-0.83519)--(-0.42358,-0.83132)--(-0.41816,-0.82961)--
(-0.40762,-0.82657)--(-0.39250,-0.82290)--(-0.37810,-0.82017)--(-0.36431,-0.81826)--(-0.35541,-0.81739)--
(-0.34672,-0.81683)--(-0.33404,-0.81650)--(-0.32579,-0.81660)--(-0.31769,-0.81695)--(-0.30580,-0.81789)--
(-0.29801,-0.81879)--(-0.29034,-0.81989)--(-0.28276,-0.82118)--(-0.27526,-0.82267)--(-0.26784,-0.82434)--
(-0.26050,-0.82619)--(-0.24598,-0.83040)--(-0.23164,-0.83528)--(-0.21745,-0.84081)--(-0.21039,-0.84381)--
(-0.19982,-0.84861)--(-0.18576,-0.85557)--(-0.17873,-0.85929)--(-0.16817,-0.86516)--(-0.15403,-0.87356)--
(-0.14693,-0.87801)--(-0.13622,-0.88500)--(-0.12542,-0.89239)--(-0.11816,-0.89753)--(-0.10350,-0.90837)--
(-0.08481,-0.92301)--(-0.06953,-0.93565)--(-0.04993,-0.95269)--(-0.03378,-0.96740)--(-0.01716,-0.98314)--
(0.00000,-1.00000)--(0.16591,-0.83409)--(0.17010,-0.83609)--(0.20811,-0.86685)--(0.25551,-0.90598)--
(0.30902,-0.95106)--(0.31485,-0.92753)--(0.32251,-0.89826)--(0.32816,-0.87770)--(0.33557,-0.85188)--
(0.34284,-0.82768)--(0.35174,-0.79938)--(0.36043,-0.77295)--(0.36893,-0.74811)--(0.37886,-0.72009)--
(0.39010,-0.68950)--(0.39948,-0.66484)--(0.40870,-0.64152)--(0.41779,-0.61940)--(0.42829,-0.59493)--
(0.43721,-0.57496)--(0.44757,-0.55270)--(0.44965,-0.55035)--(0.49782,-0.50218)--(0.50885,-0.49570)--
(0.51430,-0.49233)--(0.52764,-0.48349)--(0.54062,-0.47411)--(0.55582,-0.46227)--(0.56329,-0.45614)--
(0.57312,-0.44777)--(0.59007,-0.43265)--(0.60675,-0.41700)--(0.62559,-0.39855)--(0.63965,-0.38434)--
(0.65601,-0.36739)--(0.67242,-0.35004)--(0.68894,-0.33230)--(0.72013,-0.29829)--(0.81647,-0.19225)--
(0.84868,-0.15729)--(0.87683,-0.12713)--(0.90693,-0.09532)--(0.93938,-0.06157)--(0.97057,-0.02965)--cycle;
\draw[mid!68,line width=.31pt,dash pattern=on 1.5pt off 1.8pt] (0,0) circle[radius=1];
\draw[mid!65,line width=.28pt] (-1.047,0)--(1.047,0) (0,-1.047)--(0,1.047);
\foreach \x in {-.5,.5} \draw[mid!70,line width=.33pt] (\x,-.018)--(\x,.018) (-.018,\x)--(.018,\x);
\node[tick,anchor=east] at (-1.041,0) {$-1$};
\node[tick,anchor=west] at (1.041,0) {$1$};
\node[tick,anchor=south] at (0,1.019) {$i$};
\node[tick,anchor=north] at (0,-1.016) {$-i$};
\node[font=\scriptsize,text=mid,inner sep=2pt,anchor=north east] at (0,0) {$0$};
\draw[entryline]
(1.00000,0.00000)--(0.94117,0.03698)--(0.88257,0.07334)--(0.85152,0.09326)--(0.83703,0.10277)--
(0.81114,0.12123)--(0.79902,0.13013)--(0.78363,0.14170)--(0.75859,0.16124)--(0.74524,0.17205)--
(0.73251,0.18264)--(0.72035,0.19302)--(0.70587,0.20574)--(0.69211,0.21822)--(0.67901,0.23049)--
(0.66649,0.24258)--(0.65451,0.25452)--(0.64300,0.26634)--(0.63193,0.27806)--(0.62125,0.28970)--
(0.60891,0.30359)--(0.59897,0.31513)--(0.58741,0.32897)--(0.57807,0.34051)--(0.56715,0.35439)--
(0.55652,0.36835)--(0.54615,0.38242)--(0.53780,0.39433)--(0.52804,0.40885)--(0.51848,0.42361)--
(0.51064,0.43613)--(0.50137,0.45144)--(0.49374,0.46447)--(0.48469,0.48047)--(0.47720,0.49416)--
(0.46828,0.51103)--(0.46087,0.52552)--(0.45348,0.54044)--(0.44609,0.55582)--(0.43869,0.57171)--
(0.43127,0.58817)--(0.42380,0.60525)--(0.41628,0.62301)--(0.40870,0.64152)--(0.40102,0.66086)--
(0.39324,0.68112)--(0.38533,0.70236)--(0.37722,0.72464)--(0.36893,0.74811)--(0.36215,0.76786)--
(0.35524,0.78860)--(0.34820,0.81046)--(0.34284,0.82768)--(0.33557,0.85188)--(0.33002,0.87108)--
(0.32440,0.89128)--(0.31870,0.91261)--(0.30902,0.95106)--(0.27260,0.92028)--(0.23910,0.89234)--
(0.20811,0.86685)--(0.17467,0.83975)--(0.14801,0.81848)--(0.12295,0.79879)--(0.11936,0.79865)--
(0.10134,0.82538)--(0.08555,0.84964)--(0.06895,0.87612)--(0.05500,0.89923)--(0.04036,0.92443)--
(0.02493,0.95218)--(0.01276,0.97502)--(0.00000,1.00000)--(-0.02878,0.94200)--(-0.05441,0.88953)--
(-0.08346,0.82888)--(-0.11150,0.76901)--(-0.11672,0.75831)--(-0.12188,0.74835)--(-0.12699,0.73902)--
(-0.13457,0.72609)--(-0.13958,0.71810)--(-0.14704,0.70693)--(-0.15444,0.69663)--(-0.15935,0.69020)--
(-0.16423,0.68408)--(-0.16911,0.67826)--(-0.17186,0.67668)--(-0.18301,0.68301)--(-0.50000,0.86603)--
(-0.50000,0.57518)--(-0.50227,0.57273)--(-0.54489,0.57420)--(-0.59127,0.57599)--(-0.63621,0.57789)--
(-0.67896,0.57989)--(-0.71181,0.58158)--(-0.74694,0.58357)--(-0.77696,0.58548)--(-0.80902,0.58779)--
(-0.79691,0.55800)--(-0.78584,0.53006)--(-0.77571,0.50375)--(-0.76642,0.47891)--(-0.75787,0.45538)--
(-0.74813,0.42759)--(-0.74101,0.40653)--(-0.73287,0.38151)--(-0.72548,0.35777)--(-0.71876,0.33516)--
(-0.71266,0.31358)--(-0.70711,0.29289)--(-0.70206,0.27301)--(-0.69660,0.25010)--(-0.69174,0.22810)--
(-0.68742,0.20689)--(-0.68844,0.20393)--(-0.70666,0.18935)--(-0.72966,0.17181)--(-0.74735,0.15885)--
(-0.76622,0.14547)--(-0.78636,0.13159)--(-0.80793,0.11714)--(-0.83108,0.10204)--(-0.85086,0.08943)--
(-0.87188,0.07628)--(-0.89424,0.06253)--(-0.91809,0.04812)--(-0.94356,0.03295)--(-1.00000,0.00000)--
(-0.94356,-0.03295)--(-0.91809,-0.04812)--(-0.89424,-0.06253)--(-0.87188,-0.07628)--(-0.85086,-0.08943)--
(-0.83108,-0.10204)--(-0.80793,-0.11714)--(-0.78636,-0.13159)--(-0.76622,-0.14547)--(-0.74735,-0.15885)--
(-0.72966,-0.17181)--(-0.70666,-0.18935)--(-0.68844,-0.20393)--(-0.68742,-0.20689)--(-0.69174,-0.22810)--
(-0.69660,-0.25010)--(-0.70206,-0.27301)--(-0.70711,-0.29289)--(-0.71266,-0.31358)--(-0.71876,-0.33516)--
(-0.72548,-0.35777)--(-0.73287,-0.38151)--(-0.74101,-0.40653)--(-0.74813,-0.42759)--(-0.75787,-0.45538)--
(-0.76642,-0.47891)--(-0.77571,-0.50375)--(-0.78584,-0.53006)--(-0.79691,-0.55800)--(-0.80902,-0.58779)--
(-0.77696,-0.58548)--(-0.74694,-0.58357)--(-0.71181,-0.58158)--(-0.67896,-0.57989)--(-0.63621,-0.57789)--
(-0.59127,-0.57599)--(-0.54489,-0.57420)--(-0.50227,-0.57273)--(-0.50000,-0.57518)--(-0.50000,-0.86603)--
(-0.18301,-0.68301)--(-0.17186,-0.67668)--(-0.16911,-0.67826)--(-0.16423,-0.68408)--(-0.15935,-0.69020)--
(-0.15444,-0.69663)--(-0.14704,-0.70693)--(-0.13958,-0.71810)--(-0.13457,-0.72609)--(-0.12699,-0.73902)--
(-0.12188,-0.74835)--(-0.11672,-0.75831)--(-0.11150,-0.76901)--(-0.08346,-0.82888)--(-0.05441,-0.88953)--
(-0.02878,-0.94200)--(0.00000,-1.00000)--(0.01276,-0.97502)--(0.02493,-0.95218)--(0.04036,-0.92443)--
(0.05500,-0.89923)--(0.06895,-0.87612)--(0.08555,-0.84964)--(0.10134,-0.82538)--(0.11936,-0.79865)--
(0.12295,-0.79879)--(0.14801,-0.81848)--(0.17467,-0.83975)--(0.20811,-0.86685)--(0.23910,-0.89234)--
(0.27260,-0.92028)--(0.30902,-0.95106)--(0.31870,-0.91261)--(0.32440,-0.89128)--(0.33002,-0.87108)--
(0.33557,-0.85188)--(0.34284,-0.82768)--(0.34820,-0.81046)--(0.35524,-0.78860)--(0.36215,-0.76786)--
(0.36893,-0.74811)--(0.37722,-0.72464)--(0.38533,-0.70236)--(0.39324,-0.68112)--(0.40102,-0.66086)--
(0.40870,-0.64152)--(0.41628,-0.62301)--(0.42380,-0.60525)--(0.43127,-0.58817)--(0.43869,-0.57171)--
(0.44609,-0.55582)--(0.45348,-0.54044)--(0.46087,-0.52552)--(0.46828,-0.51103)--(0.47720,-0.49416)--
(0.48469,-0.48047)--(0.49374,-0.46447)--(0.50137,-0.45144)--(0.51064,-0.43613)--(0.51848,-0.42361)--
(0.52804,-0.40885)--(0.53780,-0.39433)--(0.54615,-0.38242)--(0.55652,-0.36835)--(0.56715,-0.35439)--
(0.57807,-0.34051)--(0.58741,-0.32897)--(0.59897,-0.31513)--(0.60891,-0.30359)--(0.62125,-0.28970)--
(0.63193,-0.27806)--(0.64300,-0.26634)--(0.65451,-0.25452)--(0.66649,-0.24258)--(0.67901,-0.23049)--
(0.69211,-0.21822)--(0.70587,-0.20574)--(0.72035,-0.19302)--(0.73251,-0.18264)--(0.74524,-0.17205)--
(0.75859,-0.16124)--(0.78363,-0.14170)--(0.79902,-0.13013)--(0.81114,-0.12123)--(0.83703,-0.10277)--
(0.85152,-0.09326)--(0.88257,-0.07334)--(0.94117,-0.03698)--cycle;
\node[anchor=west,text=teal,font=\large,inner sep=0pt] at (-1.115,1.005) {$\boldsymbol{\Theta_{5,3}}$};
\node[anchor=east,text=ink,font=\small,inner sep=0pt] at (1.145,1.005) {\textsc{Numerical}};
\foreach \a in {0,72,90,120,144,180,216,240,270,288} \filldraw[draw=white,fill=ink,line width=.54pt] (\a:1) circle[radius=2.1pt];
\end{scope}
\begin{scope}[x=1cm,y=1cm,yshift=-3.85cm,every node/.style={font=\small,text=ink,anchor=west,inner sep=0pt}]
\path[fill=kbody,draw=krim,line width=.6pt] (-3.33,-.095) rectangle ++(.47,.19);
\node at (-2.70,0) {$\Theta_n$ \ Karpelevi\v{c} region};
\draw[teal,line width=1.15pt] (1.38,0)--++(.60,0);
\node at (2.12,0) {$\Theta_{n,3}$ \ Third factor};
\draw[entryline] (6.59,0)--++(.60,0);
\node at (7.32,0) {Last root $\lambda_5$};
\end{scope}
\end{tikzpicture}
\endgroup
}
\caption{The blue region is $\Theta_n$ \cite[Theorem~1.2]{KLS}. Dots mark roots of unity of order at most $n$. On the left the green region $\Theta_{4,3}$ omits the open orange chord (Proposition~\ref{chord}). On the right the solid green and dashed orange curves join samples for the third factor and the last individual root, respectively. The samples give numerical evidence only.\FigCredit}\label{regions}

\end{figure}
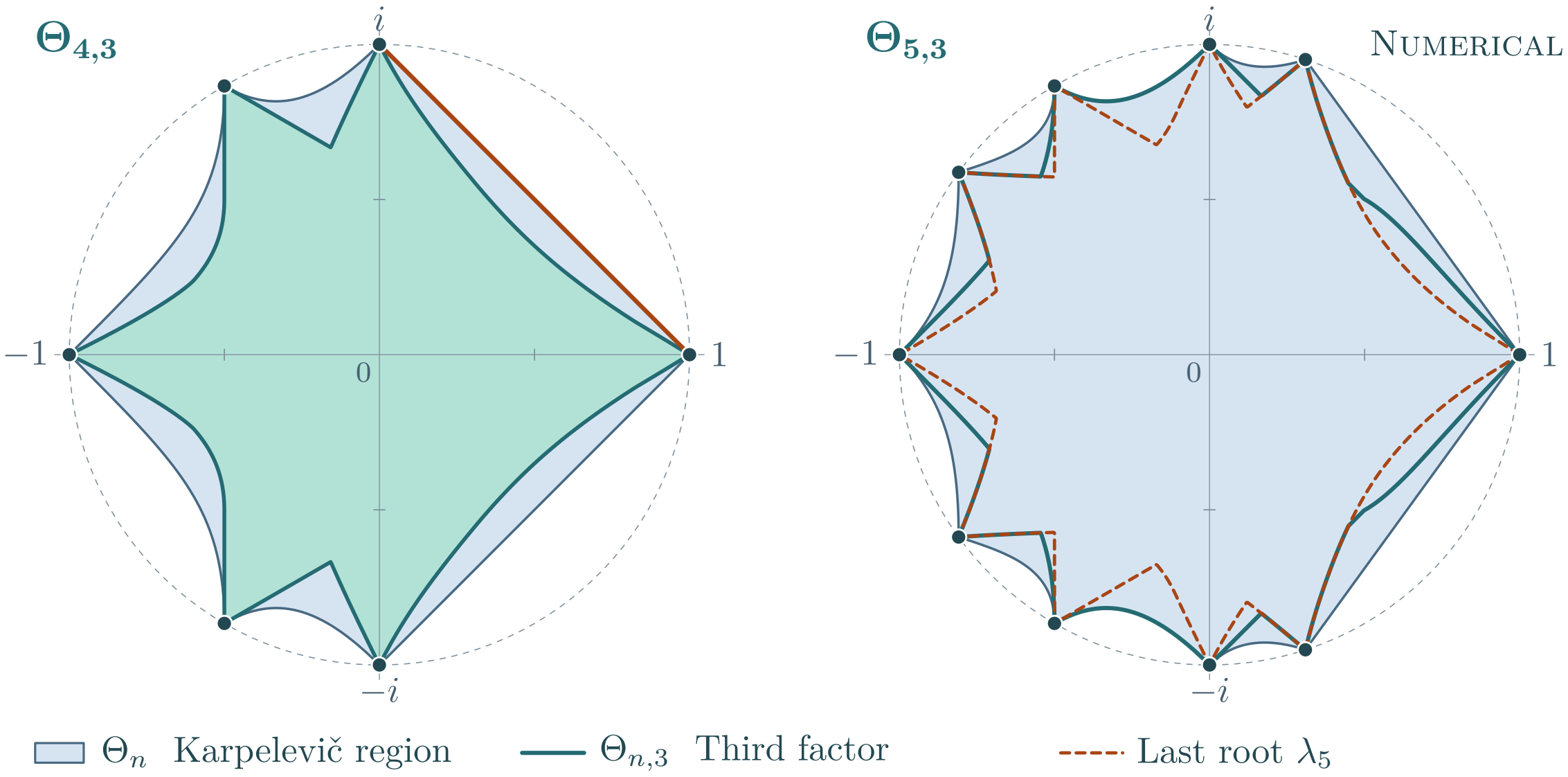

There are two distinct calculations in Figure~\ref{regions}. In order four we can decide each trial radius on a ray. In order five we check a proposed matrix for each of the two curves. This leaves open the possibility of larger radii on the same ray.

We used the $721$ directions from $0^\circ$ to $180^\circ$ in steps of $0.25^\circ$ and reflected the points in the real axis. The blue curves use the formula of Kirkland, Laffey and \v{S}migoc \cite[Theorem~1.2]{KLS}. In order four we used $46$ bisections on each ray with the two signs for $w$. These computations use double precision in Python with NumPy and SciPy.

In order five the supplementary code solves a polynomial equation for the reciprocal radius on each ray other than the six specified below. The choice of equation and root is conjectural. We use the tabulated parameters to check the resulting candidate. At $0^\circ$, $72^\circ$, $90^\circ$, $120^\circ$, $144^\circ$ and $180^\circ$ we can use permutation matrices. Elsewhere we reconstruct a nonnegative matrix, scale it to a stochastic matrix $A$ and check the position of $z$ with $65$ decimal digits in Python's \texttt{decimal} module.
For the coefficient $\alpha_j$ of $t^{5-j}$ in $\det(tI-A)$, Newton's identities give
\[
  \alpha_0=1,\qquad j\alpha_j=-\sum_{k=1}^j\alpha_{j-k}\tr(A^k)
              \qquad(1\le j\le5).
\]
For nonreal $z$ we divide by $t-1$ and then by $f_z$, and apply the two modulus comparisons above to the roots of the remaining quadratic. Every row sum differs from one by less than $10^{-44}$ and every remainder coefficient has absolute value below $10^{-44}$. Any shortfall in the required modulus is less than $10^{-22}$. At $z=\pm1$ the stated permutations give the required positions directly. A small residual need not preserve a tie in modulus. In particular these numerical checks certify neither exact attainment of a stored point nor the absence of a point farther out on the same ray.

\needspace{7\baselineskip}
\begin{proposition}\label{chord}
Let $n\ge4$ and $\omega=e^{2\pi i/n}$. Every point of the open line segment from $1$ to $\omega$ lies in $\Theta_n$ and none lies in $\Theta_{n,3}$.
\end{proposition}

\begin{proof}
Write $z=1-s+s\omega$ with $0<s<1$, $\omega=e^{2\pi i/n}$. It occurs for $(1-s)I+sC_n$. To rule out a different ordering of the eigenvalues we have to consider every matrix realizing $z$. The direction of the chord determines the polygon of its eigenvector.
Take a stochastic realization of order $n$ and form the convex hull $Q$ of the coordinates of a $z$-eigenvector. The origin lies inside $Q$. Indeed, $Q$ contains the successive multiples $v,zv,z^2v,\ldots$ of a nonzero vertex. Their directions turn by a fixed angle strictly between $0$ and $\pi$, so even the points up to the first complete turn cannot fit in a closed half-plane through zero. Number the $m\le n$ vertices counterclockwise. Since $zv_j\in Q$, the direction from $v_j$ to $zv_j$ lies in the closed angle of the polygon at $v_j$. Its angle with the ray towards $0$ is $|\arg(1-z)|$ on the side of $v_{j+1}$. Hence
\[
 \angle(0,v_j,v_{j+1})\ge|\arg(1-z)|=\pi/2-\pi/n .
\]
The Dmitriev--Dynkin lemma bounds the smallest angle by $\pi/2-\pi/m$,
with equality only for a regular polygon centered at zero \cite{Bes}.
Since $m\le n$, both bounds can hold only with $m=n$ and equality. Thus $Q$ is regular, $v_{j+1}=\omega v_j$ and $zv_j=(1-s)v_j+sv_{j+1}$. These convex coefficients
are unique on the edge. Up to permutation the matrix is $(1-s)I+sC_n$.
Of its roots $1-s+s\omega^j$ only $z,\bar z$ have second largest
modulus. Hence $f_z$ comes second.
\end{proof}

\subsection{Fourth and later factors}
We have compared $z_3$ and $\lambda_4$. Would the same shift of one position identify $z_4$ with $\lambda_5$?
Suppose $n=5$. For a nonreal $z$ to occur as $z_4$ we need two factors besides $t-1$ and $f_z$. Three degrees have been used, so both other factors are linear. The list is $(1,u,v,z,\bar z)$ with $u,v$ real and $\min(|u|,|v|)\ge|z|$. Conversely, any such stochastic spectrum works. For $\lambda_5=z$ the same inequality allows a conjugate pair $u,v$. A primitive fifth root distinguishes the possibilities.

A root of unity has order $d$ if $d$ is the smallest positive integer with $z^d=1$. We also call it a primitive $d$th root. Counting the factors forced by one such root gives an exact answer on the unit circle.

\needspace{7\baselineskip}
\begin{theorem}\label{circle}
Let $2\le k\le n$. A number on the unit circle can occur as the $k$th individual root if and only if it is a root of unity of order at most $n$. A point on that circle belongs to $\Theta_{n,k}$ precisely when it is a root of unity of order $d$ satisfying
\[d\le n\qquad\text{and}\qquad k\le n-\lfloor(d-1)/2\rfloor.\]
\end{theorem}

\begin{proof}
Let $Av=\lambda v$ for a stochastic matrix $A$, $|\lambda|=1$ and $v\ne0$. All coordinates lie in the closed disk of radius $\max_i|v_i|$. A weighted average on its circumference can only use copies of that same point.
At any index with
$|v_i|$ maximal, equality in the triangle inequality gives
$v_j=\lambda v_i$ whenever $A_{ij}>0$. All such $j$ again attain the
maximum. Thus no positive entry takes us outside the set of these indices. Follow positive entries until an index repeats. A return in $s\le n$ steps gives $v_i=\lambda^s v_i$ at that index, whence $\lambda$ has order $d\le s$. On this closed set, for $p=0,\ldots,d-1$, we have
\[
  \sum_j a_{ij}v_j^p=(\lambda v_i)^p .
\]
Thus all $d$ powers are eigenvalues of the submatrix on this set and hence of $A$ by block triangularity. Among them only $1$ and, for even $d$, $-1$ are real. Pairing the others therefore uses $\lfloor(d-1)/2\rfloor$ quadratic factors, where $\lfloor x\rfloor$ is the largest integer at most $x$. Each pair reduces the number of available positions by one.

Conversely, a $d$-cycle and $n-d$ fixed states attain this count.
All roots have modulus one, so after reserving $1$ the desired
root or factor can occupy any available position.
\end{proof}

\needspace{7\baselineskip}
\begin{proposition}\label{last}
For $n\ge5$ every possible last individual eigenvalue $\lambda_n$ can occur as $z_3$, but some values of $z_3$ cannot occur as $\lambda_n$. In order five both inclusions below are strict.
\[
 \Theta_{5,4}\subsetneq\{\text{possible values of }\lambda_5\}
 \subsetneq\Theta_{5,3}=\{\text{possible values of }\lambda_4\}.
\]
\end{proposition}

\begin{proof}
For a nonreal last root, removing the reserved $1$ and one conjugate pair leaves a further root of at least the same modulus. The proof of Theorem~\ref{tie} gives the inclusion in $\Theta_{n,3}$. Every real $x\in[-1,1]$ occurs last by using $B_x\oplus I_{n-2}$ and third by Theorem~\ref{tie}. In order five the preceding count of the two remaining roots gives $\Theta_{5,4}\subseteq\{\text{possible values of }\lambda_5\}$. The five-cycle realizes a primitive fifth root last, but Theorem~\ref{circle} excludes it from the fourth factor of every stochastic matrix of order five.

For the other strict inclusion put $m=n-1$, $\omega=e^{2\pi i/m}$
and $z_\delta=\delta+(1-\delta)\omega$. For $0<\delta<1$ the matrix
$[1]\oplus(\delta I_m+(1-\delta)C_m)$ places $z_\delta$ third as
a factor. Indeed, only the two copies of $1$ have larger modulus since
\[
 |\delta+(1-\delta)\omega^k|^2
   =1-2\delta(1-\delta)(1-\cos(2\pi k/m)).
\]
Suppose we want $z_\delta$ last. Since its modulus tends to one, all eigenvalues would then have modulus close to one. We first use this observation to identify the limiting matrix, then compare the roots near $\omega$ and $\omega^2$.

Suppose to the contrary that $A_\delta$ realizes $z_\delta$ last
along a sequence $\delta\downarrow0$. Each row $p$ satisfies
\[
 \max_j p_j\ge\|p\|_2^2\ge|\det A_\delta|^2
             \ge |z_\delta|^{2(n-1)}=1-O(\delta).
\]
The first inequality uses $\sum_j p_j=1$. The second is Hadamard's inequality, which bounds the absolute determinant by the product of the row lengths, each at most one. For the third, one eigenvalue is $1$ and the other $n-1$ have modulus at least $|z_\delta|$. Here $O(\delta)$ denotes a quantity bounded in absolute value by a fixed multiple of $\delta$.
Replace each row by the coordinate row at its maximum. On a subsequence
this gives a fixed matrix $P$ with $A_\delta-P=O(\delta)$.
Since $|\det A_\delta|\to1$, $P$ is a permutation matrix. It has
the primitive $m$th root $\omega$ as an eigenvalue, so some cycle
length is divisible by $m$. As $n=m+1<2m$, we can take
$P=C_m\oplus[1]$.

By the preceding bound the entries of $(A_\delta-P)/\delta$ are bounded. Passing to a further subsequence we may suppose that this quotient converges to $E_0$. Thus $A_\delta=P+\delta E_0+o(\delta)$, where dividing the error by $\delta$ gives a matrix tending to zero.
Let $c_j$ be the average of $(E_0)_{r,r+j}$ over the cycle rows, taking
the column index modulo $m$, and let $d$ be the average of $(E_0)_{r,n}$
over these rows. The zeros of $P$ and the row sums give
\[
 d\ge0,\qquad c_j\ge0\ (j\ne1),\qquad \sum_{j=0}^{m-1} c_j+d=0.
\]
Each $m$th root $\xi\ne1$ is simple in $P$, with unit eigenvector
$v=(1,\xi,\ldots,\xi^{m-1},0)^{\mathsf T}/\sqrt m$. Let
$\xi_\delta$ be the nearby root of $A_\delta$. We can choose its
unit eigenvector $v_\delta$ so that $v_\delta\to v$, by simplicity
and compactness, choosing the phase so $v^*v_\delta$ is positive. Here $v^*$ is the conjugate transpose. Subtracting $\xi v^*v_\delta$ from $v^*A_\delta v_\delta$ and using $v^*P=\xi v^*$ gives
\[
 \xi_\delta-\xi
 =\frac{v^*(A_\delta-P)v_\delta}{v^*v_\delta}
 =\delta\sum_{j=0}^{m-1} c_j\xi^j+o(\delta).
\]
Indeed the term of first order is $\delta v^*E_0v$, with $\bar v_r v_{r+j}=\xi^j/m$ on the cycle. All that depends on the chosen root in the sum is the factor $\xi^j$.

For $\xi=\omega$ the nearby root is $z_\delta$. Comparing the
coefficients of $\delta$ and using the row sums gives
\[
 1-\omega=\sum_{j\ne1}c_j(\omega^j-\omega)-d\omega .
\]
Project onto the direction halfway between $1$ and $\omega$. The real linear functional $L(w)=\Re(e^{-\pi i/m}w)$ takes its
largest value on the $m$th roots exactly at $1$ and $\omega$, and
$L(\omega)>0$. Applying $L$ gives zero on the left and only
nonpositive terms on the right. Thus $d=0$ and $c_j=0$ for
$j\ne0,1$. It follows that $c_0=1$, $c_1=-1$.

For $\xi=\omega^2$ the nearby root is consequently
$y_\delta=\omega^2+\delta(1-\omega^2)+o(\delta)$. But
\[
 |z_\delta|^2-|y_\delta|^2
 =2\delta\bigl(\cos(2\pi/m)-\cos(4\pi/m)\bigr)+o(\delta)>0
\]
for small positive $\delta$ since $m\ge4$. Hence $z_\delta$ cannot
come last.
\end{proof}

The last factor region has a simple description. To have $n$ factors we need $n$ real eigenvalues, so $\Theta_{n,n}=[-1,1]$.
The list for $B_x\oplus I_{n-2}$ realizes every $x$ in this interval last. On the unit circle Theorem~\ref{circle} gives all the later regions. For example, both $\Theta_{6,5}$ and $\Theta_{7,6}$ meet the unit circle at precisely the roots of orders $1,2,3,4$.

We know that every later region lies in $\Theta_{n,3}$. Can we move a value one place earlier each time, allowing the matrix to change?
More precisely, does
\[
  \Theta_{n,k+1}\subseteq\Theta_{n,k}\qquad (4\le k<n)
\]
hold in every order?

\appendix
\section{The fourth eigenvalue and the quadrilateral}\label{geometry}
We return to order four. Suppose $1,z,\bar z$ are given. Which real numbers complete this list, and what can we say about the matrices at the ends of the range?
Write $z=a+ib$ with $b>0$, $|z|\le1$. In this appendix the fourth eigenvalue means the remaining real root $\tau$, irrespective of the order of the moduli. Put
\[
 q_\tau(t)=(t-1)(t-\tau)((t-a)^2+b^2),\qquad
 T(z)=\{\tau\in[-1,1]\colon q_\tau\text{ is realizable}\}.
\]
The interval and endpoint statements below are those of \cite[Theorems~1.1 and~6.2]{Quad}. We also recover the description of a second multiplier in \cite[Proposition~7.1 and Theorem~7.2]{Quad}. What the coefficient proof adds is a way to detect the upper endpoint. The largest excess in Test~\ref{test:quartic} is the largest possible weight of a full cycle. For $a<-1/2$ that weight vanishes at the upper endpoint.

\needspace{7\baselineskip}
\begin{corollary}\label{interval}
The set $T(z)$ is either empty or a closed interval, possibly a single point. Now assume $a<-1/2$ and $T(z)\ne\varnothing$. Then the trace bound $k=-1-2a$ is the left endpoint. Write $T(z)=[k,\tau_+]$. Under these hypotheses we have the following two conclusions.
\begin{enumerate}[label=\textup{(\roman*)}]
\item From any stochastic realization we can reach $k$ by a linear deformation through stochastic matrices. Along this segment the $z$-eigenvector stays fixed and the trace decreases to zero.
\item If $\tau_+>k$, every realization at $\tau_+$ is of the form \eqref{Ls} up to permutation and positive diagonal similarity.
\end{enumerate}
\end{corollary}

\subsection{Varying the real root}
By Section~\ref{conditional} we may use stochastic matrices throughout. The stochastic matrices form a closed bounded set. The additional condition $\det(zI-A)=0$ is closed, and $\tau=\tr A-1-2a$ varies continuously on this compact set.
Thus $T(z)$ is closed. Recall $S=1+\tau+2a$, $B$ the coefficient of $t^2$ and $M(h)=2Sh-3h^2-B$ from Section~\ref{four}. We use the coefficients for $a\ge-1/2$ and the eigenvector polygon for $a<-1/2$.

\paragraph{The interval for $a\ge-1/2$.}
Put $\theta=(1+2a)/3$ and $J(t)=(t-1)((t-a)^2+b^2)$.
The dividing point $\tau=S/4$ of Cases 2 and 3 in Section~\ref{four} is $\tau=\theta$. For $\tau\le\theta$ the preliminary conditions and
\[
 3S^2-8B=3(\tau-\theta)^2+\tfrac83\bigl((1-a)^2-3b^2\bigr)\ge0
\]
give an interval, possibly empty, since the right side before the inequality decreases as $\tau$ approaches $\theta$.
To rule out a gap we prove that the minimum of $q_\tau'$ becomes negative immediately to the right of any zero within the interval.
Write $m(\tau)=q_\tau'(h_0)=\min_{[S/4,S/2]}q_\tau'$. The formula for $h_0$ in Case 3 gives continuity. At a zero of $m$ we have $\tau\le S/4\le h_0<1$ by Case 3, so $J(h_0)<0$. Therefore
$0=J(h_0)+(h_0-\tau)J'(h_0)$ gives $h_0>\tau$ and $J'(h_0)>0$.

We can bound the new minimum from above by testing just one point. For $\epsilon>0$ the point $h_0+\epsilon/4$ lies between $(S+\epsilon)/4$ and $(S+\epsilon)/2$.
For small positive $\epsilon$ Taylor expansion gives
\[
 q_{\tau+\epsilon}'(h_0+\epsilon/4)
   =\epsilon\bigl(q_\tau''(h_0)/4-J'(h_0)\bigr)+O(\epsilon^2)<0
\]
since $q_\tau''(h_0)\le0$. Hence $\{m\le0\}$ is an upper subinterval. Otherwise the last zero before a positive value would contradict this strict inequality on its right.

For $\tau>\theta$ the test in Case 2 is $3b^2\le(1-a)^2$, independent of $\tau$. If it holds, the circulant together with the scalar $\tau$ works on all of $[0,1]$ and joins the two intervals since $\theta\in[0,1]$. If it fails and a completion exists, the upper subinterval reaches the right endpoint allowed by $3S^2-8B\ge0$. Solving the equality on $\tau\le\theta$ gives
$\tau_+=\theta-(2\sqrt2/3)\sqrt{3b^2-(1-a)^2}$.

\paragraph{The quadrilateral for $a<-1/2$.}
Here $k=-1-2a>0$, so $0\le S=\tau-k<\tau$. Every realization is irreducible. Indeed, in a reducible matrix a proper diagonal block in Frobenius form containing $z,\bar z$ would need at least one real Perron root as well. This leaves exactly three places and gives that block trace at most $1+2a<0$. In particular $\tau<1$ by simplicity of the Perron root.

Take a stochastic realization $A$ and $Au=zu$, $u\ne0$.
We will vary each row while keeping its two properties $\sum_j A_{ij}=1$ and $\sum_j A_{ij}u_j=zu_i$. In particular every $zu_i$ belongs to the convex hull of the four points, so multiplication by $z$ sends that hull into itself.
A point would give $u=0$, and multiplication by a nonreal number changes the direction of a segment. A triangle would give a stochastic matrix on its three vertices by writing each image in convex coordinates, again with trace $1+2a<0$. Thus we have a quadrilateral.

A change to one row preserves its sum and its action on $u$ precisely when it annihilates $\one,\Re u,\Im u$. These columns are independent since the vertices are not collinear, so all such rows are multiples of a single row $\ell$. To find it, subtract the two convex expressions for the crossing of the diagonals.
Figure~\ref{crossing} shows that $\ell$ is positive on one opposite pair and negative on the other. The three independent columns $\one,\Re u,\Im u$ span an invariant space, so $\ell A$ also annihilates it. Hence $\ell A$ is a multiple of $\ell$. The eigenvalues on the space are $1,z,\bar z$, so on the one-dimensional quotient $A$ acts by the remaining eigenvalue $\tau$. Thus $\ell A=\tau\ell$.

For $i\ne j$ with $\ell_i,\ell_j$ of the same sign, multiply column $j$ of this equation by the sign of $\ell_j$. The two remaining terms are nonpositive. Dropping them and using $\tau>S\ge A_{ii}+A_{jj}$ gives
\[
 |\ell_i| A_{ij}\ \ge\ (\tau-A_{jj})|\ell_j|> A_{ii}|\ell_j|.
\]

\QuadranglePicture{The two diagonals give the signs of the left eigenvector. The indices on each diagonal have the same sign.}
The row $\ell$ has no zero entry, so the equation $A_{ii}-v_i\ell_i=0$ determines $v_i=A_{ii}/\ell_i$. For opposite signs $(v\ell)_{ij}\le0$, and for distinct indices of like sign $(v\ell)_{ij}<A_{ij}$ by the column estimate.
Thus $A-\alpha v\ell$ is nonnegative for $0\le\alpha\le1$. It still fixes $\one$ and sends $u$ to $zu$. Its trace is $(1-\alpha)S$, so its fourth eigenvalue runs from $\tau$ to $k$. The trace excludes smaller values, proving the interval assertion by closedness. On these vertices the zero-diagonal matrix is unique, since each row difference is a multiple of $\ell$ and its diagonal entry vanishes.

\subsection{The upper endpoint at positive trace}\label{rigid}
We keep $a<-1/2$.
The quartic test asks us to find $h\in[S/2,S]$ with $M(h)\ge2\sqrt{q_\tau(h)}$. We now extract such an $h$ from each stochastic realization, using the two opposite pairs of Figure~\ref{crossing}.
For a stochastic realization label the opposite pairs $12,34$ with traces
$d\le h$. Put $\delta_i=h-A_{ii}\ge0$, $b_{ij}=A_{ij}A_{ji}$ and
\[
 \alpha=b_{12}-\delta_1\delta_2,\qquad
 \beta=b_{34}-\delta_3\delta_4,\qquad
 R=b_{13}+b_{14}+b_{23}+b_{24}.
\]
Multiplying the two column inequalities for each opposite pair cancels $|\ell_i|,|\ell_j|$ and gives
\[
 b_{ij}\ge(\tau-A_{ii})(\tau-A_{jj})>\delta_i\delta_j
\]
since $\tau>h$. Thus $\alpha,\beta>0$.
The coefficient of $t^2$ is $B=A_{11}A_{22}+A_{33}A_{44}+dh-b_{12}-b_{34}-R$. Since $d+h=S$ we get $M(h)=\alpha+\beta+R$.
Evaluating the cycle expansion at $h$ yields
\[
 q_\tau(h)\le\alpha\beta+b_{13}b_{24}+b_{14}b_{23}
 \le\alpha\beta+R^2/4\le M(h)^2/4 .
\]
Indeed, $\alpha\beta$ collects all terms using only the two pairs.
We dropped the terms $-b_{ij}\delta_k\delta_l$ for a cross edge
with complement $kl$, the terms $-w_{\bar i}\delta_i$ for the
triangles and the negative four-cycle weight. The sum of the two
other products is at most $R^2/4$ by $4xy\le(x+y)^2$ applied to each. Finally $4\alpha\beta\le(\alpha+\beta)^2$.

Suppose $\tau=\tau_+$. We show that no positive excess is possible, even if $\tau_+=k$, in which case $S=h=0$. A strict inequality $M(h)>2\sqrt{q_\tau(h)}$ at any $h\in[S/2,S]$ leaves room by continuity to increase $\tau$.
Increase $\tau,h$ by the same small amount. This keeps $h$ in the new interval because $S$ increases by that amount too. Since $\tau<1$, Case 1 of Section~\ref{four} would give a larger completion. Hence equality holds at every feasible $h$ and the largest excess in \eqref{excess} is zero.

\paragraph{Possible entries of the matrix}

Take any stochastic realization at $\tau_+>k$ and use the larger pair trace $h$ just found.
We know that $q_\tau(h)=M(h)^2/4$. Thus every inequality in the cycle estimate is an equality, including the last one, whose difference is a sum of two nonnegative terms.
In particular
\[
 0=M(h)^2/4-\alpha\beta-R^2/4
   =(\alpha-\beta)^2/4+R(\alpha+\beta)/2 .
\]
Thus $R=0$ and $\alpha=\beta=M(h)/2>0$. There is no four-cycle. A triangle occurs since marks and edges alone give real roots. The omitted mark of each positive triangle equals $h$, since its discarded term is $-w_{\bar i}\delta_i$. The largest excess is zero, so these weights maximize the constant among independent weights. We have positive weights of sizes one, two and three. By Lemma~\ref{omitted} this largest mark is unique. Call it $4$, choosing pair $34$ in case of equal traces. Since the pair trace is $h$, its partner has mark zero.

If an arrow goes from one pair to the other, irreducibility supplies a path back. A shortest such path gives a simple cycle. Its length is neither two, by $R=0$, nor four, so it is a triangle on $123$.
Both orientations together would give $R>0$. Label the triangle $1\to2\to3\to1$. We are in the third case of Section~\ref{quartic} for the original weights. In this appendix write $V=b_{34}$ and let $W$ denote the triangle weight. Equations \eqref{opt} and \eqref{traces} give
\[
 V=M(h)/2,\quad \gamma=h-d>0,\quad U=V+h\gamma,\quad
 \sigma=W-\gamma V\ge0,\quad d\sigma=0 .
\]
The marks of pair $12$ are $s,d-s$ and its determinant is $-U$.
These restrictions hold for every nonnegative realization. Indeed irreducibility gives a positive right Perron vector. Using its coordinates to scale the matrix to a stochastic one changes no arrow support or cycle product.
Now normalize the three entries on $1\to2\to3\to4$ to one by successive choices of diagonal scale. The reverse entry on $12$ is $U+s(d-s)$ to give determinant $-U$, and the return $3\to1$ weighs $W$. We obtain
\begin{equation*}
 L_s=\begin{pmatrix}
 s&1&0&0\\ U+s(d-s)&d-s&1&0\\ W&0&0&1\\0&0&V&h
 \end{pmatrix},\qquad 0\le s\le d<h.                         \tag{L}\label{Ls}
\end{equation*}
The two connecting arrows meet at the zero mark of the pair of
larger trace and have distinct endpoints in the other pair.
Conversely, for any feasible $h$ the construction of
Section~\ref{four} has zero excess and gives
\[
 q_\tau(t)=(t^2-dt-U)(t^2-ht-V)-W(t-h).
\]
This is the characteristic polynomial of $L_s$ for every split $s$.
The same argument applies to each feasible $h$, proving
Corollary~\ref{interval}.\nobreak\hfill\(\square\)

\paragraph{Detecting the upper endpoint.}
The quartic computation gives a number for each individual completion. Its sign tells us whether there is room to increase $\tau$ while keeping the pair fixed.
For $a<-1/2$ and $\tau\in T(z)$ the test is
\[
 \tau=\tau_+\quad\Longleftrightarrow\quad
 \max_{\substack{S/2\le u\le S\\M(u)\ge0}}\{M(u)^2/4-q_\tau(u)\}=0 .
\]
The forward implication follows by the same strict inequality argument, even at trace zero. If $\tau<\tau_+$, then $\tau_+>k$. Take the stochastic form of \eqref{Ls} at $\tau_+$ and deform it to $\tau$.
Since the parameter $\alpha$ of the deformation is now positive, the change in position $(4,1)$ is $-\alpha h\ell_1/\ell_4>0$. Here $h>0$ and the two indices are on different diagonals.
The entries on $1\to2\to3\to4$ stay positive by the strict column inequalities for like signs and by monotonicity for opposite signs. Thus $1\to2\to3\to4\to1$ has positive weight. Dropping this four-cycle from the independent weights increases only the constant. By \eqref{excess} the displayed maximum is strictly positive.

\subsection{A second multiplier on the same vertices}
If $A$ is stochastic with $Au=zu$, then for any polynomial $Q$ we have $Q(A)u=Q(z)u$ and $Q(A)\one=Q(1)\one$. Thus a polynomial with $Q(A)\ge0$ and $Q(1)>0$ gives a second stochastic matrix on the same vertices after division by $Q(1)$.
We work at an upper endpoint of positive trace and write $A$ for the stochastic form of $L_s$, with $Au=zu$. We recover the parametrization in \cite[Proposition~7.1 and Theorem~7.2]{Quad}. In \eqref{Ls} put $G=t^2-ht-V$. The other quadratic is $G+\gamma(t-h)$. Multiplying the factorization of $q_\tau$ by $t$ and using $t(t-h)=G+V$ gives
\[
 t q_\tau(t)=(t+\gamma)G^2-\sigma G-VW .
\]
This suggests setting $Q=(t+\gamma)G$. Multiplying by $t+\gamma$ gives
\[
 t(t+\gamma)q_\tau(t)=Q(t)^2-\sigma Q(t)-VW(t+\gamma).
\]
Only the split of the first pair depends on $s$. We can move that dependence into a change of basis.
Indeed $L_s=T_s^{-1}L_0T_s$ for $T_s=I+sE_{21}$, where $E_{21}$ has a single one in position $(2,1)$. Thus $Q(L_s)=T_s^{-1}Q(L_0)T_s$. We obtain
\[
 D_s=Q(L_s)=
 \begin{pmatrix}
 \sigma&0&0&1\\0&\sigma&V&h-s\\VW&0&W&0\\
 (\gamma+s)VW&VW&0&0
 \end{pmatrix}\ge0 .
\]
The signs follow from $\sigma\ge0$, $h>s$ and $\gamma,V,W>0$. Comparing the two matrices entry by entry gives $(L_s)_{ij}(D_s)_{ji}=0$ for every $i,j$, using $d\sigma=0$ on the first two diagonal entries.
On a positive right Perron vector of $L_s$, the matrix $D_s$ acts by $c=Q(1)>0$, since each row has a positive entry. The same diagonal similarity that gives $A$ from $L_s$ gives $Q(A)$ from $D_s$. Hence $Y=Q(A)/c$ is stochastic and $Yu=wu$ for $w=Q(z)/c$.
Put $r=\sigma/c$ and $e=W/c$. Then $0\le r<e$ since $W-\sigma=\gamma V>0$, and $e<1$ since row three of $Y$ has diagonal entry $e$ and another positive entry.

We can now use the same polynomial identity twice. Evaluating at the Perron root fixes the normalizing constant. Evaluating at $A$ eliminates $q_\tau$ by Cayley--Hamilton.
We obtain $c^2-\sigma c=VW(1+\gamma)$ and $c^2Y^2-\sigma cY=VW(A+\gamma I)$. Dividing the second equality by the first and using $W-\sigma=\gamma V$ gives
\begin{equation*}
 \frac{Y^2-rY}{1-r}=\lambda I+(1-\lambda)A,\qquad
 \lambda=\frac{\gamma}{1+\gamma}=\frac{e(e-r)}{1-r}.            \tag{C}\label{cubic}
\end{equation*}

\paragraph{Recovering the endpoint.}
At a positive trace endpoint the fourth root is $k+h+d$. We can find the two traces $h,d$ by imposing \eqref{cubic} and the two eigenvalue equations on the same four vertices. In this calculation $r$ and $e$ are the diagonal entries of $Y$ introduced above.
For fixed $z$ with $a<-1/2$, take $0\le r<e<1$, $0<h<1$ and $w\in\mathbb C$. Put $\lambda=e(e-r)/(1-r)$ and $d=h-\lambda/(1-\lambda)$. Require $d\ge0$ and $rd=0$. These conditions reflect $\gamma=h-d$ and $d\sigma=0$. Consider
\[
\begin{gathered}
 w^2-rw=(1-r)\bigl(\lambda+(1-\lambda)z\bigr),\qquad
 z\xi=(1-h)\eta+h\xi,\\
 \xi=\frac{w-r}{1-r},\qquad \eta=\frac{1-e}{w-e}.
\end{gathered}
\]
If $T(z)$ is nonempty, $\tau_+$ is the largest of $k$ and the values $k+h+d$ from this system. We include $k$ because the construction of $Y$ assumed positive trace.

We first recover a solution from the upper endpoint when its trace is positive. Since every split in \eqref{Ls} has the same characteristic polynomial, take $s=0$.
The first row of $L_0$ makes the first two entries of its positive Perron vector equal. Hence the first row of $A$ is $(0,1,0,0)$ and the last is $(0,0,1-h,h)$. In particular $0<h<1$. The last row of $D_0$ scales in the ratio $\gamma:1$, while the diagonal entries of $D_0/c$ do not change under diagonal similarity. We get
\[
 Y=\begin{pmatrix}
 r&0&0&1-r\\
 0&r&(1-r)(1-h)&(1-r)h\\
 1-e&0&e&0\\
 \lambda&1-\lambda&0&0
 \end{pmatrix}.
\]
For row two, compare row one in $AY=YA$. The left side selects row two of $Y$ and the right side is $r$ times row one of $A$ plus $1-r$ times row four.
If $u_1=0$, the positive entries just above the diagonal in $A$ give $u_2=u_3=u_4=0$ successively. Take $u_1=1$. Then $u_2=z$ by row one of $A$. Rows one and three of $Y$ give
\[
  w=r+(1-r)u_4,\qquad (w-e)u_3=1-e .
\]
Thus $u=(1,z,\eta,\xi)^{\mathsf T}$. Equation \eqref{cubic} and row four of $A$ give the claimed equations. The trace is $h+d$, so this solution recovers $\tau_+$.

Conversely, take a solution of the scalar equations. We have $0<\lambda<1$ since $1-r-e(e-r)=(1-e)(1+e-r)>0$. The right side in the equation for $w^2-rw$ is nonreal, so $w$ is nonreal and $\eta$ is defined.
Form the displayed $Y$. Its entries are nonnegative and its rows sum to one. Solve \eqref{cubic} for $A$. Its row sums are one since $Y^2\one=Y\one=\one$. Multiplication gives
\[
 A=\begin{pmatrix}
 0&1&0&0\\
 \frac{(1-h)(1-e)+h\lambda}{1-\lambda}&d&
 \frac{(1-h)e}{1-\lambda}&0\\
 \frac{e(1-e)}{(1-r)(1-\lambda)}&0&0&\frac{1-e}{1-\lambda}\\
 0&0&1-h&h
 \end{pmatrix}\ge0 .
\]
Rows one and three of $Yu=wu$ follow from the definitions of $\xi,\eta$. Row four follows from $w\xi=\lambda+(1-\lambda)z$. Row two follows since
\[
 rz+(1-r)\bigl((1-h)\eta+h\xi\bigr)=rz+(1-r)z\xi=wz .
\]
Now \eqref{cubic} gives $Au=zu$, and the trace gives the completion $k+h+d$. Thus every candidate is attained.

Finally $T_s^{-1}=I-sE_{21}$ subtracts $s$ times the first coordinate from the second. Before stochastic scaling, take the first entries of the Perron vector and the $z$-eigenvector of $L_0$ equal to one. The second entries are then $1$ and $z$. Applying $T_s^{-1}$ to both vectors changes these to $1-s$ and $z-s$. Thus only the second vertex moves, from $z$ to $(z-s)/(1-s)$.

\needspace{11\baselineskip}
\subsection{One matrix for both orders}\label{example}
The quartic in Example~\ref{running} served to construct a quintic by adjoining $5$ and closing a cycle of weight one. Its own four roots also give an example of the upper endpoint just studied.
In the original scale
\[
 q(t)=(t^2-2t-15)(t^2-t-17)-15(t-2).
\]
Its discriminant is $-245970675$. Each nonreal conjugate pair contributes one negative sign to the discriminant, so we have one such pair and two real roots. Since $q(3)=117>0>-45=q(5)$ and $q(t)$ tends to $+\infty$ as $t$ increases, one real root lies in $(3,5)$ and the other above $5$. Let $\rho$ be the Perron root, $\zeta$ the root in the upper half-plane and $\mu$ the other real root. The trace gives $1+\mu/\rho+2\Re(\zeta/\rho)=3/\rho<\mu/\rho$.
Thus $z=\zeta/\rho$ has real part below $-1/2$. In the original scale
\[
 M(u)^2/4-q(u)=(u-2)^2(5u^2-4u-60)/4 .
\]
On $[3/2,3]$ the quadratic factor is increasing and still negative at $3$. The maximum is therefore zero at $u=2$, where $M(2)=30$. Under normalization the argument becomes $u/\rho$ and the difference is divided by $\rho^4$. Thus the remaining real root after normalization equals $\tau_+$.

To draw Figure~\ref{crossing} we need a complex eigenvector and a positive Perron vector of the quartic block in Figure~\ref{chain}. In the order $4,5,3,2$ the first three row equations, with $v_1=1$, are $v_2=t$, $15v_3=t^2-t-17$ and $15v_4=tv_3-1$.
For each root $t$ this gives
\[
 v(t)=\bigl(1,\ t,\ B(t)/15,\ (tB(t)-15)/225\bigr)^{\mathsf T},
 \qquad B(t)=t(t-1)-17 .
\]
Let $D$ be the diagonal matrix of the positive vector $v(\rho)$. For the quartic block $A$ in this order, $D^{-1}AD/\rho$ fixes $\one$ and sends $D^{-1}v(\zeta)$ to $zD^{-1}v(\zeta)$. The four vertices are therefore $u_i=v_i(\zeta)/v_i(\rho)$.

\needspace{6\baselineskip}
\section*{Funding}
The Research Foundation--Flanders (FWO) supported Vincent Ginis through grants G032822N and G0K9322N.

\section*{Computational methods and supplementary material}
The supplementary material separates two computations. The accompanying C++17 program implements the five tests for rational input coefficients with FLINT 3.6.0. It uses exact real algebraic numbers. Before returning a matrix it checks all signs, counts the nonzero entries below the diagonal and recomputes the determinant by its permutation expansion. These checks can certify a positive answer independently of the classification. A negative answer uses the completeness of the tests.
 
The Python scripts use SymPy 1.14.0 to check polynomial identities, including the isolation and degree calculations in Corollary~\ref{meehan}. The scripts for Figure~\ref{regions} use Python 3.14.6, NumPy 2.5.2 and SciPy 1.18.1. They reconstruct the order-five matrices from the tabulated parameters, check the numerical residuals and generate the plotted coordinates. For order five, \texttt{python-flint} 0.9.0 reproduces the $19$ polynomials by exact elimination. Except on the six rays where we use permutations, the choice of a polynomial and a root is numerical.
We used ChatGPT and Codex (OpenAI) to develop the constructions and write and test the code. For this revision, Codex (GPT-6, OpenAI) assisted with the TikZ diagrams and the scripts that produce Figures~\ref{touch} and~\ref{regions} from the quartic \eqref{mee:quartic} and the radial data, respectively. The source, input tables and commands to repeat the calculations accompany the paper.

\needspace{8\baselineskip}
\pdfbookmark[1]{Declaration of generative AI use}{ai}
\section*{Declaration of generative AI use}
We asked ChatGPT and Codex (OpenAI) to help us generalize our proof in order four \cite{Quad}. Following directions we suggested, AI proposed the key step that made the proof in order five possible. We then revised and developed the argument. We also used these tools in the proofs concerning ordered eigenvalues and in checking calculations and editing the text.
We have checked the proofs, calculations and final text and take full responsibility for the paper.

\needspace{12\baselineskip}
\phantomsection
\pdfbookmark[1]{References}{references}

\end{document}